\documentclass[11pt]{article}
\usepackage[top=2.54cm, bottom=2.54cm, left=2.5cm, right=2.5cm]{geometry}

\usepackage[T1]{fontenc}
\usepackage{iftex}
\ifPDFTeX
  \usepackage[utf8]{inputenc}
\fi
\usepackage{lmodern}
\usepackage{microtype}

\usepackage[tbtags]{mathtools}
\usepackage{amssymb, latexsym}
\usepackage{amsthm}
\usepackage{mathrsfs}
\usepackage[shortlabels]{enumitem}
\usepackage{alphalph}
\usepackage{aliascnt}
\usepackage{booktabs}
\usepackage{xcolor}
\usepackage{tikz}
\usepackage{scalerel}
\usepackage[numbers,sort&compress]{natbib}
\usepackage[colorlinks=true, linkcolor=blue, citecolor=blue, urlcolor=magenta]{hyperref}
\usepackage[nameinlink,capitalize]{cleveref}

\allowdisplaybreaks[4]
\numberwithin{equation}{section}
\newcounter{propgroup}
\newenvironment{props}{%
  \stepcounter{propgroup}%
  \edef\propletter{\AlphAlph{\value{propgroup}}}%
  \begin{enumerate}[label=\textup{(\propletter\arabic*)}]%
}{\end{enumerate}}

\theoremstyle{plain}
\newtheorem{theorem}{Theorem}[section]

\newaliascnt{lemma}{theorem}
\newtheorem{lemma}[lemma]{Lemma}
\aliascntresetthe{lemma}

\newaliascnt{corollary}{theorem}
\newtheorem{corollary}[corollary]{Corollary}
\aliascntresetthe{corollary}

\theoremstyle{remark}

\newaliascnt{remark}{theorem}

\aliascntresetthe{remark}

\theoremstyle{definition}

\newaliascnt{definition}{theorem}

\aliascntresetthe{definition}

\newaliascnt{conjecture}{theorem}

\aliascntresetthe{conjecture}

\newaliascnt{problem}{theorem}

\aliascntresetthe{problem}

\newaliascnt{question}{theorem}
\newtheorem{question}[question]{Question}
\aliascntresetthe{question}

\newaliascnt{proposition}{theorem}

\aliascntresetthe{proposition}

\newaliascnt{claim}{theorem}
\newtheorem{claim}[claim]{Claim}
\aliascntresetthe{claim}

\newaliascnt{observation}{theorem}

\aliascntresetthe{observation}

\newaliascnt{fact}{theorem}

\aliascntresetthe{fact}

\crefname{theorem}{Theorem}{Theorems}
\crefname{lemma}{Lemma}{Lemmas}
\crefname{corollary}{Corollary}{Corollaries}

\crefname{remark}{Remark}{Remarks}
\crefname{problem}{Problem}{Problems}
\crefname{question}{Question}{Questions}
\crefname{conjecture}{Conjecture}{Conjectures}

\crefname{definition}{Definition}{Definitions}
\crefname{proposition}{Proposition}{Propositions}
\crefname{claim}{Claim}{Claims}
\crefname{observation}{Observation}{Observations}
\crefname{fact}{Fact}{Facts}

\newsavebox\vvvbox
\newcommand{\setvvvcolor}[1]{%
	\savebox\vvvbox{\tikz{
		\draw[#1,fill=#1] (90:1) circle (.35);
		\draw[#1,fill=#1] (210:1) circle (.35);
		\draw[#1,fill=#1] (330:1) circle (.35);
		\draw[opacity=0] (0:1.2) circle (0.1);
	}}%
}
\setvvvcolor{black}
\newcommand{\vvv}{\mathord{\scaleobj{1.2}{\scalerel*{\usebox{\vvvbox}}{x}}}}
\newcommand{\pivvv}{\pi_{\vvv}}

\definecolor{finaltext}{HTML}{34495E}

\newcommand{\eps}{\varepsilon}
\newcommand{\E}{\mathbb E}

\title{The uniform Tur\'an density of large cliques}
\author{Hao Lin\thanks{School of Mathematical Sciences, University of Science and Technology of China, Hefei, Anhui 230026, China. Email: \texttt{haolinz6@ustc.edu.cn}.}
\qquad
Wenling Zhou\thanks{School of Mathematics, Shandong University, Jinan, Shandong 250100, China. 
Research supported by the National Natural Science Foundation of China (No.~12401457), Shandong Provincial Natural Science Foundation (No.~ZR2024QA067), China Postdoctoral Science Foundation (No.~2024M761780), and Young Talent of Lifting engineering for Science and Technology in Shandong, China (No.~SDAST2025QTA074).
}
}

\date{}

\begin{document}
\maketitle

\begin{abstract}
The uniform Tur\'an density problem, introduced by Erd\H{o}s and S\'os in the 1980s, asks how dense a $3$-uniform hypergraph avoiding a fixed hypergraph can be on every vertex subset of linear size.
Reiher, R\"odl and Schacht gave a construction showing that the uniform Tur\'an density of the complete $3$-uniform hypergraph on $t$ vertices is at least $1-\frac{1}{t-2}$. They asked whether this bound is tight for every $t\ge 4$.
Even the case $t=4$, the tetrahedron, was settled only recently.
We answer their question in the affirmative for all sufficiently large $t$.
We also characterize all extremal weighted palettes and prove a corresponding asymptotic stability theorem.
A key ingredient is an embedding lemma for palettes, which may be of independent interest.
\end{abstract}

\section{Introduction}\label{sec:intro}
A central problem in extremal combinatorics, initiated by Tur\'an~\cite{Tur-1941}, asks how dense a large graph or hypergraph can be while avoiding a fixed subgraph. 
For an integer $r\ge 2$, an \emph{$r$-uniform hypergraph}, or simply an \emph{$r$-graph}, is a pair $H=(V,E)$ with $E\subseteq\binom Vr$.
The \emph{Tur\'an number} $\operatorname{ex}(n,F)$ of an $r$-graph $F$ denotes the maximum number of edges in an $n$-vertex $r$-graph $H$ that is {\it $F$-free}, i.e., containing no copy of $F$ as a subgraph. 
The standard averaging argument shows that $\operatorname{ex}(n,F)/\binom nr$ is non-increasing in $n$, so the \emph{Tur\'an density} of $F$ is defined as
\[ \pi(F)=\lim_{n\to\infty}\frac{\operatorname{ex}(n,F)}{\binom nr}. \]

Let $K_t^{(r)}$ denote the complete $r$-graph on $t$ vertices.
For graphs, the Tur\'an density problem is well understood.
Mantel's theorem~\cite{Man-1907} and Tur\'an's theorem~\cite{Tur-1954} give $\pi(K_t^{(2)})=1-\frac{1}{t-1}$, and the Erd\H{o}s--Stone--Simonovits theorem~\cite{ES-1946-BAMS, ES-1966} extends this to $\pi(F)=1-\frac{1}{\chi(F)-1}$ for every graph $F$ with chromatic number $\chi(F)\ge 2$.
For $r\ge 3$, Erd\H{o}s~\cite{Erd-1964-Israel} showed that $\pi(F)=0$ if and only if $F$ is $r$-partite, but determining $\pi(F)$ is notoriously difficult in general.
We refer the reader to the surveys of Sidorenko~\cite{Sidorenko} and Keevash~\cite{Kee-2011} for an overview.

Already for $r=3$, the Tur\'an densities of cliques are not known.
Tur\'an conjectured that $\pi(K_t^{(3)})=1-\frac{4}{(t-1)^2}$ for every $t\ge 4$, and constructed $K_t^{(3)}$-free $3$-graphs attaining this density.
In particular, he conjectured that $\pi(K_4^{(3)})=5/9$.
Erd\H{o}s offered \$500 for determining $\pi(K_t^{(r)})$ for any single pair $t>r\ge 3$, and \$1000 for determining all of them.
On the upper bound side, de Caen~\cite{deC-1983-comb} proved that $\pi(K_t^{(3)})\le 1-1/\binom{t-1}{2}$.
For the tetrahedron, Razborov~\cite{Raz-2010-Siam} used flag algebras to show that $\pi(K_4^{(3)})\le 0.5617$, and the best known bound $\pi(K_4^{(3)})<0.557789$ is due to Jeong, Park, Im, Lee and Yang~\cite{JPS+26}.
Even for the tetrahedron the problem remains open.
One source of difficulty is that the conjectured extremal configurations are far from unique: Brown~\cite{Bro-1983}, Kostochka~\cite{Kos-1982-comb} and Fon-der-Flaass~\cite{Fdf-1988} found many non-isomorphic $K_4^{(3)}$-free $3$-graphs of density $5/9$.
Very recently, Ma and Zhao~\cite{MZ-2026} disproved Tur\'an's conjecture by improving the lower bound for every $t\ge 5$.

Tur\'an's constructions are highly structured.
For instance, his $K_4^{(3)}$-free construction partitions the vertex set into three parts of almost equal size, none of which spans an edge.
It is therefore natural to ask how the answer changes if the edges of the host $3$-graph are required to be distributed uniformly.
In this paper we study the clique problem for such uniformly dense $3$-graphs.

\subsection{Uniform Tur\'an density and palettes}

In the 1980s, Erd\H{o}s and S\'os~\cite{Erdos,ES} proposed a version of the Tur\'an problem in which every vertex subset of linear size must satisfy the same lower bound on edge density.
More precisely, for $d\in[0,1]$ and $\mu>0$, an $n$-vertex $3$-graph $H=(V,E)$ is \emph{$(d,\mu)$-dense} if every $U\subseteq V$ satisfies
\[
 e_H(U):=\left|E\cap\binom{U}{3}\right|\ge d\binom{|U|}{3}-\mu n^3.
\]
The \emph{uniform Tur\'an density} of a $3$-graph $F$ is
\[
 \pivvv(F)=\sup\left\{d\in[0,1]:
 \begin{gathered}
   \text{for every }\mu>0\text{, there exist arbitrarily large}\\
   F\text{-free }(d,\mu)\text{-dense }3\text{-graphs}
 \end{gathered}
 \right\}.
\]
For a survey of this and related notions of uniform density, see Reiher~\cite{Reiher}.

\paragraph{A lower bound for cliques.}
In 1986, R\"odl~\cite{Rodl} showed that $\pivvv(K_4^{(3)})\ge 1/2$ by randomly coloring pairs of vertices.
Reiher, R\"odl and Schacht~\cite[Fact~8.4]{RRS} extended this construction to all $t\ge 3$.

Fix $t\ge 3$ and write $[n]=\{1,\ldots,n\}$.
Choose a coloring $\chi\colon\binom{[n]}{2}\to[t-2]$ by assigning each pair a color independently and uniformly at random.
Write $c_{ij}=\chi(\{i,j\})$ for $i<j$.
In the resulting $3$-graph $H$ on $[n]$, a triple $ijk$ with $i<j<k$ is an edge if and only if
\begin{equation}\label{eq:standard}
c_{ij}\ne c_{ik}.
\end{equation}
Every coloring yields a $K_t^{(3)}$-free $3$-graph.
Indeed, among any $t$ vertices, two of the $t-1$ pairs joining the smallest vertex to the others receive the same color and hence determine a missing triple.
Moreover, each triple is an edge with probability $d=1-\frac{1}{t-2}$.
By standard probabilistic arguments, we can easily check that for any fixed $\mu > 0$, $H$ is $(d,\mu)$-dense with probability tending to $1$ as $n\to\infty$.
Hence
\begin{equation}\label{eq:lower-bound}
\pivvv(K_t^{(3)})\ge 1-\frac{1}{t-2}.
\end{equation}

They  also asked the following question.

\begin{question}[Reiher, R\"odl and Schacht~{\cite[Question~8.5]{RRS}}]\label{ques:rrs}
Is it true that $\pivvv(K_t^{(3)})=1-\frac{1}{t-2}$ for every $t\ge 4$?
\end{question}

For $t=4$, this question was recently answered in the affirmative by Kielak, Kr\'al', Lamaison, Liu, Shu and Wu~\cite{KKLLSW} and independently by Buci\'c~\cite{Bucic}. However, for $t\ge 5$ this question remains open.

\paragraph{Palettes.}
We now recall the notion of a palette introduced by Reiher~\cite{Reiher}.
A \emph{palette} $\mathcal P=(\mathcal C,\mathcal A)$ consists of a nonempty finite set
$\mathcal C$ of \emph{colors} and a set $\mathcal A\subseteq\mathcal C^3$ of \emph{admissible triples}.
These triples are ordered and may have repeated colors.
Given a coloring $\chi\colon\binom{[n]}{2}\to\mathcal C$,
we take $ijk$ with $i<j<k$ to be an edge precisely when
$\bigl(\chi(ij),\chi(ik),\chi(jk)\bigr)\in\mathcal A$.
In this language, the construction of Reiher, R\"odl and Schacht
corresponds to the palette with
$\mathcal C=[t-2]$ and
$\mathcal A=\{(c_1,c_2,c_3)\in\mathcal C^3:c_1\ne c_2\}$.

We say that a $3$-graph $F$ \emph{admits} $\mathcal P$ if there exist
a linear order $\prec$ on $V(F)$ and a coloring
$\chi\colon\binom{V(F)}{2}\to\mathcal C$ such that
\[
 \bigl(\chi(xy),\chi(xz),\chi(yz)\bigr)\in\mathcal A
 \qquad\text{for every }xyz\in E(F)\text{ with }x\prec y\prec z.
\]
Otherwise, we say that $\mathcal P$ \emph{excludes} $F$.

If $\mathcal P$ excludes $F$, every coloring yields an $F$-free $3$-graph,
since any copy of $F$ would inherit the vertex order and the coloring of pairs.
Under independent uniform coloring, each triple is an edge with probability $|\mathcal A|/|\mathcal C|^3$.
The same standard probabilistic argument therefore gives $\pivvv(F)\ge|\mathcal A|/|\mathcal C|^3$.
Recently, Lamaison~\cite{Lamaison} proved that taking the supremum over all such palettes gives the exact uniform Tur\'an density.

\begin{theorem}[{\cite[Theorem~1.1]{Lamaison}}]\label{thm:Lamaison}
For every $3$-graph $F$, we have
\[
 \pivvv(F)=\sup\left\{{|\mathcal A|}/{|\mathcal C|^3}: (\mathcal C,\mathcal A)\text{ excludes }F\right\}.
\]
\end{theorem}

By symmetry, the choice of vertex order is immaterial for cliques. Consider the complete graph $K_t$ on $[t]$. The vertex sets of its triangles are precisely the edges of $K_t^{(3)}$. Thus $K_t^{(3)}$ admits $\mathcal P$ if and only if there exists an edge-coloring $\chi\colon E(K_t)\to\mathcal C$ such that
\begin{equation}\label{eq:coloring}
 \bigl(\chi(ij),\chi(ik),\chi(jk)\bigr)\in\mathcal A \qquad\text{for all }1\le i<j<k\le t.
\end{equation}

In view of \cref{thm:Lamaison}, \cref{ques:rrs} is equivalent to asking whether the palette of Reiher, R\"odl and Schacht maximizes $|\mathcal A|/|\mathcal C|^3$ among all palettes excluding $K_t^{(3)}$.
Following Reiher~\cite{Reiher}, we allow the colors to be sampled with different probabilities.

A \emph{weighted palette} is a triple $\mathcal P=(\mathcal C,\mathcal A,\vec w)$, where $(\mathcal C,\mathcal A)$ is a palette and $\vec w=(w_c)_{c\in\mathcal C}$ is a vector of positive weights satisfying $\sum_{c\in\mathcal C}w_c=1$.
A $3$-graph admits $\mathcal P$ if and only if it admits the underlying palette $(\mathcal C,\mathcal A)$.

The weight vector $\vec w$ induces a probability measure $W_{\vec w}$ on $\mathcal C$ given by $W_{\vec w}(S)=\sum_{c\in S}w_c$ for $S\subseteq\mathcal C$.
We write $W_{\vec w}^2$ and $W_{\vec w}^3$ for the corresponding product measures on $\mathcal C^2$ and $\mathcal C^3$, respectively.
Thus, for $U\subseteq\mathcal C^2$ and $T\subseteq\mathcal C^3$,
\begin{equation}\label{eq:product-mass}
 W_{\vec w}^2(U)=\sum_{(c_1,c_2)\in U}w_{c_1}w_{c_2}, \qquad
 W_{\vec w}^3(T)=\sum_{(c_1,c_2,c_3)\in T}w_{c_1}w_{c_2}w_{c_3}.
\end{equation}
When the weight vector is clear, we write $W$ for $W_{\vec w}$.

We color each pair independently, assigning it color $c$ with probability $w_c$.
The probability that a given triple of vertices forms an edge is the \emph{density} of $\mathcal P$, denoted by $d(\mathcal P)=W_{\vec w}^3(\mathcal A)$.
For uniform weights this equals $|\mathcal A|/|\mathcal C|^3$.
For arbitrary weights the same random coloring argument gives $d(\mathcal P)\le\pivvv(F)$ whenever $\mathcal P$ excludes $F$.
Thus $\pivvv(F)$ is also the supremum of $d(\mathcal P)$ over all weighted palettes excluding $F$.

To describe the extremal weighted palettes, we introduce two operations that preserve both the density of a palette and the family of $3$-graphs it excludes.
Given a weighted palette $\mathcal P=(\mathcal C,\mathcal A,\vec w)$, its \emph{reverse} is
\[
 \operatorname{rev}(\mathcal P) =\bigl(\mathcal C,\{(z,y,x):(x,y,z)\in\mathcal A\},\vec w\bigr).
\]
Clearly, $d(\operatorname{rev}(\mathcal P))=d(\mathcal P)$.
Moreover, by reversing the vertex order and keeping the coloring of pairs unchanged, we see that a $3$-graph $F$
admits $\mathcal P$ if and only if it admits $\operatorname{rev}(\mathcal P)$.
To \emph{split the colors} of $\mathcal P$, we replace each
color $c\in\mathcal C$ by a nonempty finite set $S_c$ of
copies, where the sets $S_c$ are pairwise disjoint.
We assign positive weights to these copies so that $\sum_{x\in S_c}w'_x=w_c$
for every $c\in\mathcal C$.
A color $c$ that is left unchanged corresponds to $S_c=\{c\}$.
The resulting weighted palette
$\mathcal P'=(\mathcal C',\mathcal A',\vec w')$ is given by
\[
 \mathcal C'=\bigcup_{c\in\mathcal C}S_c
 \qquad\text{and}\qquad
 \mathcal A'=\bigcup_{(x,y,z)\in\mathcal A}
 S_x\times S_y\times S_z.
\]
Since $S_x\times S_y\times S_z$ has total weight
$w_xw_yw_z$ for every $(x,y,z)\in\mathcal A$,
we have $d(\mathcal P')=d(\mathcal P)$.
Moreover, a $3$-graph $F$ admits $\mathcal P$ if and only
if it admits $\mathcal P'$.

Consider now the construction of Reiher, R\"odl and Schacht
in~\eqref{eq:standard}.
The $t-2$ colors have equal weights, and a triple
$(c_1,c_2,c_3)$ is admissible if and only if $c_1\ne c_2$.
In its reverse, the condition becomes $c_2\ne c_3$.
After splitting the colors of the original palette,
the sets $S_1,\ldots,S_{t-2}$ form a partition of the new
color set into $t-2$ parts of equal weight, and a triple
is admissible if and only if its first two colors lie
in different parts.

For a partition $\mathcal B=\{B_1,\ldots,B_{t-2}\}$ of a finite color set $X$, let
\begin{equation}\label{eq:class-palette}
 \mathcal A_{\mathcal B}
 =\{(c_1,c_2,c_3)\in X^3:c_1\text{ and }c_2\text{ lie in different parts of }\mathcal B\}.
\end{equation}
Given a weight vector $\vec w$ on $X$, we call
$\mathcal B$ \emph{balanced} if
$W_{\vec w}(B_i)=\frac{1}{t-2}$ for every $i\in[t-2]$.
A weighted palette $\mathcal P=(\mathcal C,\mathcal A,\vec w)$ is \emph{standard} if
$\mathcal A=\mathcal A_{\mathcal B}$ for some balanced partition $\mathcal B$ of $\mathcal C$.
Every standard palette and its reverse exclude $K_t^{(3)}$ and have density~$1-\frac{1}{t-2}$.

\subsection{Our results}\label{sec:results}

Our main result determines the maximum density of a weighted palette excluding $K_t^{(3)}$ and characterizes all cases of equality.

\begin{theorem}\label{thm:main}
There exists an integer $t_0$ such that for every integer $t\ge t_0$,
every weighted palette $\mathcal P=(\mathcal C,\mathcal A,\vec w)$ excluding $K_t^{(3)}$ satisfies
\[
 d(\mathcal P)\le 1-\frac{1}{t-2}.
\]
Equality holds if and only if $\mathcal P$ or $\operatorname{rev}(\mathcal P)$ is standard.
\end{theorem}

Assigning equal weights to all colors gives the following answer to \cref{ques:rrs}.

\begin{corollary}\label{cor:clique}
For every integer $t\ge t_0$, we have $\pivvv(K_t^{(3)})=1-\frac{1}{t-2}$.
\end{corollary}

\begin{proof}
Let $(\mathcal C,\mathcal A)$ be a palette excluding $K_t^{(3)}$.
Taking $w_c=1/|\mathcal C|$ for every $c\in\mathcal C$ and applying
\cref{thm:main} to $\mathcal P=(\mathcal C,\mathcal A,\vec w)$, we obtain
$|\mathcal A|/|\mathcal C|^3\le 1-1/(t-2)$.
The upper bound now follows from \cref{thm:Lamaison}.
The lower bound follows from~\eqref{eq:lower-bound}.
\end{proof}

The characterization of equality in \cref{thm:main} forces $t_0\ge 7$.
Indeed, consider the two-color construction of Reiher, R\"odl and Schacht~\cite{RRSweak,RRS}.
Give the two colors equal weights and declare precisely the six nonmonochromatic triples admissible.
The resulting palette has density $6/8=3/4$ and excludes $K_6^{(3)}$ by $R(3,3)=6$.
It is its own reverse and cannot be standard, since a balanced partition would require four parts of weight $1/4$.

Our analysis shows that one may take $t_0=\operatorname{twr}_5(72)$,
where $\operatorname{twr}_1(x)=x$ and $\operatorname{twr}_{i+1}(x)=2^{\operatorname{twr}_i(x)}$ for $i\ge 1$.
We have made no attempt to optimize this bound, since even the best possible choice of $t_0$
would leave the cases $t=5$ and $t=6$ of \cref{ques:rrs} beyond the scope of \cref{thm:main}.

We prove \cref{thm:main} in two steps.
Consider a weighted palette excluding $K_t^{(3)}$.
First, if its density is close to $1-\frac{1}{t-2}$, we can reverse the palette
if necessary and split colors to bring it close to a standard palette (see~\cref{thm:stable}).
Second, if it is sufficiently close to a standard palette, then its density is at most
$1-\frac{1}{t-2}$, with equality only if the palette itself is standard (see~\cref{thm:blowup}).

The \emph{distance} between two weighted palettes
$(\mathcal C,\mathcal A_1,\vec w)$ and $(\mathcal C,\mathcal A_2,\vec w)$
with the same color set and weight vector is
$W_{\vec w}^3(\mathcal A_1\triangle\mathcal A_2)$, where $\triangle$ denotes symmetric difference.
This is the probability that three independent draws from $W_{\vec w}$ form an
ordered triple admissible in exactly one of the two palettes.

\begin{theorem}[Asymptotic stability]\label{thm:stable}
For every $\eps>0$, there exist $\delta>0$ and an integer $t_1$ such that
the following holds for all integers $t\ge t_1$.
Let $\mathcal P=(\mathcal C,\mathcal A,\vec w)$ be a weighted palette
excluding $K_t^{(3)}$ and suppose that
\[
d(\mathcal P)\ge 1-\frac{1+\delta}{t-2}.
\]
Then we can reverse $\mathcal P$ if necessary and split colors to obtain a weighted
palette $\mathcal P'=(\mathcal C',\mathcal A',\vec w')$ such that
 $\mathcal P'$ still excludes $K_t^{(3)}$,
$d(\mathcal P)=d(\mathcal P')$, and there is a partition $\mathcal B=\{B_1,\ldots,B_{t-2}\}$ of $\mathcal C'$ such that
\[
 W_{\vec w'}(B_i)=\frac{1}{t-2}\quad\text{for every }i\in[t-2]
 \qquad\text{and}\qquad
 W_{\vec w'}^3(\mathcal A'\triangle\mathcal A_{\mathcal B})\le\frac{\eps}{t-2}.
\]
\end{theorem}

Note that~\Cref{thm:stable} already gives an asymptotically sharp upper bound.
For every $\eps>0$ and all $t\ge t_1(\eps)$, any weighted palette
$\mathcal P$ excluding $K_t^{(3)}$ satisfies
\[
 d(\mathcal P)\le 1-\frac{1}{t-2}+\frac{\eps}{t-2}.
\]
Indeed, if $d(\mathcal P)>1-1/(t-2)$, the theorem applies.
Reversing a palette and splitting colors both preserve density, and the
distance between two palettes bounds the difference in their densities.
Since $t_1$ depends on $\eps$, we cannot simply let $\eps$ tend to zero for fixed $t$.

To remove the error term, we need a finer analysis of the local structure
of near-extremal palettes.
The next theorem shows that it suffices to find a partition $\mathcal B$
of the colors into $t-2$ parts for which the triples common to $\mathcal A$
and $\mathcal A_{\mathcal B}$ have total weight close to $1-\frac{1}{t-2}$.

\begin{theorem}[Local stability]\label{thm:blowup}
There exist a constant $0<\mu_1<1$ and an integer $t_2$ such that
the following holds for all integers $t\ge t_2$.
Let $\mathcal P=(\mathcal C,\mathcal A,\vec w)$ be a weighted palette excluding $K_t^{(3)}$.
Suppose that $\mathcal C$ has a partition $\mathcal B$ into $t-2$ possibly empty parts such that
\begin{equation}\label{eq:local-hypothesis}
 W_{\vec w}^3(\mathcal A\cap\mathcal A_{\mathcal B})\ge 1-\frac{1+\mu_1}{t-2}.
\end{equation}
Then $d(\mathcal P)\le 1-\frac{1}{t-2}$,
with equality if and only if $\mathcal P$ is standard.
\end{theorem}

Before proving the two stability theorems, we show how they imply our main result, \cref{thm:main}.

\begin{proof}[Proof of \cref{thm:main}]
Let $\mu_1$ and $t_2$ be as in \cref{thm:blowup}.
Take $\delta$ and $t_1$ from \cref{thm:stable} with $\eps=\mu_1$.
Set $t_0=\max\{t_1,t_2\}$.
Fix $t\ge t_0$ and let $\mathcal P=(\mathcal C,\mathcal A,\vec w)$ be a weighted palette
excluding $K_t^{(3)}$ with $d(\mathcal P)\ge 1-1/(t-2)$.
Since $\delta>0$, we may apply \cref{thm:stable} to $\mathcal P$.
Let $\mathcal P'=(\mathcal C',\mathcal A',\vec w')$ and $\mathcal B$ be the
resulting weighted palette and balanced partition of $\mathcal C'$, respectively.
Then
\[
 W_{\vec w'}^3(\mathcal A'\cap\mathcal A_{\mathcal B})
 \ge W_{\vec w'}^3(\mathcal A_{\mathcal B})
      -W_{\vec w'}^3(\mathcal A'\triangle\mathcal A_{\mathcal B})
 \ge 1-\frac{1+\mu_1}{t-2}.
\]
Thus $\mathcal P'$ satisfies~\eqref{eq:local-hypothesis}.
Since $\mathcal P'$ still excludes the clique and has the same density
as $\mathcal P$, \cref{thm:blowup} gives
$1-\frac{1}{t-2}\le d(\mathcal P)=d(\mathcal P')\le 1-\frac{1}{t-2}$.
Hence equality holds throughout and $\mathcal P'$ is standard.
In particular, $\mathcal A'=\mathcal A_{\mathcal B'}$ for some balanced
partition $\mathcal B'$ of $\mathcal C'$.

It remains to recover a partition of the original color set $\mathcal C$.
Let $\mathcal Q\in\{\mathcal P,\operatorname{rev}(\mathcal P)\}$ be the palette from which
$\mathcal P'$ was obtained by splitting colors, and let $x$ and $y$ be two copies of the same color.
Since $\mathcal A'=\mathcal A_{\mathcal B'}$, the triple $(x,x,x)$ is inadmissible.
By the definition of splitting, replacing the second $x$ by $y$ does not change admissibility.
Thus $(x,y,x)$ is also inadmissible, so $x$ and $y$ lie in the same part of $\mathcal B'$.

We can therefore place each original color in the part containing its copies.
Each part retains weight $1/(t-2)$ because the copies of each color together have its original weight.
Choosing one copy of each color shows that a triple is admissible in $\mathcal Q$ exactly when its first two colors lie in different parts.
Hence $\mathcal Q$ is standard, that is, $\mathcal P$ or $\operatorname{rev}(\mathcal P)$ is standard.
\end{proof}

\subsection{Main ideas of the proof}\label{sub:overview}

It remains to prove \cref{thm:stable,thm:blowup}.
We explain the main ideas informally here and leave the precise statements to the later sections.

\paragraph{The connection with Tur\'an's theorem.}
Let $\mathcal P=(\mathcal C,\mathcal A,\vec w)$ be a weighted palette.
We arrange the colors $\chi(ij)$ of an edge-coloring $\chi$ of $K_t$ in an upper triangular array, with $\chi(ij)$ in row $i$ and column $j$.
For $i<j<k$, the first two colors of the triple $(\chi(ij),\chi(ik),\chi(jk))$ lie in the same row, and the last two lie in the same column.
If $\mathcal P$ is standard and all these triples are admissible, then the colors in each row come from distinct parts.
This is impossible, since the first row has $t-1$ entries and there are only $t-2$ parts.

More generally, suppose that admissibility depends only on the first two colors.
That is, there is a set $U\subseteq\mathcal C^2$ such that $(c_1,c_2,c_3)\in\mathcal A$ if and only if $(c_1,c_2)\notin U$.
Then we can color each row separately.
Hence $\mathcal P$ excludes $K_t^{(3)}$ if and only if there are no colors $c_1,\ldots,c_{t-1}$, not necessarily distinct, with $(c_i,c_j)\notin U$ for all $i<j$.
If $U$ is symmetric, then we can construct a graph $G$ on $\mathcal C$ with $xy \in E(G)$ if and only if $(x,y)\notin U$. 
Clearly, this graph has no loops and contains no $K_{t-1}$.
The density of this graph is $d(\mathcal P)$, so a weighted form of Tur\'an's theorem gives $d(\mathcal P)\le1-\frac1{t-2}$.
Equality holds only if the graph is complete $(t-2)$-partite with parts of equal weight, that is, only if $\mathcal P$ is standard.

For a general palette excluding $K_t^{(3)}$, we proceed in three steps.
In \cref{sec:stability} we first show that if the density is close to $1-\frac1{t-2}$, then, after reversing the palette if necessary, the first two colors almost determine whether a triple is admissible.
We then split colors and find a balanced partition into $t-2$ parts such that, with few exceptions, a triple is admissible if and only if its first two colors lie in different parts.
Hence the palette is close to a standard palette, which proves \cref{thm:stable}.
Finally, in \cref{sec:local} we show that if the density is at least $1-\frac1{t-2}$, then we can choose the partition so that there are no exceptions.
The palette is then standard, so its density is exactly $1-\frac1{t-2}$.
This proves \cref{thm:blowup}.

\paragraph{Reducing to the first two colors.}
We call an ordered pair of colors in two given positions of a triple \emph{nearly forbidden} if almost every choice of the remaining color gives an inadmissible triple.
In a standard palette such pairs occur only in positions $1,2$, which correspond to the rows of the array.
In its reverse they occur only in positions $2,3$, which correspond to the columns.
Nearly forbidden pairs in positions $1,3$ are far less restrictive.
For example, suppose that a triple is admissible if and only if its first and third colors lie in different parts of a balanced partition into $t-2$ parts.
The density is again $1-\frac1{t-2}$, but $K_t^{(3)}$ admits this palette for every $t\ge4$.
To see this, write $0,1,\ldots,t-1$ in binary with $\lceil\log_2t\rceil\le t-2$ digits, and give $ij$ a color from the part indexed by the first digit in which $i-1$ and $j-1$ differ.
For $i<j<k$, this digit of $j-1$ is $1$ for the edge $ij$ and $0$ for the edge $jk$, so these edges use different parts.

Our embedding lemma (\cref{lem:global}) shows that, at density close to $1-\frac1{t-2}$, rows and columns are the only obstruction.
Roughly speaking, suppose that every color lies in few inadmissible triples and that all nearly forbidden pairs together have weight at most about $\frac1{t-2}$.
Then $K_t^{(3)}$ admits the palette unless the nearly forbidden pairs in positions $1,2$, or those in positions $2,3$, already have weight close to $\frac1{t-2}$.

Now suppose that $\mathcal P$ excludes $K_t^{(3)}$ and that its inadmissible triples have total weight at most about $\frac1{t-2}$.
After removing colors of small total weight, we may assume that every color lies in few inadmissible triples.
Almost all triples containing a nearly forbidden pair are inadmissible, and few triples contain two such pairs.
Thus all nearly forbidden pairs together also have weight at most about $\frac1{t-2}$.
By the embedding lemma, after reversing $\mathcal P$ if necessary, those in positions $1,2$ alone have weight close to $\frac1{t-2}$.
They therefore account for almost all inadmissible triples, and we take $U$ to be the set of these pairs (see \cref{lem:concentration}).

\paragraph{Finding the partition.}
To simplify the discussion, suppose that $U$ is symmetric and regard it as a graph on the colors.
(In general, we replace each color by copies at different levels and use the order of the levels.)
We want to show that this graph is close to a disjoint union of $t-2$ cliques, which is the complement of the extremal graph above.

We sample $N(t-2)$ colors at random, where $N$ is a large constant, and consider a largest independent set in the sample.
Its colors can be used together in one row, since no two of them form a pair in $U$.
Suppose that this set often has noticeably more than $t-2$ elements.
Then we can choose such a set for each row and still have colors to spare.
After discarding those that lie in too many of the remaining inadmissible triples, we use the Lov\'asz local lemma to arrange the others in the rows such that every triangle is admissible.
This is impossible, so the expected size of a largest independent set is at most $(1+o(1))(t-2)$.

On the other hand, order the sample at random and keep the elements that precede all their neighbors.
They form an independent set, and since $U$ has weight about $\frac1{t-2}$, its expected size is at least $(1-o(1))(t-2)$.
This is the well-known probabilistic proof of Tur\'an's theorem.

The two bounds almost agree, so the graph must be close to extremal.
Almost all neighborhoods have weight close to $\frac1{t-2}$, and there are few induced paths with two edges, since otherwise we could enlarge the independent set above.
A graph without such paths is a disjoint union of cliques, and our partition lemma (\cref{lem:partition-graph}) is an approximate version of this fact.
It gives a partition into $t-2$ parts, which we balance by splitting colors to prove \cref{thm:stable}.

\paragraph{From approximate to exact structure.}
Suppose that $\mathcal P$ satisfies the assumptions of \cref{thm:blowup} and has density at least $1-\frac1{t-2}$.
Consider the smallest distance $W^3(\mathcal A\triangle\mathcal A_{\mathcal B})$ over all partitions $\mathcal B$ of the colors into $t-2$ parts, where we allow colors to be split.
If it is zero, then $\mathcal P$ is standard.
Otherwise, we take a partition $\mathcal B$ whose distance is within a constant factor of the smallest one and improve it by a larger factor, which is a contradiction.

We argue as before, but now all errors must be small compared with this distance, which may be arbitrarily small.
In particular, we cannot afford to discard colors from every row.
Instead, we sample a constant number of colors from each part of $\mathcal B$ and show that, after deleting a few parts, the sample has no independent set of size $t-1$.
Suppose that there is one, and let $H$ be a set of $h$ parts that includes every part with two nonadjacent samples.
Each of the other $t-2-h$ parts contains at most one element of the independent set, so at least $h+1$ elements lie in parts from $H$.
We use $h+1$ of their colors in the first row, $h$ in the second row, and so on.
Then at most $t-2-h$ entries remain in each row, and we can color them from distinct parts outside $H$.
Our completion lemma (\cref{lem:blow-completion}) shows that this can be done such that every triangle is admissible, which is impossible.

Thus an independent set has size at most $t-2$, with no error term.
Ordering the sample at random as before, we obtain a new partition whose distance is only a small constant times that of $\mathcal B$, as required.

\paragraph{Proving the embedding lemma.}
The proof of \cref{lem:global} is independent of the stability arguments.
We give it in \cref{sec:reduction}, starting with a detailed outline in \cref{sub:embedding}.
If we color the edges of $K_t$ independently according to $W$, then the expected number of inadmissible triangles containing a given edge is bounded, but it need not be small enough for the local lemma.
We therefore divide the vertices into clusters and decompose the edges between any two clusters into perfect matchings, each of which receives a single color.
We give most of these matchings a list of candidate colors.
The bounds on the nearly forbidden pairs allow us to choose the lists such that no two candidates on a common triangle form such a pair.
Finally, we use a theorem of Delcourt and Postle~\cite{DP} to choose one color from each list such that every triangle is admissible.

\paragraph{Organization of the paper.}
In \cref{sec:stability} we use the embedding lemma
(\cref{lem:global}) to prove \cref{lem:concentration}.
We use its structural conclusion to prove asymptotic stability
and, in \cref{sec:local}, its density bound to prove local stability.
We defer the proof of the embedding lemma to
\cref{sec:reduction}, where we give a more detailed outline
in \cref{sub:embedding}.
We conclude with some open questions.

\section{Asymptotic stability}\label{sec:stability}
In this section we prove \cref{thm:stable}.
In \cref{sub:local-lemma} we recall the lopsided Lov\'asz local lemma and some related results.
In \cref{sub:global-statement} we state the embedding lemma, whose proof we postpone to \cref{sec:reduction}.
In \cref{sub:concentration} we use it to show that, after reversing the palette if necessary, the first two colors of a triple almost determine whether the triple is admissible.
In \cref{sub:weighted-graphs} we prove a partition lemma for weighted graphs, which we also use in \cref{sec:local}.
With its help we show in \cref{sub:partition} that, after splitting colors, the palette is close to a palette of the form $\mathcal A_{\mathcal B}$ for a partition into $t-2$ parts.
Finally, we balance these parts to complete the proof of \cref{thm:stable}.

\subsection{The Lov\'asz local lemma}\label{sub:local-lemma}

In several places, we will make random choices and must avoid many bad events at once.
If each bad event is unlikely and depends on only a few of the others, the Lov\'asz local lemma shows that, with positive probability, none of them occurs.
When we sample without replacement, however, these events  may be dependent.
For such cases we need to use a lopsided version of the Lov\'asz local lemma \cite{MR1095369}.

Let $T_1,\ldots,T_n$ be events in a common probability space. We call them \emph{bad events} since we wish to avoid all of them.
We say that a graph $D$ on $[n]$ is a \emph{dependency graph} for $T_1,\ldots,T_n$ if, for every $i\in[n]$, the event $T_i$ is mutually independent of the events $T_j$ with $j\notin\{i\}\cup N_D(i)$, where $N_D(i)$ is the set of neighbors of $i$ in $D$.
More generally, we call $D$ a \emph{negative dependency graph} for $T_1,\ldots,T_n$ if
\[
 \Pr\Bigl[T_i\Bigm|\bigcap_{j\in J}\overline{T_j}\Bigr]\le\Pr[T_i]
\]
for every $i\in[n]$ and every $J\subseteq[n]\setminus\bigl(\{i\}\cup N_D(i)\bigr)$ for which the condition has positive probability.

\begin{lemma}[Lopsided Lov\'asz local lemma~{\cite[Lemma~8]{SV-2017-JCTB}}]\label{lem:lopsided-lll}
Let $T_1,\ldots,T_n$ be bad events with a negative dependency graph $D$.
Suppose there are $x_1,\ldots,x_n\in(0,1)$ such that
\[
 \Pr[T_i]\le x_i\prod_{j\in N_D(i)}(1-x_j) \qquad\text{for every }i\in[n].
\]
Then we have $\Pr\bigl[\bigcap_{i=1}^n\overline{T_i}\bigr]>0$.
\end{lemma}

To find a negative dependency graph, we use the following result, which extends a
theorem of Lu and Sz\'ekely~\cite[Theorem~1]{LS} from one random injection to several
independent ones.

\begin{lemma}[Kam\v{c}ev, Sudakov and Volec~{\cite[Theorem~2.2]{KSV}}]\label{lem:random-injections}
Let $X_1,\ldots,X_m$ be pairwise disjoint finite sets, $Y_1,\ldots,Y_m$ be pairwise disjoint finite sets, and suppose that $|X_i|\le|Y_i|$ for every $i\in[m]$.
Choose injections $\varphi_i\colon X_i\to Y_i$ independently and uniformly at random, and let $\varphi$ be their common extension to $X_1\cup\cdots\cup X_m$.
For each $j\in[n]$, fix an integer $r_j\ge1$, elements
$u_{j,1},\ldots,u_{j,r_j}\in X_1\cup\cdots\cup X_m$ and elements
$v_{j,1},\ldots,v_{j,r_j}\in Y_1\cup\cdots\cup Y_m$ such that the event
\[
 T_j=\{\varphi(u_{j,1})=v_{j,1},\ \ldots,\ \varphi(u_{j,r_j})=v_{j,r_j}\} 
\]
has positive probability.
Let $D$ be the graph on $[n]$ in which distinct $j$ and $j'$ are adjacent if and only if
$u_{j,s}=u_{j',s'}$ or $v_{j,s}=v_{j',s'}$ for some $s\in[r_j]$ and $s'\in[r_{j'}]$.
Then $D$ is a negative dependency graph for $T_1,\ldots,T_n$.
\end{lemma}

We next prove a weighted version of the Lov\'asz local lemma.
We assign a nonnegative weight to each bad event and partition the events into families.
The aim is to ensure that, in each family, the events that occur have total weight less than one.
If each family consists of a single event of weight one, this amounts to avoiding all the bad events.

For events determined by independent random variables, a similar result follows from
the partial resampling framework of Harris and Srinivasan~\cite[Theorem~3.8]{HS}.
We formulate the weighted local lemma under the following coupling condition.

Let $T_1,\ldots,T_n$ be bad events in a common probability space, possibly with repetitions.
For each $i\in[n]$, let $I_i=I_{T_i}$ be a set of indices associated with $T_i$.
We write $\mathbf 1_{T_i}$ for the indicator of $T_i$.
We say that the \emph{coupling condition} holds if, for every $i\in[n]$ with $\Pr[T_i]>0$,
we can couple an outcome $\omega$ drawn from the original distribution with an outcome
$\omega'$ drawn from the distribution conditioned on $T_i$ so that, with probability one,
\[
 \omega\in T_{i'}\ \Longrightarrow\ \omega'\in T_{i'}
 \qquad\text{for every }i'\in[n]\text{ with }I_i\cap I_{i'}=\varnothing.
\]

\begin{lemma}[Weighted local lemma]\label{lem:weighted-avoidance}
Let $r$ be a positive integer and let $T_1,\ldots,T_n$ be bad events with index sets
$I_1,\ldots,I_n$ satisfying the coupling condition.
Suppose that $|I_i|\le r$ for every $i\in[n]$.
Let $J_1,\ldots,J_m$ be a partition of $[n]$ and let $\mu_1,\ldots,\mu_n$ be nonnegative weights such that
\begin{equation}\label{eq:weighted-avoidance}
 \sum_{i\in J_j}\mu_i\Pr[T_i]\le\frac1{2^{r+1}}
 \quad\text{for every }j\in[m]
 \quad\text{and}\quad
 \sum_{i:\,a\in I_i}\mu_i\Pr[T_i]\le\frac1{2^{r+1}}
 \quad\text{for every index }a.
\end{equation}
Then we have
\[
 \Pr\left[\sum_{i\in J_j}\mu_i\mathbf 1_{T_i}<1
 \text{ for every }j\in[m]\right]>0.
\]
\end{lemma}

\begin{proof}
Introduce distinct new indices $b_1,\ldots,b_m$ and, for each $j\in[m]$, add $b_j$ to $I_i$
for every $i\in J_j$. The coupling condition still holds since any two disjoint index sets
were disjoint before this change. Now $|I_i|\le r+1$ for every $i\in[n]$, and the first
inequality in~\eqref{eq:weighted-avoidance} gives the second one for each new index $b_j$.

Let $I=\bigcup_{i=1}^n I_i$. For $S\subseteq I$ and $j\in[m]$, let
\[
 f_j(S)=\max\left\{0,1-\sum_{i\in J_j:\,I_i\subseteq S}\mu_i\mathbf 1_{T_i}\right\},
 \qquad \Phi(S)=\prod_{k=1}^m f_k(S)
 \qquad\text{and}\qquad Z(S)=\E[\Phi(S)].
\]
Since $\Phi(I)>0$ if and only if $\sum_{i\in J_j}\mu_i\mathbf 1_{T_i}<1$ for every $j\in[m]$,
it suffices to show that $Z(I)>0$.

We prove by induction on $|S|$ that
\[
 Z(S)\ge\tfrac12 Z(S\setminus\{a\})\qquad\text{for every }a\in S.
\]
The assertion is vacuous for $S=\varnothing$. Fix $a\in S$ and let $S'=S\setminus\{a\}$.
Since $0\le f_j(S)\le f_j(S')$ for every $j\in[m]$, replacing the factors in $\Phi(S)$ one at a time gives
\[
 \Phi(S')-\Phi(S)
 \le\sum_{j=1}^m\bigl(f_j(S')-f_j(S)\bigr)\prod_{k\ne j}f_k(S').
\]
For each $j\in[m]$, the difference $f_j(S')-f_j(S)$ is at most the sum of
$\mu_i\mathbf 1_{T_i}$ over all $i\in J_j$ with $a\in I_i\subseteq S$.
For each such $i$, we have $f_j(S\setminus I_i)=1$ since $b_j\in I_i$.
Moreover, $f_k(S')\le f_k(S\setminus I_i)$ for every $k\ne j$ since $S\setminus I_i\subseteq S'$.
Hence
\[
 \Phi(S')-\Phi(S)\le\sum_{i:\,a\in I_i\subseteq S}\mu_i\mathbf 1_{T_i}\Phi(S\setminus I_i).
\]

For each $i$ in the last sum, $\Phi(S\setminus I_i)$ depends only on the indicators of
events $T_{i'}$ with $I_i\cap I_{i'}=\varnothing$.
Under the coupling, each of these indicators can only increase when we condition on $T_i$,
so $\Phi(S\setminus I_i)$ can only decrease. Thus
\[
 \E[\mathbf 1_{T_i}\Phi(S\setminus I_i)]\le\Pr[T_i]Z(S\setminus I_i).
\]
This also holds if $\Pr[T_i]=0$. Since $a\in I_i$ and $|I_i|\le r+1$, we obtain
$S\setminus I_i$ from $S'$ by removing at most $r$ indices. By the induction hypothesis,
$Z(S\setminus I_i)\le2^r Z(S')$. Taking expectations in the bound on $\Phi(S')-\Phi(S)$
and using~\eqref{eq:weighted-avoidance}, we obtain
\[
 Z(S')-Z(S)\le2^r Z(S')\sum_{i:\,a\in I_i}\mu_i\Pr[T_i]
 \le\frac{2^r}{2^{r+1}}Z(S')=\tfrac12 Z(S').
\]
This proves the induction step. It follows that $Z(I)\ge2^{-|I|}Z(\varnothing)=2^{-|I|}>0$,
as desired.
\end{proof}

\subsection{An embedding lemma for palettes}\label{sub:global-statement}

Recall that in a standard palette, a triple is inadmissible if and only if its first two colors lie in the same part.
More generally, we fix the colors in two positions and ask for the probability that a random choice of color for the remaining position makes the triple inadmissible.

Let $\mathcal P=(\mathcal C,\mathcal A,\vec w)$ be a weighted palette and
write $W=W_{\vec w}$.
For $1\le i<j\le3$, let $k$ be the remaining element of $[3]$.
For $c,c'\in\mathcal C$, let $g_{ij}(c,c')$ be the probability that $(c_1,c_2,c_3)\notin\mathcal A$ when $c_i=c$, $c_j=c'$ and $c_k$ is drawn
from $W$.
For instance,
\[
 g_{12}(c,c')=W\{c''\in\mathcal C:(c,c',c'')\notin\mathcal A\}.
\]

As we see from~\eqref{eq:coloring}, the position of the color of a fixed edge of $K_t$ in the ordered triple depends on the choice of the third vertex.
It is therefore convenient to consider all possible permutations of the three colors.
For each $c\in\mathcal C$, we define the \emph{weighted degree} of $c$ by
\[
 g(c)=W^2\bigl\{(c',c'')\in\mathcal C^2: \text{some permutation of }(c,c',c'')\text{ lies outside }\mathcal A\bigr\}.
\]
Thus $g(c)$ is the probability that $c$ and two colors chosen independently from $\mathcal C$ according to $W$ form an inadmissible triple in some order.
We write $g_{\mathcal P}(c)$ when we need to specify the palette.
For each $i<j$, averaging over the two prescribed colors gives
\[
 1-d(\mathcal P) =\sum_{c,c'\in\mathcal C}w_cw_{c'}g_{ij}(c,c') \le\sum_{c\in\mathcal C}w_cg(c) \le6\bigl(1-d(\mathcal P)\bigr),
\]
where the last inequality follows from a union bound over the six permutations.
If $1-d(\mathcal P)=O(1/t)$, then the average weighted degree is also $O(1/t)$.
In the following embedding lemma, we require such a bound for every color. 

\begin{lemma}[Embedding lemma]\label{lem:global}
For every $\eps>0$ there exists $\delta>0$ such that, for all $\kappa\ge1$ and $0<\eta<1$, there is an integer
$t_3=t_3(\eps,\kappa,\eta)$ such that the following holds for all integers $t\ge t_3$.
Let
$\mathcal P=(\mathcal C,\mathcal A,\vec w)$ be a weighted palette with
$g(c)\le\kappa/(t-2)$ for every $c\in\mathcal C$.
For $1\le i<j\le3$, let
\[
 U_{ij}=\{(c,c')\in\mathcal C^2:g_{ij}(c,c')>1-\eta\}.
\]
If the weights of these sets satisfy
\[
 \sum_{1\le i<j\le3} W^2(U_{ij})\le\frac{1+\delta}{t-2}
 \qquad\text{and}\qquad
 \max\{W^2(U_{12}),W^2(U_{23})\}\le\frac{1-\eps}{t-2},
\]
then $K_t^{(3)}$ admits $\mathcal P$.
\end{lemma}

We refer to the elements of $U_{ij}$ as
\emph{$\eta$-nearly forbidden pairs} in positions $i$ and $j$. Thus $W^2(U_{ij})$ is the probability that two colors chosen
independently from $\mathcal C$ according to $W$ form an
$\eta$-nearly forbidden pair in positions $i$ and $j$.
For instance, in a standard palette, $U_{12}$ consists precisely
of the ordered pairs of colors belonging to the same part,
so $W^2(U_{12})=1/(t-2)$.

\subsection{Concentration on two positions} \label{sub:concentration}
In a standard palette, the first two colors of a triple determine whether it is admissible.
More generally, for a set $U\subseteq\mathcal C^2$ of ordered pairs of colors, let $\mathcal A_U$ be the set of triples whose first two colors do not form a pair in $U$, that is,
\[ \mathcal A_U=\{(c_1,c_2,c_3)\in\mathcal C^3:(c_1,c_2)\notin U\}. \]
Here $U$ may contain pairs of the form $(c,c)$ and need not be symmetric.
If $\mathcal B$ is a partition of $\mathcal C$ into $t-2$ parts and $U$ consists of all ordered pairs of colors in the same part of $\mathcal B$, then $\mathcal A_U=\mathcal A_{\mathcal B}$, as defined in ~\eqref{eq:class-palette}.

In this subsection, we will use the contrapositive of \cref{lem:global} to show that if $\mathcal P$ excludes $K_t^{(3)}$ and its density is not much smaller than $1-\frac{1}{t-2}$, then $\mathcal A$ is close to $\mathcal A_U$ for some $U$.

\begin{lemma}\label{lem:concentration}
For every $\eps>0$, there exist $\delta>0$ and an integer $t_4$ such that the following holds for all integers $t\ge t_4$.
Let $\mathcal P=(\mathcal C,\mathcal A,\vec w)$ be a weighted palette excluding $K_t^{(3)}$ with $d(\mathcal P)\ge 1-\frac{1+\delta}{t-2}$. Then
\[
 d(\mathcal P)\le 1-\frac{1-\eps}{t-2}.
\]
Moreover, after reversing $\mathcal P$ if necessary, we can find a set $U\subseteq\mathcal C^2$ of ordered pairs of colors such that
\[
 \left|W_{\vec w}^2(U)-\frac{1}{t-2}\right|\le\frac{\eps}{t-2} \qquad\text{and}\qquad W_{\vec w}^3(\mathcal A\triangle\mathcal A_U)\le\frac{\eps}{t-2}.
\]
\end{lemma}

The density of $\mathcal P$ controls only the average weighted degree, but \cref{lem:global} requires a bound for every color.
Hence, in the following proof, we first remove the colors of large weighted degree and apply \cref{lem:global} to the remaining palette.
We then show that the removed colors have small total weight and deduce the lemma for $\mathcal P$ itself.

\begin{proof}
Let $\delta_{\text{\hyperref[lem:global]{Lem.\,\ref*{lem:global}}}}$ be the constant given by \cref{lem:global} with $\eps/20$, and set
\[
 \eta=\delta=\tfrac14\min\{\frac{\eps}{20},\delta_{\text{\hyperref[lem:global]{Lem.\,\ref*{lem:global}}}}\}.
\]
Choose $t_4\ge t_3(\eps/20,50,\eta)$ sufficiently large that
\[
 \frac{3\cdot 50^2}{(1-\eta)^2(t_4-2)}\le\delta.
\]
Fix $t\ge t_4$, let $\mathcal P$ be a palette as in the statement and write $W=W_{\vec w}$.

\paragraph{Removing colors of large weighted degree.}
Let $X=\{c\in\mathcal C:g(c)>24/(t-2)\}$ and
$\mathcal C'=\mathcal C\setminus X$.
Let $p$ be the probability that a triple of independent colors drawn from
$W$ lies outside $\mathcal A$ and contains a color in $X$.
For each permutation, the probability that the first draw lies in $X$ and
the permuted triple lies outside $\mathcal A$ is at most $p$.
A union bound over the six permutations gives
\[
 \frac{24W(X)}{t-2}\le\sum_{c\in X}w_c g(c)\le 6p
 \le 6\bigl(1-d(\mathcal P)\bigr)\le\frac{6(1+\delta)}{t-2}.
\]
Thus $p\ge4W(X)/(t-2)$ and $W(X)\le(1+\delta)/4 <3/10$.

Let $\mathcal P'=(\mathcal C',\mathcal A',\vec w')$ be the restriction of $\mathcal P$
to $\mathcal C'$, where
\[
 \mathcal A'=\mathcal A\cap(\mathcal C')^3
 \qquad\text{and}\qquad
 w'_c=\frac{w_c}{1-W(X)}\quad(c\in\mathcal C').
\]
A triple of colors in $\mathcal C'$ is admissible in $\mathcal P'$ if and
only if it is admissible in $\mathcal P$.
In particular, $\mathcal P'$ still excludes $K_t^{(3)}$.
Since the weight of each remaining color is multiplied by $1/(1-W(X))$,
every $c\in\mathcal C'$ satisfies
\[
 g_{\mathcal P'}(c)\le\frac{g(c)}{(1-W(X))^2}
 \le\frac{24}{(7/10)^2(t-2)}<\frac{50}{t-2}.
\]
Moreover, the density of $\mathcal P'$ is still at least
$1-\frac{1+\delta}{t-2}$.
Indeed, the inadmissible triples of $\mathcal P$ that avoid $X$ have total weight $1-d(\mathcal P)-p$ under $W$, so
\begin{equation}\label{eq:restricted-density}
 1-d(\mathcal P')=\frac{1-d(\mathcal P)-p}{(1-W(X))^3}
 \le\frac{1+\delta-4W(X)}{(1-W(X))^3(t-2)}\le\frac{1+\delta}{t-2},
\end{equation}
where the last inequality holds since $(1+\delta)(1-W(X))^3\ge(1+\delta)(1-3W(X))\ge1+\delta-4W(X)$.

\paragraph{Applying the embedding lemma.}
For $1\le i<j\le3$, let $U'_{ij}$ be the set of $\eta$-nearly forbidden
pairs in positions $i$ and $j$ for $\mathcal P'$.

\begin{claim} \label{claim:nearly-forbidden}
The sets $U'_{ij}$ satisfy $\sum_{1\le i<j\le3}W_{\vec w'}^2(U'_{ij}) \le\frac{1+4\delta}{t-2}$.
\end{claim}

\begin{proof}[Proof of Claim]
\renewcommand{\qedsymbol}{\ensuremath{\blacksquare}}
Draw $c_1,c_2,c_3$ independently from $W_{\vec w'}$, and let $Y_{ij}$ be
the event that $(c_i,c_j)\in U'_{ij}$ and $(c_1,c_2,c_3)$ is inadmissible.
By the definition of $U'_{ij}$, we have $\Pr[Y_{ij}]\ge(1-\eta)W_{\vec w'}^2(U'_{ij})$.
Each of the three events requires $(c_1,c_2,c_3)$ to be inadmissible, so
their union has probability at most $1-d(\mathcal P')$. Hence, we have
\[
 (1-\eta)\sum_{i<j}W_{\vec w'}^2(U'_{ij})
 \le\sum_{i<j}\Pr[Y_{ij}]
 \le1-d(\mathcal P')+\Pr[Y_{12}\cap Y_{13}]+\Pr[Y_{12}\cap Y_{23}]
 +\Pr[Y_{13}\cap Y_{23}].
\]

It remains to bound the last three probabilities.
Fix $c\in\mathcal C'$ and $i<j$.
For each $c'$ with $(c,c')\in U'_{ij}$, the probability that $(c,c')$ and a third color drawn from $W_{\vec w'}$ form an inadmissible triple in some order is greater than $1-\eta$. Hence, by the definition of $g_{\mathcal P'}(c)$, we have
\[
 W_{\vec w'}\{c'\in\mathcal C':(c,c')\in U'_{ij}\} \le\frac{g_{\mathcal P'}(c)}{1-\eta}\le\frac{50}{(1-\eta)(t-2)},
\]
and the same bound holds for the colors $c'$ with $(c',c)\in U'_{ij}$.
If $Y_{12}$ and $Y_{13}$ both occur, then $(c_1,c_2)\in U'_{12}$ and $(c_1,c_3)\in U'_{13}$.
Since $c_2$ and $c_3$ are independent, conditioning on $c_1$ shows that
$\Pr[Y_{12}\cap Y_{13}]$ is at most the square of this bound.
Conditioning on $c_2$ and on $c_3$ instead, we obtain the same estimate
for $\Pr[Y_{12}\cap Y_{23}]$ and $\Pr[Y_{13}\cap Y_{23}]$, respectively.
Therefore
\[
 (1-\eta)\sum_{i<j}W_{\vec w'}^2(U'_{ij})
 \le1-d(\mathcal P')+\frac{3\cdot50^2}{(1-\eta)^2(t-2)^2}
 \le\frac{1+2\delta}{t-2},
\]
where the last inequality follows from~\eqref{eq:restricted-density} and
our choice of $t_4$.
Since $\eta=\delta\le \eps/80$, we have $1+2\delta\le(1-\eta)(1+4\delta)$, and the claim follows.
\end{proof}

Since $\mathcal P'$ excludes $K_t^{(3)}$ and
$4\delta\le\delta_{\text{\hyperref[lem:global]{Lem.\,\ref*{lem:global}}}}$, \cref{claim:nearly-forbidden} and \cref{lem:global} imply that
\[
 \max\{W_{\vec w'}^2(U'_{12}),W_{\vec w'}^2(U'_{23})\}
 >\frac{1-\eps/20}{t-2}.
\]
Reversing $\mathcal P$ changes neither $X$ nor the weights, and it replaces $U'_{12}$ by
$\{(c,c'):(c',c)\in U'_{23}\}$. Hence, after reversing $\mathcal P$ if necessary, we may assume that
$W_{\vec w'}^2(U'_{12})>\frac{1-\eps/20}{t-2}$.

\paragraph{Returning to the original palette.}
Take $U=U'_{12}\subseteq(\mathcal C')^2\subseteq\mathcal C^2$.
For each $(c_1,c_2)\in U$, a color $c_3$ drawn from $W_{\vec w'}$ satisfies $(c_1,c_2,c_3)\notin\mathcal A$ with probability greater than $1-\eta$.
Since $w_c=(1-W(X))w'_c$ for every $c\in\mathcal C'$, we obtain
\begin{equation}\label{eq:dominance}
 W^3\bigl((U\times\mathcal C')\setminus\mathcal A\bigr)
 \ge\frac{(1-W(X))^3(1-\eta)(1-\eps/20)}{t-2}
 \ge\frac{1-3W(X)-\eta-\eps/20}{t-2}.
\end{equation}
Since all three colors of each triple in $(U\times\mathcal C')\setminus\mathcal A$ lie outside $X$, none of these triples is counted by $p$. Recalling that $p\ge4W(X)/(t-2)$, we obtain
\[
  1-d(\mathcal P)
 \ge p+\frac{1-3W(X)-\eta-\eps/20}{t-2}
 \ge\frac{1+W(X)-\eta-\eps/20}{t-2}.
\]
Since $\eta+\eps/20\le\eps/10<\eps$, this proves the upper bound on
$d(\mathcal P)$.
On the other hand, $1-d(\mathcal P)\le(1+\delta)/(t-2)$ by assumption, so the removed colors have total weight $W(X)\le\delta+\eta+\eps/20\le\eps/10$.
Substituting this bound into \eqref{eq:dominance} and using $\mathcal C'\subseteq\mathcal C$, we obtain
\[
W^3\bigl((U\times\mathcal C)\setminus\mathcal A\bigr)
\ge\frac{1-2\varepsilon/5}{t-2}.
\]
In particular, $W^2(U)$ is at least this large.
Together with \cref{claim:nearly-forbidden}, this gives
\[
 \frac{1-2\eps/5}{t-2}\le W^2(U)=(1-W(X))^2W_{\vec w'}^2(U)
 \le\frac{1+4\delta}{t-2}\le\frac{1+\eps/20}{t-2}.
\]

It remains to bound the symmetric difference. 
Since the complement of $\mathcal A_U$ in $\mathcal C^3$ is $U\times\mathcal C$, we have
\[
\begin{aligned}
 W^3(\mathcal A\triangle\mathcal A_U)
 &=1-d(\mathcal P)+W^2(U)
 -2W^3\bigl((U\times\mathcal C)\setminus\mathcal A\bigr)\\
 &\le\frac{1+\delta}{t-2}
 +\frac{1+\eps/20}{t-2}
 -\frac{2(1-2\eps/5)}{t-2}\le\frac{9\eps}{10(t-2)}
 <\frac{\eps}{t-2},
\end{aligned}
\]
as required.
\end{proof}

\subsection{A partition lemma for weighted graphs}\label{sub:weighted-graphs}
By \cref{lem:concentration}, after reversing $\mathcal P$ if necessary, the set $\mathcal A$ is close to $\mathcal A_U$ for some set $U$ of ordered pairs of colors.
To prove \cref{thm:stable}, however, we need to show that $\mathcal A$ is close to $\mathcal A_{\mathcal B}$ for some balanced partition $\mathcal B$ of the colors into $t-2$ parts.
This amounts to showing that $U$ is close to the set of all ordered pairs of colors in the same part of $\mathcal B$.
Although $U$ need not be symmetric, the latter set is symmetric and forms a disjoint union of $t-2$ cliques with a loop at every vertex.
Thus, in this subsection, we study graphs with weighted vertices and give a sufficient condition for such a graph to be close to a disjoint union of at most $t-2$ cliques.

A \emph{weighted graph} is a pair $(G,\vec w)$, where $G$ is a finite undirected graph on a vertex set $V$, possibly with loops, and $\vec w=(w_v)_{v\in V}$ is a vector of positive weights satisfying $\sum_{v\in V}w_v=1$.
We regard $E(G)$ as the set of all ordered pairs $(u,v)\in V^2$ such that $u$ and $v$ are adjacent.
For $v\in V$, let $N_G(v)$ be the set of vertices adjacent to $v$.
Thus $v\in N_G(v)$ if and only if $v$ has a loop.
Let $W$ be the probability measure on $V$ given by $W(S)=\sum_{v\in S}w_v$ for $S\subseteq V$.
As in~\eqref{eq:product-mass}, we write $W^2$ and $W^3$ for the corresponding product measures on $V^2$ and $V^3$, respectively.
The probability that two vertices drawn independently from $W$ are adjacent is
\[
 W^2(E(G))=\sum_{v\in V}w_v W(N_G(v)).
\]
The \emph{distance} between two weighted graphs $(G,\vec w)$ and $(H,\vec w)$ with the same vertex set and weight vector is $W^2(E(G)\triangle E(H))$.
This is the probability that two vertices drawn independently from $W$ are adjacent in exactly one of the two graphs.

To distribute the weight of a vertex among several parts of a partition, we can \emph{split the vertices} in the same way as the colors of a palette.
We replace each $v\in V$ by a nonempty finite set $S_v$ of copies with positive weights summing to $w_v$.
For every graph on $V$, we let two copies be adjacent if and only if their original vertices are adjacent.
In particular, two copies of $v$, distinct or not, are adjacent if and only if $v$ has a loop.
Since $S_v$ has weight $w_v$ and $S_u\times S_v$ has weight $w_uw_v$ for all $u,v\in V$, splitting preserves $W^2(E(G))$, the weight of every neighborhood and the distance between any two graphs on $V$.
We therefore keep the notation $G$, $V$, $\vec w$ and $W$ after splitting, and we use the same symbol for a subset of $V$ and for the set of all copies of its vertices.

Let $\mathcal B$ be a partition of $V$ into $n$ possibly empty parts $B_1,\ldots,B_n$.
The \emph{partition graph} of $\mathcal B$ is the graph $G_{\mathcal B}$ on $V$ in which two vertices are adjacent if and only if they lie in the same part of $\mathcal B$.
In other words,
\[
 E(G_{\mathcal B})=\bigcup_{i=1}^n B_i\times B_i.
\]
Thus, $G_{\mathcal B}$ is a disjoint union of at most $n$ cliques with a loop at every vertex.
If $n=t-2$ and $\mathcal B$ is balanced, then
\[
 W^2(E(G_{\mathcal B}))=1/(t-2)
 \qquad\text{and}\qquad
 W(N_{G_{\mathcal B}}(v))=1/(t-2)\quad\text{for every }v\in V.
\]
Moreover, if $v_1$ and $v_3$ are both adjacent to $v_2$, then $v_1$ and $v_3$ are also adjacent.

The following lemma shows that any weighted graph satisfying approximate versions of these three properties is close to a partition graph with at most $t-2$ parts.

\begin{lemma}[Partition lemma]\label{lem:partition-graph}
There exists a constant $\mu_2\ge4$ such that the following holds for every $\delta>0$ and every integer $t\ge3$.
Let $(G,\vec w)$ be a weighted graph on $V$, and let $\mathcal T$ be the set of all ordered triples $(v_1,v_2,v_3)$ of vertices, not necessarily distinct, such that
\[
 (v_1,v_2),(v_2,v_3)\in E(G) \qquad\text{and}\qquad (v_1,v_3)\notin E(G).
\]
Suppose that the following three conditions hold:
\begin{props}
\item\label{it:partition-edges}
  $\displaystyle W^2(E(G))\ge\frac{1-\delta}{t-2}$;
\item\label{it:partition-neighborhoods}
  $\displaystyle \sum_{v\in V}w_v
  \left(\sqrt{W(N_G(v))}-\frac{1}{\sqrt{t-2}}\right)^2
  \le\frac{\delta}{t-2}$;
\item\label{it:partition-triples}
  $\displaystyle W^3(\mathcal T)\le\frac{\delta}{(t-2)^2}$.
\end{props}
Then, after splitting vertices if necessary, we can find a partition
$\mathcal B$ of $V$ into at most $t-2$ parts such that
\[
 W^2(E(G)\triangle E(G_{\mathcal B})) \le\frac{\mu_2\delta}{t-2}.
\]
\end{lemma}

The proof of \cref{lem:partition-graph} is based on a simple observation.
Given any ordering of the vertices of a partition graph, two vertices lie in the same part if and only if they have the same first neighbor in this ordering.
Motivated by this observation, we will first order $V$ at random and partition the vertices of $G$ according to their first neighbors.
We then show that, for a suitable ordering, the graph obtained by making each part a clique is close to $G$.

\begin{proof}
Fix $\delta>0$, $t\ge3$, and let $(G,\vec w)$ be a weighted graph as in the statement.
Let $X=\{v\in V:W(N_G(v))<1/(2(t-2))\}$. Then for each $v\in X$, we have
\[ \left(\sqrt{W(N_G(v))}-\frac{1}{\sqrt{t-2}}\right)^2 > \frac{1}{t-2}\left(1 - \frac{1}{\sqrt 2}\right)^2 > \frac{1}{12(t-2)}.
\]
It follows from~\ref{it:partition-neighborhoods} that $W(X)\le12\delta$.

We now choose a random ordering of $V$ as follows.
We draw vertices independently according to $W$ until every vertex has appeared and order the vertices by their first appearance.
Then, for every nonempty set $S\subseteq V$, each $v\in S$ is the first vertex of $S$ with probability $w_v/W(S)$.

Since every vertex $v\in V\setminus X$ has at least one neighbor, we may define $f(v)$ to be the first vertex of $N_G(v)$.
We next partition $V\setminus X$ into parts according to the value of $f$.
Let $H$ be the random graph on $V$ in which every vertex in $X$ is isolated and two vertices in $V\setminus X$ are adjacent if and only if they lie in the same part. In other words,
\[
 E(H)=\{(v_1,v_2)\in(V\setminus X)^2:f(v_1)=f(v_2)\}.
\]

\begin{claim}\label{claim:partition-distance}
There exists an ordering of $V$ for which the resulting graph $H$ satisfies
\[
 W^2(E(G)\triangle E(H))\le\frac{24\delta}{t-2}.
\]
\end{claim}

\begin{proof}[Proof of Claim]
\renewcommand{\qedsymbol}{\ensuremath{\blacksquare}}
Since every vertex in $X$ is isolated in $H$, the pairs in $E(G)\triangle E(H)$ with at least one vertex in $X$ are edges of $G$.
By the definition of $X$, the total weight of these edges is at most
\begin{equation} \label{eq:X-bound}
 2\sum_{v\in X}w_vW(N_G(v))\le\frac{W(X)}{t-2}\le\frac{12\delta}{t-2}.
\end{equation}
It therefore suffices to show that, for the random ordering defined above, the pairs in $E(G)\triangle E(H)$ with both vertices in $V\setminus X$ have expected total weight at most $12\delta/(t-2)$.

Fix $v_1,v_3\in V\setminus X$, not necessarily distinct.
Then the set $N_G(v_1)\cup N_G(v_3)$ has weight at least $1/(2(t-2))$.
Suppose that $v_2$ is the first vertex of $N_G(v_1)\cup N_G(v_3)$.
Then $v_2=f(v_1)$ or $v_2=f(v_3)$, and $v_2$ is adjacent to both $v_1$ and $v_3$ in $G$ if and only if $f(v_1)=f(v_3)$, that is, $(v_1,v_3)\in E(H)$.
If $(v_1,v_3)\in E(H)\setminus E(G)$, then $v_2$ is adjacent to both $v_1$ and $v_3$ in $G$, so $(v_1,v_2,v_3)\in \mathcal T$.
If $(v_1,v_3)\in E(G)\setminus E(H)$, then $v_2$ is adjacent to exactly one of $v_1$ and $v_3$ in $G$, so $(v_2,v_1,v_3)\in \mathcal T$ or $(v_1,v_3,v_2)\in \mathcal T$.
Each vertex $v_2\in N_G(v_1)\cup N_G(v_3)$ is the first vertex of this set with probability at most $2(t-2)w_{v_2}$. Hence
\[
 \Pr\bigl[(v_1,v_3)\in E(G)\triangle E(H)\bigr]
 \le 2(t-2)W\{v_2\in V:\text{some permutation of }
 (v_1,v_2,v_3)\text{ lies in }\mathcal T\}.
\]
Multiplying both sides by $w_{v_1}w_{v_3}$ and summing over all $v_1,v_3\in V\setminus X$, the left-hand side gives the expected total weight of the pairs in $E(G)\triangle E(H)$ with both vertices outside $X$. And the right-hand side counts each triple in $\mathcal T$ at most six times, weighted by $2(t-2)$.
Hence, we obtain
\[
 \E\bigl[W^2\bigl((E(G)\triangle E(H))\cap(V\setminus X)^2\bigr)\bigr]
 \le2(t-2)\cdot6W^3(\mathcal T)\le\frac{12\delta}{t-2},
\]
where the last inequality follows from~\ref{it:partition-triples}.
Combining this with~\eqref{eq:X-bound}, we can find an ordering that satisfies the claimed bound.
\end{proof}

Fix an ordering as in \cref{claim:partition-distance} and index the resulting
parts of $V\setminus X$ so that $W(V_1)\ge\cdots\ge W(V_n)$, adding empty
parts if necessary to ensure that $n\ge t-2$.

\begin{claim}\label{claim:partition-tail}
The parts $V_i$ with $i>t-2$ have total weight at most $165\delta$.
\end{claim}

\begin{proof}[Proof of Claim]
\renewcommand{\qedsymbol}{\ensuremath{\blacksquare}}
By~\ref{it:partition-edges} and \cref{claim:partition-distance}, we have
\[
 \sum_{i=1}^n W(V_i)^2=W^2(E(H))
 \ge W^2(E(G))-\frac{24\delta}{t-2}\ge\frac{1-25\delta}{t-2}.
\]
For every $x_1,x_2\ge0$, we have $(\sqrt{x_1}-\sqrt{x_2})^2\le |x_1-x_2|$. Hence
\[
 \sum_{v\in V}w_v\left(\sqrt{W(N_H(v))}-\sqrt{W(N_G(v))}\right)^2
 \le W^2(E(G)\triangle E(H))\le\frac{24\delta}{t-2}.
\]
Since $N_H(v)=V_i$ for every $v\in V_i$, by~\ref{it:partition-neighborhoods} and Minkowski's inequality we obtain
\begin{align}
 &\sum_{i=1}^n W(V_i)\left(\sqrt{W(V_i)}-\frac{1}{\sqrt{t-2}}\right)^2
 =\sum_{v\in V\setminus X}w_v
 \left(\sqrt{W(N_H(v))}-\frac{1}{\sqrt{t-2}}\right)^2\notag\\
\le~& \left[
 \left(\sum_{v\in V}w_v\left(\sqrt{W(N_H(v))}-\sqrt{W(N_G(v))}\right)^2\right)^{1/2}
 +\left(\sum_{v\in V}w_v\left(\sqrt{W(N_G(v))}-\frac{1}{\sqrt{t-2}}\right)^2\right)^{1/2}
 \right]^2\notag\\
\le~& \left(\sqrt{\frac{24\delta}{t-2}}+\sqrt{\frac{\delta}{t-2}}\right)^2
 \le\frac{35\delta}{t-2}.\label{eq:partition-root-deviation}
\end{align}

Set $y=\sum_{i>t-2}W(V_i)$ and $a=(t-2)W(V_{t-2})$.
Then, we have $a\le1$, $W(V_i)\ge a/(t-2)$ for every $i \le t-2$ and $W(V_i)\le a/(t-2)$ for every $i>t-2$. Hence
\begin{align}
 & \sum_{i=1}^{t-2}\left(W(V_i)-\frac{1}{t-2}\right)^2 =\sum_{i=1}^n W(V_i)^2-\sum_{i>t-2}W(V_i)^2
 -\frac{2}{t-2}\sum_{i=1}^{t-2}W(V_i)+\frac{1}{t-2}\notag\\
 \ge~ &\frac{1-25\delta}{t-2}-\frac{ay}{t-2}
 -\frac{2(1-y)}{t-2}+\frac{1}{t-2} =\frac{(2-a)y-25\delta}{t-2}.
 \label{eq:partition-squared-deviation}
\end{align}
For every $i\le t-2$, we have
\begin{equation}\label{eq:partition-first-parts}
 a\left(\sqrt{W(V_i)}+\frac{1}{\sqrt{t-2}}\right)^2
 \le 2a\left(W(V_i)+\frac{1}{t-2}\right)
 \le 4W(V_i).
\end{equation}
For every $i>t-2$, we have
\begin{equation}\label{eq:partition-remaining-parts}
 \frac{(1-a)^2}{t-2}
 \le(t-2)\left(\frac{1}{t-2}-W(V_i)\right)^2
 \le4\left(\sqrt{W(V_i)}-\frac{1}{\sqrt{t-2}}\right)^2.
\end{equation}
We multiply~\eqref{eq:partition-first-parts} by $\bigl(\sqrt{W(V_i)}-1/\sqrt{t-2}\bigr)^2$ for $i\le t-2$ and~\eqref{eq:partition-remaining-parts} by $W(V_i)$ for $i>t-2$.
Summing over all $i\in[n]$, we obtain
\[
\begin{aligned}
 \frac{140\delta}{t-2}
 &\overset{\text{\eqref{eq:partition-root-deviation}}}{\ge}
 4\sum_{i=1}^n W(V_i)
 \left(\sqrt{W(V_i)}-\frac{1}{\sqrt{t-2}}\right)^2 \ge a\sum_{i=1}^{t-2}\left(W(V_i)-\frac{1}{t-2}\right)^2
 +\frac{(1-a)^2y}{t-2}\\
 &\overset{\text{\eqref{eq:partition-squared-deviation}}}{\ge}
 \frac{a\bigl((2-a)y-25\delta\bigr)}{t-2}+\frac{(1-a)^2y}{t-2} =\frac{y-25a\delta}{t-2}
 \ge\frac{y-25\delta}{t-2}.
\end{aligned}
\]
Thus $\sum_{i>t-2}W(V_i) = y\le165\delta$, as claimed.
\end{proof}

Let $Y=V\setminus(V_1\cup\cdots\cup V_{t-2})$.
Since $Y$ is the union of $X$ and the parts $V_i$ with $i>t-2$,
\cref{claim:partition-tail} gives $W(Y)\le W(X)+165\delta\le177\delta$.
We split each vertex in $Y$ into $t-2$ copies of equal weight and add one copy to each of the sets $V_1,\ldots,V_{t-2}$.
Let $\mathcal B=\{B_1,\ldots,B_{t-2}\}$ be the resulting partition of $V$, where $V_i\subseteq B_i$ for every $i\in[t-2]$.
Then $W(B_i\setminus V_i)=W(Y)/(t-2)$ for every $i\in[t-2]$.

It remains to compare $H$ with $G_{\mathcal B}$.
These graphs differ only in pairs that contain a vertex in $Y$.
Every such pair in $E(H)$ lies in $V_i\times V_i$ for some $i>t-2$.
Since $W(V_i)\le1/(t-2)$ for these $i$, the total weight of these pairs is at most $W(Y)/(t-2)$.
The pairs in $E(G_{\mathcal B})$ that contain a vertex in $Y$ have total weight at most
\[
 2\sum_{i=1}^{t-2}W(B_i\setminus V_i)W(B_i)
 =\frac{2W(Y)}{t-2}\sum_{i=1}^{t-2}W(B_i)=\frac{2W(Y)}{t-2}.
\]
Therefore, taking $\mu_2 = 555$, we have
\[
 W^2(E(G)\triangle E(G_{\mathcal B}))
 \le W^2(E(G)\triangle E(H))+W^2(E(H)\triangle E(G_{\mathcal B}))
 \le\frac{24\delta+3W(Y)}{t-2}\le\frac{\mu_2\delta}{t-2},
\]
as required.
\end{proof}

\subsection{Partitioning the colors}\label{sub:partition}

We now return to the set $U$ given by \cref{lem:concentration}.
In this subsection, we will show that $U$ is close to a partition graph with $t-2$ parts.

\begin{lemma}\label{lem:asym-partition}
For every $\eps>0$, there exist $\delta>0$ and an integer $t_5$ such that
the following holds for all integers $t\ge t_5$.
Let $\mathcal P=(\mathcal C,\mathcal A,\vec w)$ be a weighted palette excluding $K_t^{(3)}$
and let $U\subseteq\mathcal C^2$ be a set of ordered pairs of colors such that
\[
 W_{\vec w}^2(U)\le\frac{1+\delta}{t-2}
 \qquad\text{and}\qquad
 W_{\vec w}^3(\mathcal A_U\setminus\mathcal A)\le\frac{\delta}{t-2}.
\]
Then we can split the colors of $\mathcal P$ to obtain a weighted palette
$\mathcal P'=(\mathcal C',\mathcal A',\vec w')$ and a partition
$\mathcal B=\{B_1,\ldots,B_{t-2}\}$ of $\mathcal C'$ into possibly empty parts such that
\[
 \sum_{i=1}^{t-2}\left(W_{\vec w'}(B_i)-\frac{1}{t-2}\right)^2\le\frac{\eps}{t-2}
 \qquad\text{and}\qquad
 W_{\vec w'}^2\bigl(U'\triangle E(G_{\mathcal B})\bigr)\le\frac{\eps}{t-2},
\]
where $U'$ consists of the ordered pairs of copies whose original colors form a pair in $U$.
\end{lemma}

Note that in \cref{lem:partition-graph} we gave sufficient conditions for an undirected weighted graph to be close to a partition graph.
Here, however, the set $U$ of ordered pairs need not be symmetric.
We therefore construct an undirected weighted graph $G$ from $U$ first.
We then show that a suitably sized random sample of vertices from $G$ is unlikely to contain a large independent set.
After deleting the edges of $G$ incident to vertices of large neighborhood weight, we can apply \cref{lem:partition-graph} to the resulting graph to obtain the desired partition.

\begin{proof}
Let $\mu_2$
be the constant from \cref{lem:partition-graph} and choose an integer $N\ge4$ such that
\[
 N\ge \frac{10^7\mu_2}{\eps}.
\]
Then set $\delta=(8N)^{-33}$ and $t_5=20N^2$.
Fix $t\ge t_5$ and let $\mathcal P$ and $U$ be as in the statement.

We first construct an undirected weighted graph $G$ from $U$ as follows.
We split each color $c\in\mathcal C$ into $N$ copies $(c,1),\ldots,(c,N)$ of weight $\frac{w_c}N$ and call $\ell$ the \emph{level} of the copy $(c,\ell)$.
Let $V=\mathcal C\times[N]$ be the set of all copies and let
$\widehat w=(\widehat w_v)_{v\in V}$ be the vector of their weights.
Let $G$ be the graph on $V$ in which $(c,\ell)$ and $(c',\ell')$ are adjacent if and only if
\[
 \ell\le \ell'\ \text{ and }\ (c,c')\in U
 \qquad\text{or}\qquad
 \ell\ge \ell'\ \text{ and }\ (c',c)\in U.
\]
Since $\delta\le 1/N$, we have
\begin{align} \label{eq:ranked-edges}
 W_{\widehat w}^2(E(G)) &= \sum_{((c,\ell),(c',\ell'))\in E(G)} \widehat w_{(c,\ell)} \widehat w_{(c',\ell')} 
\le \sum_{(c,c')\in U}\sum_{1\le\ell\le\ell'\le N}
 \frac{w_cw_{c'}}{N^2}
 +\sum_{(c',c)\in U}\sum_{1\le\ell'\le\ell\le N}
 \frac{w_cw_{c'}}{N^2} \notag \\
 &=\frac{2\binom{N+1}{2}}{N^2}
 \sum_{(c,c')\in U}w_cw_{c'} =\Bigl(1+\frac1N\Bigr)W_{\vec w}^2(U) \le \frac{(1+1/N)(1+\delta)}{t-2} \le \frac{1+ 3/N}{t-2}.
\end{align}

Let $S$ be a random sample of $N(t-2)$ vertices of $G$ drawn independently
according to $W_{\widehat w}$. We regard different occurrences of the same
vertex as distinct elements of $S$.
For each $x\in S$, let $v_x=(c_x,\ell_x)$ be the corresponding vertex of $G$.
Thus $c_x$ has distribution $W_{\vec w}$ and $\ell_x$ is uniform on $[N]$,
with all these choices independent.
Let $G_S$ be the random graph on $S$ in which two distinct sampled vertices $x$ and $y$
are adjacent if and only if $v_x$ and $v_y$ are adjacent in $G$.
Write $\alpha(G_S)$ for its independence number. Then we have the following claim.

\begin{claim}\label{claim:independence-number}
We have $\Pr\bigl[\alpha(G_S)\ge(1+\frac1N)(t-2)\bigr]<\frac1{N^2}$.
\end{claim}

\begin{proof}[Proof of Claim]
\renewcommand{\qedsymbol}{\ensuremath{\blacksquare}}
We will prove this claim by contradiction. Suppose that the probability above is at least $\frac1{N^2}$.
We will construct an edge-coloring $\chi$ of $K_t$ satisfying~\eqref{eq:coloring}.
This will show that $K_t^{(3)}$ admits $\mathcal P$, a contradiction.

\paragraph{Bounding the number of deletions.}
For each $i\in[2(t-1)]$, we independently draw $N(t-2)$ vertices of $G$ according to
$W_{\widehat w}$ to form a sample $S_i$.
We distinguish occurrences of the same vertex both within and across samples.
For $i<j$, let
\[
 \mathcal S_{ij}=\bigl\{(x,y,z)\in S_i^2\times S_j:
 x\ne y,\; (c_x,c_y,c_z)\in\mathcal A_U\setminus\mathcal A\bigr\}.
\]
For distinct $x,y\in S_i$ and any $z\in S_j$, the colors $c_x,c_y,c_z$ are independent
with common distribution $W_{\vec w}$. Thus
\[
 \Pr[(x,y,z)\in\mathcal S_{ij}]=W_{\vec w}^3(\mathcal A_U\setminus\mathcal A).
\]
Summing over at most $N^3(t-2)^3$ such triples and using $\delta=(8N)^{-33}$, we obtain
\[
 \E[|\mathcal S_{ij}|]\le N^3(t-2)^3W_{\vec w}^3(\mathcal A_U\setminus\mathcal A)
 \le\delta N^3(t-2)^2=\frac{(t-2)^2}{8^{33}N^{30}}.
\]

Let $\beta=\frac{(t-2)^2}{(8N)^{12}}$ and let $\tau_{ij}$ be the minimum number of vertices
whose deletion from $S_i\cup S_j$ leaves at most $\beta$ triples in $\mathcal S_{ij}$.
Fix a triple $e=(x,y,z)$ with $\Pr[e\in\mathcal S_{ij}]>0$, and let $\tau^e$ be the
minimum number of vertices in $(S_i\cup S_j)\setminus\{x,y,z\}$ whose deletion leaves
at most $\beta$ triples in $\mathcal S_{ij}$ that avoid $x$, $y$ and $z$.
Then $\tau^e\le\tau_{ij}\le\tau^e+3$, since we may also delete $x$, $y$ and $z$.
As $\tau^e$ does not depend on the colors of $x$, $y$ and $z$, it is independent of
the event $e\in\mathcal S_{ij}$. Hence
\[
 \E[\tau_{ij}\mid e\in\mathcal S_{ij}]\le\E[\tau^e]+3\le\E[\tau_{ij}]+3.
\]
Since $\tau_{ij}=0$ whenever $|\mathcal S_{ij}|\le\beta$, we obtain
\[
 \beta\,\E[\tau_{ij}] \le\E\bigl[\tau_{ij}|\mathcal S_{ij}| \bigr] =\sum_e\Pr[e\in\mathcal S_{ij}]\,\E[\tau_{ij}\mid e\in\mathcal S_{ij}] \le\E[|\mathcal S_{ij}|]\,(\E[\tau_{ij}]+3),
\]
where the sum is over all triples $e$ with $\Pr[e\in\mathcal S_{ij}]>0$.
Rearranging gives
\[
 \E[\tau_{ij}]\le\frac{3\E[|\mathcal S_{ij}|]}{\beta-\E[|\mathcal S_{ij}|]}
 \le\frac{6\E[|\mathcal S_{ij}|]}{\beta}\le\frac6{8^{21}N^{18}}.
\]

\paragraph{Choosing $t-1$ samples.}
For each $i\in[2(t-1)]$, let $\mathcal E_i$ be the event that
$\alpha(G_{S_i})\ge(1+\frac1N)(t-2)$, and let $\mathcal E=\bigcap_{i=1}^{2(t-1)}\mathcal E_i$.
By our assumption, $\Pr[\mathcal E_i]\ge1/N^2$ for every $i$.
Since the samples are independent and $\tau_{ij}$ depends only on $S_i$ and $S_j$, we have
\[
 \E[\tau_{ij}\mid\mathcal E]
 =\E[\tau_{ij}\mid\mathcal E_i\cap\mathcal E_j]
 \le\frac{\E[\tau_{ij}]}{\Pr[\mathcal E_i]\Pr[\mathcal E_j]}
 \le N^4\E[\tau_{ij}]\le\frac6{8^{21}N^{14}}.
\]
For each $i$, let $\tau_i=\sum_{j<i}\tau_{ji}+\sum_{j>i}\tau_{ij}$. By Markov's inequality,
\[
 \Pr\left[\tau_i>\frac{t-2}{8N}\,\middle|\,\mathcal E\right]
 \le\frac{8N}{t-2}\,\E[\tau_i\mid\mathcal E]
 \le\frac{8N}{t-2}\cdot\frac{6(2t-3)}{8^{21}N^{14}}<\frac12.
\]
Thus, given $\mathcal E$, each of the $2(t-1)$ indices $i$ satisfies
$\tau_i\le (t-2)/(8N)$ with probability greater than $1/2$.
By linearity of expectation, the expected number of such indices exceeds
$2(t-1)\cdot\frac12=t-1$.
We can therefore choose the samples so that $\mathcal E$ holds and select $t-1$ indices
satisfying this bound. By discarding the other samples and relabeling the selected ones
in their original order, we may assume without loss of generality that the selected
indices are $1,\ldots,t-1$.

For each $1\le i<j\le t-1$, choose a set of $\tau_{ij}$ vertices
whose deletion leaves at most $\beta$ triples in $\mathcal S_{ij}$.
Deleting the union of these sets removes at most $\tau_i\le(t-2)/(8N)$ vertices
from each retained sample $S_i$.
We continue to write
$S_i$ and $\mathcal S_{ij}$ for the remaining samples and triples, respectively.
Then
\begin{equation}\label{eq:few-triples}
 |\mathcal S_{ij}|\le\frac{(t-2)^2}{(8N)^{12}}\qquad\text{for all }1\le i<j\le t-1.
\end{equation}

\paragraph{Constructing a random coloring.}
Let $\mathcal S$ be the union of the sets $\mathcal S_{ij}$.
Since we deleted at most $(t-2)/(8N)$ vertices from each sample, we can still choose
an independent set of at least $(1+\frac7{8N})(t-2)$ vertices in each $G_{S_i}$.
From each independent set we discard all vertices that lie in more than
$\frac{(t-2)^2}{(8N)^6}$ triples in $\mathcal S$.
By~\eqref{eq:few-triples}, at most $\frac{(t-2)^3}{(8N)^{12}}$ triples in $\mathcal S$
meet $S_i$, each in at most two vertices. Thus we discard at most
$\frac{2(t-2)}{(8N)^6}$ vertices from each independent set.
We then partition the remaining vertices of each set into level classes, one for each level,
and discard every level class with fewer than $\frac{t-2}{8N^2}$ vertices.
Let $R_i\subseteq S_i$ be the set of vertices that we keep.
Since there are at most $N$ level classes, $|R_i|$ is at least
\[
 \Bigl(1+\frac7{8N}-\frac{2}{(8N)^6}-\frac1{8N}\Bigr)(t-2)
 \ge\Bigl(1+\frac1{2N}\Bigr)(t-2)\ge t-1.
\]

For each $i\in[t-1]$, we order $R_i$ by nondecreasing level,
breaking ties uniformly at random and independently
for each $i$ and each level. Then, we denote the first $t-i$ vertices in this order by $x_{i,i+1},\ldots,x_{i,t}$.
We define an edge-coloring $\chi$ of $K_t$ by
\[
 \chi(ij)=c_{x_{i,j}}\qquad\text{for all }1\le i<j\le t.
\]

For $i<j<k$, the vertices $x_{i,j}$ and $x_{i,k}$ are distinct and nonadjacent
in $G_{S_i}$, and $\ell_{x_{i,j}}\le\ell_{x_{i,k}}$. Hence
$(\chi(ij),\chi(ik))\notin U$ by the definition of $G$.
Consequently, $(\chi(ij),\chi(ik),\chi(jk))$ is admissible if and only if
\[
 (x_{i,j},x_{i,k},x_{j,k})\notin\mathcal S_{ij}.
\]
It remains to show that, with positive probability, this condition holds
simultaneously for all $1\le i<j<k\le t$.

\paragraph{Applying the local lemma.}
For $1\le i<j<k\le t$ and $(x,y,z)\in\mathcal S_{ij}$, consider the event
\[
 \{x_{i,j}=x,\ x_{i,k}=y,\ x_{j,k}=z\}.
\]
We take all such events of positive probability as the bad events in \cref{lem:lopsided-lll}.
Let $D$ be the graph on these events in which two distinct events are adjacent
if and only if they share an edge of $K_t$ or a sampled vertex.

To verify negative dependency, let $\varphi$ be the map that sends each edge $ij$ of
$K_t$ with $i<j$ to the vertex $x_{i,j}$.
Fix $i\in[t-1]$ and a level $\ell$.
Since we order the vertices by nondecreasing level, the set of edges $ij$ with $j>i$ that
$\varphi$ sends to vertices of level $\ell$ does not depend on how ties are broken.
As ties are broken uniformly at random, the restriction of $\varphi$ to this set is a
uniformly random injection into the set of vertices of level $\ell$ in $R_i$.
For different pairs $(i,\ell)$, these injections are independent and have disjoint
domains and disjoint codomains.
Each bad event prescribes the images under $\varphi$ of the three edges of a triangle.
Hence $D$ is a negative dependency graph by \cref{lem:random-injections}.

It remains to verify the probability bound in \cref{lem:lopsided-lll}.
Each edge of $K_t$ lies in $t-2$ triangles, so by~\eqref{eq:few-triples} at most
$\frac{(t-2)^3}{(8N)^{12}}$ bad events involve a given edge.
Each sampled vertex used in a bad event lies in at most $\frac{(t-2)^2}{(8N)^6}$ triples
in $\mathcal S$, and each triple in $\mathcal S_{ij}$ gives at most one bad event
for each $k>j$. Thus at most $\frac{(t-2)^3}{(8N)^6}$ bad events involve a given
sampled vertex. Since each bad event $T$ involves three edges and three sampled
vertices, we have
\[
 |N_D(T)|\le\frac{3(t-2)^3}{(8N)^{12}}+\frac{3(t-2)^3}{(8N)^6}
 \le\frac{6(t-2)^3}{(8N)^6}.
\]
Since $t\ge t_5$, every nonempty level class of each $R_i$ has at least $\frac{t-2}{8N^2}\ge2$ vertices.
Each bad event prescribes the images of three edges, at most two of them under the same
injection. For a uniformly random injection into a set of $s\ge2$ vertices, two prescribed
images have probability $\frac1{s(s-1)}\le\frac2{s^2}$. Thus
$\Pr[T]\le\frac{2(8N^2)^3}{(t-2)^3}\le\frac14$ for every bad event $T$, and hence
\[
 \prod_{T'\in N_D(T)}\bigl(1-2\Pr[T']\bigr) \ge1-\sum_{T'\in N_D(T)}2\Pr[T'] \ge1-\frac{6(t-2)^3}{(8N)^6}\cdot\frac{4(8N^2)^3}{(t-2)^3}
 =1-\frac3{64}>\frac12.
\]
Take the parameter $2\Pr[T]$ for each bad event $T$.
The condition in \cref{lem:lopsided-lll} is then satisfied, so with positive
probability none of the bad events occurs.
This gives the required coloring $\chi$.
\end{proof}

Let $\tilde{G}$ be the graph obtained from $G$ by deleting all edges incident
to vertices $v$ with $W_{\widehat w}(N_G(v))>2/(t-2)$. We keep the vertex set
and all vertex weights unchanged.

By \cref{claim:independence-number}, the probability that $\alpha(G_S)$ is at least
$(1+1/N)(t-2)$ is less than $1/N^2$. We now use this bound together with~\eqref{eq:ranked-edges}
to show that $\tilde{G}$ is close to a partition graph with at most~$t-2$~parts.

\begin{claim}\label{claim:ranked-graph}
The weighted graph $(\tilde{G},\widehat w)$ satisfies the three hypotheses of
\cref{lem:partition-graph}
with parameter $\delta^*=2700/N$.
\end{claim}

\begin{proof}[Proof of Claim]
\renewcommand{\qedsymbol}{\ensuremath{\blacksquare}}
Choose an order $\prec$ on $V(G_S)$ uniformly at random, independently of the colors and levels. Define
\[
 I=\{x\in V(G_S): x\prec y\text{ for every }y\in N_{G_S}(x)\}.
\]
Let $J$ consist of all vertices $x$ such that exactly one neighbor of $x$
precedes $x$ and this neighbor lies outside $I$.
Then $I$ is an independent set.
No vertex in $J$ has a neighbor in $I$, since such a neighbor would be the only one that
precedes it.
Moreover, $J$ induces a forest, since the last vertex of a cycle would be preceded by two of
its neighbors.
Hence $J$ contains an independent set of size at least $\frac12|J|$, and we have
$\alpha(G_S)\ge|I|+\frac12|J|$.
Since $\alpha(G_S)\le N(t-2)$, \cref{claim:independence-number} gives
\begin{equation}\label{eq:independence-bound}
 \E[|I|]+\tfrac12\,\E[|J|]\le\E[\alpha(G_S)]
 \le\Bigl(1+\frac1N\Bigr)(t-2)+\frac{t-2}{N}=\Bigl(1+\frac2N\Bigr)(t-2).
\end{equation}

Let $s_v=(t-2)W_{\widehat w}(N_G(v))+\frac1N$ for every $v\in V$.
Conditional on $v_x=v$, the expected number of neighbors of $x$ in $G_S$ is at most
$N(t-2)W_{\widehat w}(N_G(v))=Ns_v-1$.
Given $G_S$, each vertex in $\{x\}\cup N_{G_S}(x)$ is equally likely to come first,
so $\Pr[x\in I\mid G_S]=1/(d_{G_S}(x)+1)$.
By Jensen's inequality, $\Pr[x\in I\mid v_x=v]\ge 1/(Ns_v)$.
Averaging over $v$ and summing over $x\in S$ gives
\begin{equation}\label{eq:first-labels}
 \E[|I|]\ge N(t-2)\sum_{v\in V}\frac{\widehat w_v}{Ns_v}
 =(t-2)\sum_{v\in V}\frac{\widehat w_v}{s_v}.
\end{equation}
By~\eqref{eq:ranked-edges}, \eqref{eq:independence-bound} and~\eqref{eq:first-labels}, we
have
\[
 \sum_{v\in V}\widehat w_vs_v=(t-2)W_{\widehat w}^2(E(G))+\frac1N\le1+\frac4N
 \qquad\text{and}\qquad
 \sum_{v\in V}\frac{\widehat w_v}{s_v}\le1+\frac2N.
\]
The product of these two sums is at least one by the Cauchy--Schwarz inequality, so
\begin{equation}\label{eq:degree-sums}
 \sum_{v\in V}\widehat w_vs_v\ge\frac1{1+2/N}\ge1-\frac2N
 \qquad\text{and}\qquad
 \sum_{v\in V}\frac{\widehat w_v}{s_v}\ge\frac1{1+4/N}\ge1-\frac4N.
\end{equation}
By the first bound in~\eqref{eq:degree-sums},
\[
 W_{\widehat w}^2(E(G))
 =\frac{1}{t-2}\left(\sum_{v\in V}\widehat w_vs_v-\frac1N\right)
 \ge\frac{1-3/N}{t-2}.
\]
Thus $(G,\widehat w)$ satisfies condition~\ref{it:partition-edges} of
\cref{lem:partition-graph} with parameter $3/N$.

We next verify~\ref{it:partition-neighborhoods} for $(G,\widehat w)$.
For each $v\in V$, we have
\[
 \begin{aligned}
 \left(\sqrt{(t-2)W_{\widehat w}(N_G(v))}-1\right)^2
 &=\left(\sqrt{s_v-\frac1N}-1\right)^2
 =\frac{(s_v-1-1/N)^2}{(\sqrt{s_v-1/N}+1)^2}\\
 &\le\frac{2(s_v-1)^2}{s_v}+\frac{2}{N^2}
 =2\left(s_v-2+\frac1{s_v}+\frac1{N^2}\right),
 \end{aligned}
\]
where we used $(\sqrt{s_v-1/N}+1)^2\ge\max\{1,s_v\}$.
Multiplying by $\widehat w_v/(t-2)$ and summing over $v\in V$, we obtain
\begin{equation}\label{eq:ranked-neighborhoods}
\begin{aligned}
 \sum_{v\in V}\widehat w_v
 \left(\sqrt{W_{\widehat w}(N_G(v))}-\frac{1}{\sqrt{t-2}}\right)^2 &  \le\frac{2}{t-2}\sum_{v\in V}\widehat w_v
 \left(s_v-2+\frac1{s_v}+\frac1{N^2}\right)\\
 &\le\frac{2}{t-2}\left(\frac6N+\frac1{N^2}\right)
 \le\frac{13}{N(t-2)}.
\end{aligned}
\end{equation}

We now pass from $G$ to $\tilde{G}$. For each vertex $v$ with
$W_{\widehat w}(N_G(v))>2/(t-2)$, we have
\[
 W_{\widehat w}(N_G(v))
 \le 12\left(\sqrt{W_{\widehat w}(N_G(v))}-\frac1{\sqrt{t-2}}\right)^2.
\]
Summing over these vertices with weights $\widehat w_v$ and using~\eqref{eq:ranked-neighborhoods},
we obtain
\begin{equation}\label{eq:deleted-edges}
 W_{\widehat w}^2(E(G)\setminus E(\tilde{G}))
 \le 2\cdot12\cdot\frac{13}{N(t-2)}=\frac{312}{N(t-2)},
\end{equation}
where the factor of two accounts for both orders of each deleted edge.
It follows that
\[
 (t-2)W_{\widehat w}^2(E(\tilde{G}))\ge1-\frac3N-\frac{312}N=1-\frac{315}N.
\]

Since $N_{\tilde{G}}(v)\subseteq N_G(v)$ for every $v\in V$, we have
\[
 \begin{aligned}
 &\sum_{v\in V}\widehat w_v
 \left(\sqrt{W_{\widehat w}(N_G(v))}-\sqrt{W_{\widehat w}(N_{\tilde{G}}(v))}\right)^2\\
 \le & \sum_{v\in V}\widehat w_v
 \bigl(W_{\widehat w}(N_G(v))-W_{\widehat w}(N_{\tilde{G}}(v))\bigr)
 =W_{\widehat w}^2(E(G)\setminus E(\tilde{G})).
 \end{aligned}
\]
By~\eqref{eq:ranked-neighborhoods} and Minkowski's inequality, we obtain
\[
 \begin{aligned}
 &\sum_{v\in V}\widehat w_v
 \left(\sqrt{W_{\widehat w}(N_{\tilde{G}}(v))}-\frac1{\sqrt{t-2}}\right)^2 \le\left(\sqrt{\frac{13}{N(t-2)}}+\sqrt{\frac{312}{N(t-2)}}\right)^2
 \le\frac{455}{N(t-2)}.
 \end{aligned}
\]
Thus $(\tilde{G},\widehat w)$ satisfies~\ref{it:partition-edges}
and~\ref{it:partition-neighborhoods} with parameter $\delta^*$.

It remains to verify~\ref{it:partition-triples}.
Let $\mathcal T$ be the set of triples defined in \cref{lem:partition-graph} for $\tilde{G}$.
Each vertex of such a triple is incident to an edge of $\tilde{G}$, so all three
pairs have the same adjacency status in $G$ as in $\tilde{G}$.
We bound $W_{\widehat w}^3(\mathcal T)$ using the random graph $G_S$.
By~\eqref{eq:independence-bound}, \eqref{eq:first-labels} and~\eqref{eq:degree-sums}, we
have $\E[|J|]\le\frac{12(t-2)}N$.
Let $x_1,x_2,x_3$ be distinct vertices of $G_S$ and condition on the event that
$(v_{x_1},v_{x_2},v_{x_3})$ is a given triple $(v_1,v_2,v_3)\in \mathcal T$.
Then $x_2$ is adjacent to both $x_1$ and $x_3$, but $x_1$ and $x_3$ are not adjacent.
Let $Q$ be the set consisting of $x_1$, $x_2$ and all their neighbors.
If $x_3,x_2,x_1$ are the first three vertices of $Q$, in this order, then $x_2$ is the only
neighbor of $x_1$ that precedes $x_1$, and $x_2\notin I$ since $x_3$ precedes $x_2$.
Thus $x_1\in J$ in this case.
Since $v_1$ and $v_2$ are adjacent in $\tilde{G}$, we have
$W_{\widehat w}(N_G(v_i))\le2/(t-2)$ for $i=1,2$.
Each vertex other than $x_1,x_2,x_3$ therefore belongs to $Q$ with conditional
probability at most $4/(t-2)$, so the conditional expectation of $|Q|$ is at most
$3+4N\le5N$.
Given $Q$, the vertices $x_3,x_2,x_1$ come first in this order with probability at least
$|Q|^{-3}$, so by Jensen's inequality this happens with conditional probability at least
$(5N)^{-3}$.
For a given $x_1$, this can happen for at most one pair $(x_2,x_3)$, since the
ordering determines first $x_2$ and then $x_3$.
Summing over all ordered triples of distinct vertices of $G_S$, we obtain
\[
 \frac{12(t-2)}N\ge\E[|J|]\ge\frac{6\binom{N(t-2)}3}{(5N)^3}W_{\widehat w}^3(\mathcal T)
 \ge\frac{(t-2)^3}{225}W_{\widehat w}^3(\mathcal T),
\]
where we used $6\binom{N(t-2)}3\ge\frac59N^3(t-2)^3$ since $N(t-2)\ge6$.
Hence $W_{\widehat w}^3(\mathcal T)\le\frac{2700}{N(t-2)^2}$, as required.
\end{proof}

\paragraph{Finding the partition.}
By \cref{claim:ranked-graph}, we can apply \cref{lem:partition-graph}
to $\tilde{G}$ with parameter~$\delta^*$.
After splitting vertices and adding empty parts if necessary, we obtain a partition
$\mathcal B=\{B_1,\ldots,B_{t-2}\}$ of $V$.
We keep the notation $G$, $V$ and $\widehat w$ after splitting, and each copy of $(c,\ell)$ again has level $\ell$. Then
\[
 W_{\widehat w}^2(E(G)\triangle E(G_{\mathcal B}))
 \le\frac{312+2700\mu_2}{N(t-2)}
 \le\frac{3000\mu_2}{N(t-2)}
 \le\frac{\eps}{1025(t-2)},
\]
where we used~\eqref{eq:deleted-edges}, the fact that
$\mu_2\ge4$
and our choice of $N$.
Splitting the colors of $\mathcal P$ in this way gives a weighted palette
$\mathcal P'=(V,\mathcal A',\vec w')$ with $\vec w'=\widehat w$.
We now show that $\mathcal B$ has the required properties.
Since $\sum_{i=1}^{t-2}W_{\vec w'}(B_i)=1$, it follows from~\eqref{eq:ranked-edges} that
\[
 \sum_{i=1}^{t-2}\left(W_{\vec w'}(B_i)-\frac1{t-2}\right)^2
 =W_{\vec w'}^2(E(G_{\mathcal B}))-\frac1{t-2}
 \le\frac{3}{N(t-2)}+\frac{\eps}{1025(t-2)}
 \le\frac{\eps}{t-2}.
\]

It remains to show that $U'$ is close to $E(G_{\mathcal B})$.
Recall that for any copies $v$ of $c$ and $v'$ of $c'$,
\[
 (v,v')\in U'\iff(c,c')\in U,
\]
regardless of their levels. Thus $U'$ and $E(G)$ can differ on $(v,v')$ only if
exactly one of $(c,c')$ and $(c',c)$ belongs to $U$. Let
\[
 U^{\mathsf T}=\{(c',c):(c,c')\in U\}.
\]
Hence $W_{\vec w'}^2(U'\triangle E(G))\le W_{\vec w}^2(U\triangle U^{\mathsf T})$.
We claim that
\begin{equation}\label{eq:rank-symmetry}
 W_{\vec w}^2(U\triangle U^{\mathsf T})\le1024\,W_{\vec w'}^2(E(G)\triangle E(G_{\mathcal B})).
\end{equation}
To see this, let $(c,c')\in U\triangle U^{\mathsf T}$, where we may assume that
$(c,c')\in U$ and $(c',c)\notin U$.
We choose two copies $v_1,v_3$ of $c$ and two copies $v_2,v_4$ of $c'$ independently, each
with probability proportional to its weight.
Their levels are independent and uniform in $[N]$, even if the copies have been split
further.
With probability $\binom N4/N^4\ge\frac1{256}$, the levels of $v_1,v_2,v_3,v_4$ are strictly
increasing in this order.
In this case, $v_1v_2$, $v_1v_4$ and $v_3v_4$ are edges of $G$, but $v_2v_3$ is not.
This is impossible in a partition graph, so $G$ and $G_{\mathcal B}$ differ on at least one of these
four pairs.
Since all four unordered pairs have the same distribution, $G$ and $G_{\mathcal B}$ differ on $v_1v_2$ with
probability at least $\frac1{1024}$.
Summing over all $(c,c')\in U\triangle U^{\mathsf T}$ with weights $w_cw_{c'}$
proves~\eqref{eq:rank-symmetry}.

Combining these bounds, we obtain
\[
 W_{\vec w'}^2(U'\triangle E(G_{\mathcal B}))
 \le1025\,W_{\vec w'}^2(E(G)\triangle E(G_{\mathcal B}))
 \le\frac{\eps}{t-2},
\]
as required.
\end{proof}

\subsection{Balancing the partition}\label{sub:balance}

We now apply \cref{lem:concentration,lem:asym-partition} to complete the proof of \cref{thm:stable}.

\begin{proof}[Proof of \cref{thm:stable}]
Fix $\eps>0$ and choose $\eps_{\text{\hyperref[lem:asym-partition]{Lem.\,\ref*{lem:asym-partition}}}}>0$ such that
\[
 4\eps_{\text{\hyperref[lem:asym-partition]{Lem.\,\ref*{lem:asym-partition}}}}+2\sqrt{\eps_{\text{\hyperref[lem:asym-partition]{Lem.\,\ref*{lem:asym-partition}}}}}\le\eps.
\]
Let $\delta_{\text{\hyperref[lem:asym-partition]{Lem.\,\ref*{lem:asym-partition}}}}$ and $t_5$
be the corresponding constants in \cref{lem:asym-partition} with $\eps_{\text{\hyperref[lem:asym-partition]{Lem.\,\ref*{lem:asym-partition}}}}$.
Then take $\delta_{\text{\hyperref[lem:concentration]{Lem.\,\ref*{lem:concentration}}}}$ and $t_4$
from \cref{lem:concentration} with
$
 \eps_{\text{\hyperref[lem:concentration]{Lem.\,\ref*{lem:concentration}}}}
 =\min\{\eps_{\text{\hyperref[lem:asym-partition]{Lem.\,\ref*{lem:asym-partition}}}},\delta_{\text{\hyperref[lem:asym-partition]{Lem.\,\ref*{lem:asym-partition}}}}\}
$.
Set $\delta=\delta_{\text{\hyperref[lem:concentration]{Lem.\,\ref*{lem:concentration}}}}$
and $t_1=\max\{t_4,t_5\}$.
Fix an integer $t\ge t_1$ and let $\mathcal P=(\mathcal C,\mathcal A,\vec w)$
be a weighted palette excluding $K_t^{(3)}$ with $d(\mathcal P)\ge 1-(1+\delta)/(t-2)$.

By \cref{lem:concentration}, we may reverse $\mathcal P$ if necessary and find
a set $U\subseteq\mathcal C^2$ of ordered pairs of colors such that
\[
 W_{\vec w}^2(U)\le\frac{1+\eps_{\text{\hyperref[lem:concentration]{Lem.\,\ref*{lem:concentration}}}}}{t-2}
 \qquad\text{and}\qquad
 W_{\vec w}^3(\mathcal A\triangle\mathcal A_U)
 \le\frac{\eps_{\text{\hyperref[lem:concentration]{Lem.\,\ref*{lem:concentration}}}}}{t-2}.
\]
Here and below, $\mathcal P$ and $\mathcal A$ refer to the palette and its admissible
triples after this possible reversal.
Since $\eps_{\text{\hyperref[lem:concentration]{Lem.\,\ref*{lem:concentration}}}}
\le\delta_{\text{\hyperref[lem:asym-partition]{Lem.\,\ref*{lem:asym-partition}}}}$
and $\mathcal A_U\setminus\mathcal A\subseteq\mathcal A\triangle\mathcal A_U$,
the hypotheses of \cref{lem:asym-partition} hold.
Thus, by splitting colors, we obtain a weighted palette
$\mathcal P'=(\mathcal C',\mathcal A',\vec w')$ and a partition
$\mathcal B_0=\{B_1^0,\ldots,B_{t-2}^0\}$ of $\mathcal C'$ into possibly empty parts.
Let $U'$ consist of the
ordered pairs of copies whose original colors form a pair in $U$. Then
\[
 \sum_{i=1}^{t-2}\left(W_{\vec w'}(B_i^0)-\frac1{t-2}\right)^2
 \le\frac{\eps_{\text{\hyperref[lem:asym-partition]{Lem.\,\ref*{lem:asym-partition}}}}}{t-2}
 \qquad\text{and}\qquad
 W_{\vec w'}^2(U'\triangle E(G_{\mathcal B_0}))\le\frac{\eps_{\text{\hyperref[lem:asym-partition]{Lem.\,\ref*{lem:asym-partition}}}}}{t-2}.
\]
A triple of copies lies in $\mathcal A'\triangle\mathcal A_{U'}$ precisely when
the corresponding triple of original colors lies in $\mathcal A\triangle\mathcal A_U$.
Since the weights of the copies of each color sum to its original weight, we have
\[
 W_{\vec w'}^3(\mathcal A'\triangle\mathcal A_{U'})
 =W_{\vec w}^3(\mathcal A\triangle\mathcal A_U)
 \le\frac{\eps_{\text{\hyperref[lem:concentration]{Lem.\,\ref*{lem:concentration}}}}}{t-2}
 \le\frac{\eps_{\text{\hyperref[lem:asym-partition]{Lem.\,\ref*{lem:asym-partition}}}}}{t-2}.
\]

Since $\sum_{i=1}^{t-2}W_{\vec w'}(B_i^0)=1$, the total excess above $1/(t-2)$
equals the total deficit. From each $B_i^0$ of weight greater than $1/(t-2)$,
we move colors of total weight $W_{\vec w'}(B_i^0)-1/(t-2)$ to the parts
with a deficit, filling each to weight $1/(t-2)$.
To do this exactly, we may first split colors further. When we split a color in
$B_i^0$, all its copies belong to $B_i^0$ before the move. Thus the preceding
estimates still hold, and we keep the same notation after splitting.

Let $\mathcal B=\{B_1,\ldots,B_{t-2}\}$ be the resulting balanced partition of
$\mathcal C'$, and let $X$ be the set of moved colors.
By the Cauchy--Schwarz inequality,
\[
 W_{\vec w'}(X)
 =\sum_{i:\,W_{\vec w'}(B_i^0)>1/(t-2)}\left(W_{\vec w'}(B_i^0)-\frac1{t-2}\right)
 =\frac12\sum_{i=1}^{t-2}\left|W_{\vec w'}(B_i^0)-\frac1{t-2}\right|
 \le\frac12\sqrt{\eps_{\text{\hyperref[lem:asym-partition]{Lem.\,\ref*{lem:asym-partition}}}}}.
\]

The graphs $G_{\mathcal B_0}$ and $G_{\mathcal B}$ can differ only on pairs
with at least one color in $X$. For a color moved from $B_i^0$ to $B_j$,
its neighborhoods in the two graphs are $B_i^0$ and $B_j$, respectively.
Their symmetric difference has weight at most $W_{\vec w'}(B_i^0)+1/(t-2)$.
Counting both orders of each pair, we obtain
\[
\begin{aligned}
 W_{\vec w'}^2(E(G_{\mathcal B_0})\triangle E(G_{\mathcal B}))
 &\le2\sum_{i:\,W_{\vec w'}(B_i^0)>1/(t-2)}
 \left(W_{\vec w'}(B_i^0)-\frac1{t-2}\right)
 \left(W_{\vec w'}(B_i^0)+\frac1{t-2}\right)\\
 &\le2\sum_{i=1}^{t-2}\left(W_{\vec w'}(B_i^0)-\frac1{t-2}\right)^2
 +\frac4{t-2}W_{\vec w'}(X) \le\frac{2\eps_{\text{\hyperref[lem:asym-partition]{Lem.\,\ref*{lem:asym-partition}}}}+2\sqrt{\eps_{\text{\hyperref[lem:asym-partition]{Lem.\,\ref*{lem:asym-partition}}}}}}{t-2}.
\end{aligned}
\]

By the definitions of $\mathcal A_{U'}$ and $\mathcal A_{\mathcal B}$, only the
first two colors determine whether a triple belongs to either set. Thus
\[
 \mathcal A_{U'}\triangle\mathcal A_{\mathcal B}
 =\bigl(U'\triangle E(G_{\mathcal B})\bigr)\times\mathcal C'.
\]
Since $W_{\vec w'}(\mathcal C')=1$, the triangle inequality gives
\[
\begin{aligned}
 W_{\vec w'}^3(\mathcal A'\triangle\mathcal A_{\mathcal B})
 &\le W_{\vec w'}^3(\mathcal A'\triangle\mathcal A_{U'})
 +W_{\vec w'}^2(U'\triangle E(G_{\mathcal B}))\\
 &\le\frac{\eps_{\text{\hyperref[lem:asym-partition]{Lem.\,\ref*{lem:asym-partition}}}}}{t-2}+W_{\vec w'}^2(U'\triangle E(G_{\mathcal B_0}))
 +W_{\vec w'}^2(E(G_{\mathcal B_0})\triangle E(G_{\mathcal B}))\\
 &\le\frac{4\eps_{\text{\hyperref[lem:asym-partition]{Lem.\,\ref*{lem:asym-partition}}}}+2\sqrt{\eps_{\text{\hyperref[lem:asym-partition]{Lem.\,\ref*{lem:asym-partition}}}}}}{t-2}
 \le\frac{\eps}{t-2}.
\end{aligned}
\]
Reversing a palette and splitting colors preserve both its density and the family of $3$-graphs it excludes, so $\mathcal P'$ and $\mathcal B$ have the required properties.
\end{proof}

\section{Local stability}\label{sec:local}
In this section we prove \cref{thm:blowup}.
We will prove it by contradiction. Suppose that a nonstandard weighted palette
$\mathcal P=(\mathcal C,\mathcal A,\vec w)$ satisfies the hypotheses of
\cref{thm:blowup} and has density at least $1-1/(t-2)$.
We consider all partitions $\mathcal B$ of $\mathcal C$ into $t-2$ possibly
empty parts and the corresponding distances
$W_{\vec w}^3(\mathcal A\triangle\mathcal A_{\mathcal B})$.
To obtain a contradiction, we will show that the minimum of these
distances is zero, and hence that $\mathcal P$ is standard.

In \cref{subsec:reference} we choose a partition $\mathcal B_1$ of $\mathcal C$
for which the distance $W_{\vec w}^3(\mathcal A\triangle\mathcal A_{\mathcal B_1})$
is small and at most a constant multiple of the minimum possible distance.
In \cref{subsec:completion} we give sufficient conditions for coloring the edges of $K_t$ so that every triangle is admissible.
In \cref{subsec:sample} we use these conditions to show that a graph constructed from randomly sampled colors has independence number at most $t-2$.
Finally, in \cref{subsec:recover} we use this bound to show that if the
minimum distance were positive, we could construct a new partition
$\mathcal B_2$ with distance strictly below this minimum, a contradiction.

\subsection{Choosing a partition of the colors}\label{subsec:reference}
Let $\mathcal P=(\mathcal C,\mathcal A,\vec w)$ be a weighted palette and write $W=W_{\vec w}$.
Let $\mathcal B=\{B_1,\ldots,B_{t-2}\}$ be a partition of $\mathcal C$ into
possibly empty parts. For each nonempty part $B_i$, let $W_i$ be the distribution
of a color drawn from $W$ conditioned on belonging to $B_i$. Thus
$W_i(\{c\})=w_c/W(B_i)$ for $c\in B_i$.

Recall the definition of $\mathcal A_{\mathcal B}$ in~\eqref{eq:class-palette}.
We define the \emph{error} of $\mathcal B$ by
\[
\rho(\mathcal B)=(t-2)^2 W^3(\mathcal A\triangle\mathcal A_{\mathcal B}).\] 
Thus we have
\begin{equation}\label{eq:local-error}
 \frac{\rho(\mathcal B)}{(t-2)^2} =\sum_{i=1}^{t-2}\sum_{c,c'\in B_i}w_c w_{c'}\bigl(1-g_{12}(c,c')\bigr) + \sum_{i\ne j}\sum_{c\in B_i,\,c'\in B_j}w_c w_{c'}g_{12}(c,c').
\end{equation}
Indeed, if the first two colors $c,c'$ lie in the same part, a triple belongs to the
symmetric difference precisely when it is admissible in $\mathcal P$.
If they lie in different parts, it belongs to the symmetric difference precisely when
it is inadmissible in $\mathcal P$.
All sums over pairs of colors are over ordered pairs, including pairs with $c=c'$.

Suppose that $d(\mathcal P)\ge1-1/(t-2)$.
Since $W^3(\mathcal A_{\mathcal B})=1-\sum_i W(B_i)^2$, we have
\begin{equation}\label{eq:error-bounds}
 \sum_{i=1}^{t-2}\left(W(B_i)-\frac1{t-2}\right)^2
 \le d(\mathcal P)-W^3(\mathcal A_{\mathcal B})
 \le \frac{\rho(\mathcal B)}{(t-2)^2}.
\end{equation}
Note that the middle expression is the first sum in~\eqref{eq:local-error} minus the second.
Thus if $\rho(\mathcal B)>0$, there is an admissible triple whose first two colors
lie in the same part.

Let $\rho_*$ be the minimum of $\rho(\mathcal B)$ over all partitions into $t-2$ possibly
empty parts, where we allow colors to be split.
The minimum is attained by compactness.
A minimizing partition may have empty parts. Since we need to sample colors from each part, we first show that we can find a partition $\mathcal B_1$ that makes all part weights comparable to $1/(t-2)$ while increasing the error by at most a constant factor.

\begin{lemma}\label{lem:reference-partition}
For every $\eps>0$, there exist $\delta>0$ and an integer $t_6$ such that the following
holds for all integers $t\ge t_6$.
Let $\mathcal P=(\mathcal C,\mathcal A,\vec w)$ be a nonstandard weighted palette excluding
$K_t^{(3)}$ with $d(\mathcal P)\ge1-1/(t-2)$.
Suppose that $\mathcal C$ has a partition $\mathcal B_0$ into $t-2$ possibly empty parts with
\[
 W^3(\mathcal A\cap\mathcal A_{\mathcal B_0})\ge1-\frac{1+\delta}{t-2}.
\]
Then, after splitting colors if necessary, we can find a partition
$\mathcal B_1=\{B_1,\ldots,B_{t-2}\}$ such that for every $i\in[t-2]$,
\begin{equation}\label{eq:blow-near}
 0<\rho_*\le \rho(\mathcal B_1)\le37\rho_*,\qquad \rho(\mathcal B_1)\le\eps(t-2)
 \qquad\text{and}\qquad \tfrac12\le(t-2)W(B_i)\le2.
\end{equation}
\end{lemma}

\begin{proof}
Set $\delta=\min\{1/2,\eps/120\}$ and
$\eps_{\text{\hyperref[lem:concentration]{Lem.\,\ref*{lem:concentration}}}}=\delta$.
Let $t_4$ be the corresponding integer in \cref{lem:concentration} and set $t_6=t_4$.
For $t\ge t_6$, the lemma gives $d(\mathcal P)\le1-(1-\delta)/(t-2)$.
Also, $W^3(\mathcal A_{\mathcal B_0})\le1-1/(t-2)$ by the Cauchy--Schwarz inequality. Thus
\[
 \frac{\rho_*}{(t-2)^2}\le\frac{\rho(\mathcal B_0)}{(t-2)^2}
 =d(\mathcal P)+W^3(\mathcal A_{\mathcal B_0})
       -2W^3(\mathcal A\cap\mathcal A_{\mathcal B_0})\le\frac{3\delta}{t-2}.
\]
If $\rho_*=0$, then after splitting colors we have $\mathcal A=\mathcal A_{\mathcal B}$
for some $\mathcal B$, since every color has positive weight.
By~\eqref{eq:error-bounds}, this partition is balanced.
Hence the original palette is standard, a contradiction.

Take a partition $\mathcal B_*=\{B_1^*,\ldots,B_{t-2}^*\}$ attaining $\rho_*$ and let
$I=\{i\in[t-2]:|(t-2)W(B_i^*)-1|>1/2\}$.
If $I$ is empty, we may take $\mathcal B_1=\mathcal B_*$. Otherwise, by~\eqref{eq:error-bounds},
\[
 |I|/4<\sum_{i\in I}\bigl((t-2)W(B_i^*)-1\bigr)^2\le \rho_*.
\]
Enlarge $I$ to a set of size $k=\min\{t-2,\lceil4\rho_*\rceil\}$ by adding
arbitrary indices from $[t-2]\setminus I$. We construct a new partition
$\mathcal B_1=\{B_1,\ldots,B_{t-2}\}$ as follows. For each $i\notin I$, let
$B_i=B_i^*$. Split each color $c\in\bigcup_{j\in I}B_j^*$ into $k$ copies
of weight $w_c/k$ each and put one copy in each $B_i$ with $i\in I$.
Thus, for every $i\in I$,
\[
 W(B_i)=\frac1k\sum_{j\in I}W(B_j^*).
\]
If $k=t-2$, the resulting partition is balanced. Otherwise, by the Cauchy--Schwarz
inequality and~\eqref{eq:error-bounds},
\[
 \left|\frac{t-2}{k}\sum_{i\in I}W(B_i^*)-1\right|
 \le\left(\frac1k\sum_{i\in I}\bigl((t-2)W(B_i^*)-1\bigr)^2\right)^{1/2}
 \le\sqrt{\rho_*/k}\le\tfrac12.
\]

The two partition graphs can differ only on pairs with both colors in the parts
indexed by $I$. Within these parts, the old edges have total weight
$\sum_{i\in I}W(B_i^*)^2$ and the new edges have at most this weight.
Since $k\le8\rho_*$ and $u^2\le2+2(u-1)^2$, we obtain
\begin{align*}
 \rho(\mathcal B_1)&\le \rho_*+2(t-2)^2\sum_{i\in I}W(B_i^*)^2 \le \rho_*+4k+4\rho_*\le37\rho_*\le111\delta(t-2)\le\eps(t-2).
\end{align*}
This proves~\eqref{eq:blow-near}.
\end{proof}

\subsection{Completing a partial coloring}\label{subsec:completion}
In an edge-coloring of $K_t$ we call a triangle $ijk$ with $i<j<k$
\emph{admissible} if the colors of $ij,ik,jk$, in this order, form a
triple in $\mathcal A$. By~\eqref{eq:coloring}, $K_t^{(3)}$ admits
$\mathcal P$ if and only if we can make every triangle admissible.

We call the $t-i$ pairs $ij$ with $j>i$ the \emph{$i$th row}. We would
like to use colors from different parts in each row, but the first row
has $t-1$ pairs and only $t-2$ parts are available. Moreover, we will
reserve a set $H$ of $h$ parts, including those involved in many
inadmissible triples, for colors we prescribe in advance. To use the
other $t-2-h$ parts at most once each in row $i$, we must prescribe at least
\[
 (t-i)-(t-2-h)=h+2-i
\]
pairs for each $i\in[h+1]$. We will choose $h+1$ colors for the first
row and reuse some of them in each of the next $h$ rows.

\paragraph{Counting inadmissible triples.}
Throughout this subsection we assume that the parts of $\mathcal B$ are
nonempty. Fix a finite sample $S^*$ of colors from $\mathcal C$. As in
\cref{sub:partition}, we regard different occurrences of the same color
as distinct elements of the sample. For $x\in S^*$, write $c_x$ for its
color and say that $x$ lies in part $a$ if $c_x\in B_a$.

Consider ordered triples $y=(y_1,y_2,y_3)$ with two types of entries.
For a \emph{fixed} entry we specify an element $x\in S^*$ and use its
color $c_x$. For a \emph{random} entry we specify a part $a$ and draw
a fresh color from $W_a$. All fresh draws are independent. We use each
element of $S^*$ at most once in $y$ and require the first two entries
to lie in different parts.
Indeed, whenever the first two colors of a triangle lie in the same part,
we will have prescribed all three colors.

Let $p_y$ be the probability that the three colors of $y$ form an
inadmissible triple, with the sample held fixed. In particular, $p_y$ is
either zero or one if all three entries are fixed. Put
\[
 s=\frac1{t-2}\sum_y p_y
 \quad\text{and}\quad
 d_a=\frac1{t-2}\sum_y p_y\,\bigl|\{j\in[3]:y_j\text{ lies in part }a\}\bigr|
 \quad\text{for }a\in[t-2].
\]
The sums run over all such triples $y$. We call $d_a$ the
\emph{degree} of part $a$. For distinct $x,x'\in S^*$, let $\bar\ell(x,x')$
be the sum $(t-2)^{-1}\sum_y p_y$ restricted to triples consisting of $x,x'$
and one random entry, in any order. If $x$ lies in part $a$, then
\begin{equation}\label{eq:sample-degrees}
 \sum_{b=1}^{t-2} d_b=3s,\qquad
 \sum_{x'\ne x}\bar\ell(x,x')\le d_a
 \qquad\text{and}\qquad
 \sum_{x\ne x'}\bar\ell(x,x')\le 2s.
\end{equation}
The last sum is over ordered pairs of distinct elements of $S^*$, so each
triple with exactly two fixed entries contributes twice.

For $c,c'\in\mathcal C$, let
\[
 \ell(c,c')=\frac1{t-2}\sum_{a=1}^{t-2}
 W_a\{c''\in B_a:(c,c',c'')\notin\mathcal A\}.
\]
Thus $\ell(c,c')$ is the analogue of $g_{12}(c,c')$ when we choose the
part of the third color uniformly. If $x,x'\in S^*$ lie in different parts,
we can use them in the first two positions in either order. Consequently,
\begin{equation}\label{eq:sample-pair}
 \ell(c_x,c_{x'})+\ell(c_{x'},c_x)\le\bar\ell(x,x').
\end{equation}

\paragraph{Prescribing colors in one row.}
Suppose we use $v,w\in S^*$ to prescribe colors $c_v,c_w$ for two pairs
$ij,ik$ with $i<j<k$. If $\ell(c_v,c_w)$ is large, we may have few
choices for the color of $jk$. We then prescribe this color as well.
The following graph records which pairs we treat in this way.

A \emph{plan} consists of a simple graph $F$ with $V(F)\subseteq S^*$,
a positive integer $r(v)$ for each $v\in V(F)$ and a choice of a
\emph{witness} $z_{vw}\in S^*\setminus V(F)$ for each edge $vw$ of $F$.
Different edges must have distinct witnesses. Write $c_{vw}=c_{z_{vw}}$
for the color of the witness of $vw$. We call the vertices of $F$
\emph{leaves} and $r(v)$ the \emph{rank} of $v$.
We require the following properties.
\begin{props}
\item\label{it:plan-root} Adjacent leaves have different ranks, and
$(c_v,c_w,c_{vw})\in\mathcal A$ for every edge $vw$ with $r(v)<r(w)$.
\item\label{it:plan-triangle} For every triangle $uvw$ of $F$ with
$r(u)<r(v)<r(w)$, we have $(c_{uv},c_{uw},c_{vw})\in\mathcal A$.
\item\label{it:plan-parts} The witnesses of any two edges sharing a leaf
lie in different parts.
\end{props}
To use the plan in row $i$, we place its leaves at distinct vertices
larger than $i$, with leaves of smaller rank coming first. We give color
$c_v$ to the edge from $i$ to the position of $v$ and color $c_{vw}$ to
the edge between the positions of $v$ and $w$ for every $vw\in E(F)$.
By \ref{it:plan-root} and \ref{it:plan-triangle}, every triangle receiving
all three colors in this way is admissible.

We can now state the completion lemma. We identify a set of parts with
the set of their indices and put $\tau=10^{-6}$.

\begin{lemma}[Completion lemma]\label{lem:blow-completion}
For every $C\ge1$ and all positive integers $J,\Delta,R$, there exist
$\delta>0$ and an integer $t_7$ such that the following holds for all
integers $t\ge t_7$. Let $\mathcal P$ be a weighted palette with a partition
$\mathcal B$ of its colors into $t-2$ nonempty parts. Fix a finite
sample $S^*$ of colors with $s\le\delta(t-2)$. Let $H\subseteq[t-2]$ have
size $h\le\delta(t-2)$ and suppose $d_a\le\delta$ for every $a\notin H$.
Suppose there is a plan $F$ on this sample with $h+1$ leaves and ranks
in $[R]$ satisfying the following conditions.
\begin{props}
\item\label{it:comp-parts} Every leaf lies in a part from $H$. Each part
contains at most $J$ leaves and witnesses of $F$ in total, and every
part $a$ containing a leaf or a witness of $F$ satisfies $d_a\le C$.
\item\label{it:comp-degree} The maximum degree of $F$ is at most $\Delta$,
and the edges of $F$ whose witnesses lie in parts from $H$ form a matching.
\item\label{it:comp-nonadjacent} Any two nonadjacent leaves $v,w$ lie in
different parts and satisfy $\max\{\ell(c_v,c_w),\ell(c_w,c_v)\}\le\tau$.
\end{props}
Then $K_t^{(3)}$ admits $\mathcal P$.
\end{lemma}

\begin{proof}
Choose $\delta$ sufficiently small in terms of $C,J,\Delta,R$ and then
$t_7$ sufficiently large. In particular, we may assume that
\[
 \Delta\delta\le\tau,\qquad (1+2\Delta)\delta\le\frac14
 \qquad\text{and}\qquad t_7-2\ge\max\{1/\delta,4R\}.
\]
Fix $t\ge t_7$ and let $\mathcal P,\mathcal B,S^*,H,F$ be as in the statement.
Then $h+1\le2\delta(t-2)$. All implicit constants in this proof depend only
on $C,J,\Delta,R$.

\paragraph{Placing copies of the plan.}
Call the vertices in $[h+1]$ \emph{early} and all others \emph{late}.
For each early vertex $i$, take a copy of $F$ with \emph{root} $i$,
keeping any $h+2-i$ leaves and all edges between them. Divide the late
vertices into $R$ consecutive intervals whose sizes differ by at most
one. Place each leaf of rank $r$ uniformly at random in the $r$th
interval, independently for all leaves of all copies. Each interval
has size at least $(t-2)/(4R)$, so the probability of any specified position
for a leaf is $O(1/t)$.

As described above, we prescribe colors on the edges from each root to
its leaves and on the edges between adjacent leaves of its copy. We call
these \emph{root edges} and \emph{leaf edges}, respectively. The root
edge to $v$ uses $v\in S^*$ and the leaf edge between $v$ and $w$ uses
$z_{vw}\in S^*$. Thus each element of the sample is used at most once
per copy. We say that a prescribed edge lies in part $a$ if its color
lies in $B_a$. At a leaf of a copy we consider the root edge and all
leaf edges incident to it in this copy.

When we place copies of the plan in several rows, an uncolored pair may
complete many triangles with two prescribed colors. To bound the total
weight of the choices these triangles exclude, we apply
\cref{lem:weighted-avoidance} with $r=6$, taking one index for each leaf of each copy.
For an event $T$, let $I_T$ consist of the leaves whose
positions we specify or compare. By independence we can condition on
$T$ by resampling just these positions from their conditional distribution.

\paragraph{Triangles with three prescribed edges.}
For each choice of the leaves and edges in one of the following events,
we take a family consisting of this event alone, with weight one.
\begin{props}
\item\label{it:comp-collision} Two leaves are placed at the same vertex
and either belong to the same copy or have prescribed edges at them
in the same part.
\item\label{it:comp-path} A leaf edge of one copy joins the endpoints
of a path of length one or two formed by leaf edges of another copy.
\item\label{it:comp-triangle} Three prescribed edges in three different
parts form an inadmissible triangle. The edges are either leaf edges of
three different copies or two root edges of one copy and a leaf edge
of another.
\end{props}
Suppose none of these events occurs. By \ref{it:comp-collision} and
\ref{it:comp-path}, each pair receives at most one prescribed color,
and the edges using any one element of $S^*$ form a matching.
Triangles within one copy are admissible by \ref{it:plan-root} and
\ref{it:plan-triangle}.
If a triangle uses several copies and all its vertices are late, its
edges come from three different copies by \ref{it:comp-path}. If it
contains an early vertex, the two root edges at this vertex correspond
to nonadjacent leaves, since otherwise their leaf edge would coincide
with the edge of the other copy. Thus the root edges lie in different
parts by \ref{it:comp-nonadjacent}. In both cases edges of different
copies meeting at a vertex lie in different parts by
\ref{it:comp-collision}, so \ref{it:comp-triangle} ensures admissibility.

Each event uses at most six leaves and requires at least one coincidence
of positions, so its probability is $O(1/t)=O(\delta)$. To check the
second bound in~\eqref{eq:weighted-avoidance}, fix a leaf $v$.
In \ref{it:comp-collision} there are at most $h$ choices of the other
leaf in the same copy and $O(1)$ per other copy, since there are at most
$\Delta+1$ edges at $v$ and at most $J$ edges of any copy in a given
part. In \ref{it:comp-path} there are $O(1)$ paths of length one or two
containing $v$ in its copy and $O((h+1)^2)$ such paths in all copies.
Once one path is placed, the endpoints of the other must occupy two
specified positions in some order. Thus these two types contribute
$O((h+1)/t+(h+1)^2/t^2)=O(\delta)$.

For \ref{it:comp-triangle}, fix an edge at $v$ using $x\in S^*$ in part $a$.
At most $(t-2)d_a\le C(t-2)$ inadmissible triples of elements of $S^*$ in three
different parts contain $x$. For each such triple, if the edges come
from three copies, there are at most $(h+1)^2$ choices of the other two edges
and three disjoint pairs of leaves must coincide in position. If two
edges are root edges, their copy determines both of them, so there are
at most $h+1$ choices of the other edges and two disjoint pairs of leaves
must coincide. The contribution is therefore
\[
 O\left(\frac{(h+1)^2}{t^2}+\frac{h+1}{t}\right)=O(\delta).
\]

\paragraph{Triangles with two prescribed edges.}
Call a pair \emph{free} if its color is not prescribed. For each $j<k$
we want to bound the restrictions on the color of $jk$ should it be
free. Consider first prescribed edges $ij,ik$ of different copies, where
$i$ can be any vertex other than $j,k$. For each ordered choice of two
such edges using distinct $x,x'\in S^*$, take the event that they meet
with other endpoints $j,k$, respectively, and give it weight
$\bar\ell(x,x')/(2\tau)$. These events form the first family for $jk$.

Suppose that $q$ of $j,k$ are late. For fixed $x,x'$ there are at most
$(h+1)^q$ choices of the two edges, since an early endpoint determines
its copy. Their common vertex must be late. Thus we need $q$ leaves
at specified positions and two further leaves at a common position.
By~\eqref{eq:sample-degrees}, the sum of the weighted probabilities in
this family is
\[
 O\left(\frac{(h+1)^q}{t^{q+1}}\sum_{x\ne x'}\bar\ell(x,x')\right)
 =O(s/t)=O(\delta).
\]
Now fix a leaf and an edge at this leaf using $x\in S^*$ in part $a$.
For each $x'\ne x$ there are at most $h+1$ choices of the second edge.
It meets the first with probability $O(1/t)$, and the two edges then
determine the other endpoints. Summing over all $j<k$ gives a
contribution of $O((h+1)d_a/t)=O(\delta)$ by~\eqref{eq:sample-degrees}.

If $ij,ik$ belong to the same copy and $jk$ is free, then $j,k$
are the positions of two nonadjacent leaves $v,w$ of this copy.
Indeed, a root edge and a leaf edge meeting in this copy already
determine a triangle with three prescribed edges. The vertex $i$ is
therefore either the root or the position of a common neighbor of $v,w$.
For ordered pairs of nonadjacent leaves of $F$ put
\[
 \omega(v,w)=\ell(c_v,c_w)+
 \sum_{u\in N_F(v)\cap N_F(w)}\bar\ell(z_{uv},z_{uw}).
\]
The first term accounts for the root, which precedes $j,k$. For a
common neighbor we allow all orders of the three colors. By
\ref{it:comp-degree}, at least one of the witnesses $z_{uv},z_{uw}$ lies
in a part outside $H$. Thus~\eqref{eq:sample-degrees} and
\ref{it:comp-nonadjacent} give $\omega(v,w)\le\tau+\Delta\delta\le2\tau$.
Moreover, summing over the same ordered pairs, we have
\begin{equation}\label{eq:completion-omega}
 \sum_{v,w}\omega(v,w)\le3s
 \qquad\text{and}\qquad
 \sum_w\bigl(\omega(v,w)+\omega(w,v)\bigr)\le(1+2\Delta)C
 \quad\text{for each }v.
\end{equation}
Indeed, the terms involving $\ell$ contribute at most $s$ and $C$,
respectively, by~\eqref{eq:sample-degrees} and~\eqref{eq:sample-pair}.
Each ordered pair of distinct edges has at most one common endpoint,
and for fixed $v$ there are at most $\Delta$ choices of $uv$. Applying
\eqref{eq:sample-degrees} to the witnesses of the edges gives the remaining bounds.

For a copy $p$, let $X_p$ be the sum of $\omega(v,w)$ over ordered
nonadjacent leaves of this copy placed at $j,k$, respectively. Once we
avoid \ref{it:comp-collision}, each $X_p$ is at most $2\tau$. Thus if
$X=\sum_p X_p\ge4\tau$, then
\[
 \sum_{p\ne p'}X_pX_{p'}=X^2-\sum_p X_p^2
 \ge X(X-2\tau)\ge8\tau^2.
\]
This allows us to use events involving two copies. For each ordered
pair of distinct copies $p,p'$ and ordered pairs of nonadjacent leaves
$(v,w),(v',w')$ in them, take the event that $v,v'$ are placed at $j$
and $w,w'$ at $k$, with weight $\omega(v,w)\omega(v',w')/(8\tau^2)$.
The sum of the weights of the events occurring in this second family
for $jk$ is precisely $\sum_{p\ne p'}X_pX_{p'}/(8\tau^2)$.

Let $\sigma_{jk}=\sum_p\E[X_p]$. By~\eqref{eq:completion-omega},
$\sigma_{jk}=O((h+1)s/t^2)=O(\delta^2)$. Independence between copies
gives a sum of weighted probabilities of at most $\sigma_{jk}^2/(8\tau^2)$
in this family. To sum over all $j<k$ for a fixed leaf $v$, first fix
the other leaf $w$ of its copy. For either order of the two leaves,
the probabilities of their placements sum to at most one over $j<k$.
For each placement the sum from the second copy is bounded by
$\max_{j<k}\sigma_{jk}$. Thus, allowing both orders of the copies,
the contribution is at most
\[
 \frac{\max_{j<k}\sigma_{jk}}{4\tau^2}
 \sum_w\bigl(\omega(v,w)+\omega(w,v)\bigr)=O(\delta^2).
\]

For sufficiently small $\delta$, both sums in~\eqref{eq:weighted-avoidance}
are at most $2^{-7}=1/128$. Fix positions given by \cref{lem:weighted-avoidance}. In particular,
for every free pair $jk$ with $j<k$ we have
\begin{equation}\label{eq:free-pair}
 \sum\bar\ell(x,x')+\sum_p X_p<2\tau+4\tau=6\tau,
\end{equation}
where the first sum runs over all prescribed edges $ij,ik$ of different
copies using $x,x'\in S^*$, respectively.

\paragraph{Coloring the free pairs.}
In row $i$ call a part available if it lies outside $H$ and contains
no color prescribed in this row. If $i$ is early, the
$h+2-i$ root edges leave exactly $t-2-h$ free pairs and all $t-2-h$ parts
outside $H$ are available. Otherwise $t-i\le t-2-h$ and each prescribed
edge makes at most one part unavailable. Thus there are enough available
parts in each row. Since each copy has at most one leaf at $i$ and
at most $\Delta$ leaf edges there, every row has at least
$t-2-h-\Delta(h+1)\ge3(t-2)/4$ available parts.

For each row independently, choose a uniformly random injection from
its free pairs to its available parts. Give each free pair assigned to
part $a$ a color drawn independently from $W_a$. In any triangle with
a free pair the first two colors now lie in different parts. If either
of the first two pairs is free, this follows from the injection and
the choice of available parts. If both are prescribed, it follows from
\ref{it:comp-collision} for different copies and from
\ref{it:plan-parts} or \ref{it:comp-nonadjacent} for the same copy.

For each such triangle consider all assignments of parts and colors
to its free pairs that have positive probability and make it
inadmissible. For each assignment let $T$ be the event that it occurs. We again
apply \cref{lem:weighted-avoidance} with $r=6$. We put each $T$ in a family of
its own and give it weight one. For every free pair of row $i$ assigned to part $b$ by $T$, include
in $I_T$ two indices, the free pair itself and $(i,b)$. We regard these
as two disjoint sets of indices. Thus $|I_T|\le6$.

To obtain the coupling, add dummy positions in each row to make its
random injection a uniform bijection, and draw in advance an independent
color for every free pair and every available part of its row. To
condition on $T$, put the specified parts in place one at a time,
swapping the current position of each part with its required position.
After each swap the bijection is uniform subject to the assignments
made so far. Indeed, if $k$ positions were still unassigned, each
resulting bijection has exactly $k$ preimages, one for each possible
previous position of the specified part. Finally, replace the colors
drawn for the specified pairs and parts by the required colors. An
event $U$ with $I_U\cap I_T=\varnothing$ that occurred before a swap
uses neither the required position nor the part being moved there in
that row. Hence the swap preserves $U$, as do the changes of colors.

It remains to bound the sums of the probabilities of the events using
each index. Group the assignments on each triangle according to the
ordered triple $y$ recording the element of $S^*$ used on each prescribed
edge and the part assigned to each free pair. Since the edges using any
one element of $S^*$ form a matching, no such element occurs twice in $y$.
The first two entries lie in different parts, so $y$ is one of the triples
used to define $s$. If $y$ has $q$ random entries, the sum of the
probabilities for this triangle and this $y$ is at most
\begin{equation}\label{eq:event-probability}
 \left(\frac2{t-2}\right)^q p_y.
\end{equation}
Indeed, even after assigning a part to one other pair of the same row,
there are at least $3(t-2)/4-1\ge (t-2)/2$ choices, and given the parts the
probability of inadmissibility is $p_y$.

For a fixed free pair $f$ and $q\ge2$, at most $2(t-2)^{q-2}$ triangles
containing $f$ can give the same $y$. For a fixed index $(i,b)$ and
$q\ge1$, at most $2(t-2)^{q-1}$ triangles can give the same $y$ and assign
part $b$ in row $i$. To see this, consider the following cases.
\begin{itemize}
\item If $q=3$, there are $t-2$ triangles containing $f$ and
$\binom{t-1}{2}$ containing $i$.
\item If $q=2$, the edges using the unique fixed entry of $y$ form a
matching of size at most $h+1$. At most two of them meet $f$, each forming
one triangle with it. At most one contains $i$, and it lies in $t-2$ triangles. Each
of the others forms just one triangle with $i$, giving at most
$t-1+h\le2(t-2)$ triangles in total.
\item If $q=1$ and the free pair is $ij$ with $j>i$, the other two
edges are $ik,jk$ for some $k$. The fixed entry of $y$ for $ik$ precedes
the one for $jk$ for every possible position of $k$ relative to $i,j$.
By the matching property, the first fixed entry together with $i$
determines $k$, and the second together with $k$ determines $j$.
\end{itemize}
Multiplying these bounds by~\eqref{eq:event-probability} gives at most
$16p_y/(t-2)^2$ for $f$ when $q\ge2$ and $16p_y/(t-2)$ for $(i,b)$ for all
$q\ge1$. Since $\sum_y p_y=(t-2)s$ and $\sum_{y\text{ using }b}p_y\le (t-2)d_b$,
the corresponding sums are at most $16s/(t-2)$ and $16d_b$.

Finally, fix $f=jk$ with $j<k$ and suppose $q=1$. If the edges $ij,ik$
come from different copies and use $x,x'\in S^*$, respectively, the sum
of $p_y$ over possible parts for $jk$ is at most $(t-2)\bar\ell(x,x')$.
Within a single copy $p$, the sum over all possible common vertices $i$ and
parts is at most $(t-2)X_p$ by the definition of $\omega$. Thus
\eqref{eq:free-pair} and~\eqref{eq:event-probability} give a contribution
of at most $\frac2{t-2}\cdot 6\tau(t-2)=12\tau$.
The two sums for a free pair and for $(i,b)$ are therefore at most
$16\delta+12\tau$ and $16\delta$, respectively, since $b\notin H$.
Both are at most $1/128$ for sufficiently small $\delta$, and each event
uses at least one free pair. By \cref{lem:weighted-avoidance}, with
positive probability no such event occurs. Every triangle is then
admissible, which proves the lemma.
\end{proof}

\subsection{Sampling pairs of colors}\label{subsec:sample}

Suppose that we wish to use colors $c,c'$ in this order on two edges $ij,ik$ with
$i<j<k$. A color drawn from $W$ for $jk$ completes an admissible triple with probability
\[
 p(c,c')=1-g_{12}(c,c').
\]
If this probability is bounded away from zero, we can expect to find many choices
for the color of $jk$ in a random sample. We will join two sampled vertices
if the probability of completing their colors in level order is small.
In each part we then test one pair of vertices and delete the edge between
them if we find a color completing the pair. We will see in \cref{subsec:recover}
why it suffices to test one pair in each part.

Let $\mathcal B=\{B_1,\ldots,B_{t-2}\}$ be a partition into nonempty parts.
Fix an integer $M\ge8$ and set
\[
 L=4M^2,\qquad \gamma=\frac1{8M^2},\qquad
 U=\{(c,c')\in\mathcal C^2:p(c,c')<\gamma\}.
\]
Thus $U$ consists of the $\gamma$-nearly forbidden pairs in positions $1$ and $2$.
As in the proof of \cref{lem:asym-partition}, split each color $c$ into $M$ copies
$(c,1),\ldots,(c,M)$ of weight $w_c/M$. Write $V=\mathcal C\times[M]$,
let $\widehat w$ be the vector of these weights and put $\widehat W=W_{\widehat w}$.
The graph $G$ on $V$ is defined as in \cref{sub:partition}. That is, vertices
$(c,\ell)$ and $(c',\ell')$ of levels $\ell$ and $\ell'$ are adjacent if and only if
\[
 \ell\le\ell'\ \text{ and }\ (c,c')\in U
 \qquad\text{or}\qquad
 \ell\ge\ell'\ \text{ and }\ (c',c)\in U.
\]
In particular, when the levels agree, either order suffices.

For each $i\in[t-2]$, let $S_i$ be a random sample of $M$ vertices of $G$
drawn independently according to $\widehat W$ conditioned on
$V_i=B_i\times[M]$. Take these samples independently and put $S=\bigcup_{i=1}^{t-2} S_i$.
As in \cref{sub:partition}, we regard different occurrences of the same
vertex as distinct elements of $S$. For each $x\in S_i$, let
$v_x=(c_x,\ell_x)$ be the corresponding vertex of $G$. Thus $c_x$ has
distribution $W_i$ and $\ell_x$ is uniform on $[M]$, with all these
choices independent. Give each $x\in S_i$ weight $\lambda_x=(t-2)W(B_i)/M$ and
write $\lambda$ for the resulting measure on $S$. In particular,
$\lambda(S_i)=(t-2)W(B_i)$ and $\lambda(S)=t-2$.

Let $G_S$ be the graph on $S$ in which two distinct sampled vertices
$x,y$ are adjacent if and only if $v_x$ and $v_y$ are adjacent in $G$.
Here we also put a loop at each $x\in S$, which we count in
$\lambda^2(E(G_S))$ and ignore when considering independent sets.

For each $i\in[t-2]$, draw a further $L$ colors from $W$, with all $(t-2)L$
draws independent of one another and of $S$. Write $c_z$ for the color
obtained on draw $z$. Let $x,y$ be the first two vertices of $S_i$ in
the order in which they were drawn. If $\ell_x<\ell_y$, $(c_x,c_y)\in U$
and one of the $L$ draws $z$ for $i$ satisfies $(c_x,c_y,c_z)\in\mathcal A$,
delete the edge $xy$ and take the first such $z$ as its \emph{witness}.
Call the resulting graph $G'_S$. The deleted edges form a matching,
and the witness of an edge deleted in $S_i$ may lie in any part.

\begin{lemma}\label{lem:sample-independence}
For every integer $M\ge8$ there exist $\delta>0$ and an integer $t_8$ such that the
following holds for all integers $t\ge t_8$.
Let $\mathcal P=(\mathcal C,\mathcal A,\vec w)$ be a weighted palette excluding
$K_t^{(3)}$ and suppose that $\mathcal B$ is a partition of $\mathcal C$ into $t-2$
parts with $1/2\le (t-2)W(B_i)\le2$ for every $i\in[t-2]$ and
$0<\rho=\rho(\mathcal B)\le\delta(t-2)$.
For the random graph $G'_S$ defined above, we can choose a union $X$ of
samples $S_i$ such that
\[
 \alpha(G'_S-X)\le t-2\qquad\text{and}\qquad \E[\lambda(X)]\le\frac{\rho}{M}.
\]
\end{lemma}

The reason for considering independent sets of size $t-1$ is that there are $t-1$
edges in the first row of $K_t$. Order the vertices of an independent set of
$G'_S$ by nondecreasing level. For any two vertices $x,y$ in this order,
either $p(c_x,c_y)\ge\gamma$ or we already have a witness for $xy$.
We will use \cref{lem:blow-completion} to show that, after a suitable choice of $X$,
an independent set of this size gives a coloring satisfying~\eqref{eq:coloring}.

\begin{proof}
Fix $M\ge8$. For each $i\in[t-2]$, draw one more color from $W_i$,
independently of all other choices. We call these $t-2$ draws the
\emph{ordinary witnesses}. To apply \cref{lem:blow-completion}, form
the sample $S^*$ by taking each $x\in S$ with its color $c_x$ and
adjoining all $(t-2)L$ draws from $W$ and the $t-2$ ordinary witnesses.
As before, different occurrences of the same color are distinct.

We compute $s$ and the degrees $d_i$ of \cref{subsec:completion} on all
of $S^*$, including the draws from $W$ that did not serve as witnesses.
Deleting part $i$ means adding $S_i$ to $X$. This leaves $S^*$, and
hence $s$ and all $d_i$, unchanged.

\paragraph{Estimating the number of parts to delete.}
We mark part $i$ if two distinct vertices of $S_i$ are nonadjacent in $G'_S$.
Let $Z$ be the number of marked parts and let $Y_i$ be the number of edges in
$E(G_S)\setminus E(G'_S)$ whose witness lies in part $i$, counting each edge only once.
Put $a=(2(M+2)+L)^3$ and $b=4(M^2/\gamma+L)$. We claim that
\begin{equation}\label{eq:local-moments}
 \E[s]\le a\rho,\qquad \E[Z]\le b\rho,\qquad
 \E[Z^2]\le b^2(\rho+\rho^2),\qquad \E\left[\sum_iY_i^2\right]\le(1+2L)b\rho.
\end{equation}

Indeed, fix a color $c\in B_i$ and a position in a triple counted in $s$.
The probabilities of obtaining $c$ in this position sum to at most
\[
 (M+2)W_i(\{c\})+(t-2)Lw_c\le\bigl(2(M+2)+L\bigr)(t-2)w_c.
\]
The first term accounts for the $M$ vertices of $S_i$, the ordinary witness
in part $i$ and a fresh draw from $W_i$. The second accounts for the $(t-2)L$
draws from $W$. For any choice of distinct draws for the fixed entries
and parts for the random entries, the three colors are independent
before we reveal the sample.
Keeping only triples whose first two colors lie in different parts and using the factor
$1/(t-2)$ in the definition of $s$, we obtain
\[
\begin{aligned}
 \E[s]&\le a(t-2)^2
 \sum_{i\ne j}\ \sum_{c\in B_i,\,c'\in B_j}
 w_cw_{c'}\sum_{c'':\,(c,c',c'')\notin\mathcal A}w_{c''}\\
 &=a(t-2)^2\sum_{i\ne j}\ \sum_{c\in B_i,\,c'\in B_j}w_cw_{c'}g_{12}(c,c')\le a\rho
\end{aligned}
\]
by~\eqref{eq:local-error}.

If part $i$ is marked, then either $S_i$ contains an ordered pair of
distinct vertices $x,y$ with $p(c_x,c_y)\ge\gamma$ or we deleted the edge
between the first two vertices drawn in $S_i$. For these two vertices
$x,y$, the probability of deleting $xy$ given $c_x,c_y$ is at most
$Lp(c_x,c_y)$. A union bound and $W_i(\{c\})\le2(t-2)w_c$ give
\[
 \E[Z]\le 4(t-2)^2\left(\frac{M^2}{\gamma}+L\right)
 \sum_{i=1}^{t-2}\sum_{c,c'\in B_i}w_cw_{c'}p(c,c')\le b\rho.
\]
The parts are marked independently, so $\E[Z^2]\le\E[Z]+(\E[Z])^2$.
Similarly, for fixed $i$, each of the $t-2$ parts contributes independently
either zero or one to $Y_i$. It can contribute one only if one of its $L$
draws from $W$ lies in $B_i$. Hence
\[
 \E[Y_i]\le (t-2)L W(B_i)\le2L
 \qquad\text{and}\qquad
 \E[Y_i^2]\le \E[Y_i]+(\E[Y_i])^2\le(1+2L)\E[Y_i].
\]
Since $\sum_iY_i\le Z$, this proves~\eqref{eq:local-moments}.

\paragraph{Choosing the parts to delete.}
Let $\tau=10^{-6}$ and choose an integer $C\ge4M(6a+(1+2L)b)$.
Set $\Delta=\lceil M+C^2/\tau\rceil$ and take $\delta_0$ and $t_7$ to be the
constants $\delta$ and $t_7$ from \cref{lem:blow-completion} with $C^2$ in place
of $C$, $J=M+C+1$, maximum degree bound $\Delta$ and $R=M(\Delta+1)$.
Let
\[
 \eta=\min\{1,\delta_0,\gamma/(32\Delta)\}.
\]
We call an outcome \emph{good} if $s+Z\le\eta^2(t-2)/3$ and for every ordered pair
of distinct vertices $x,y\in S$ with $p(c_x,c_y)\ge\gamma$ there are at least
$\gamma(t-2)/4$ ordinary witnesses $z$ with $(c_x,c_y,c_z)\in\mathcal A$.

For a good outcome, delete all parts $i$ with $d_i>C^2$.
Also, for each edge deleted in forming $G'_S$, delete the part containing its
endpoints if the part $i$ of its witness satisfies $d_i>C^2$ or $Y_i>C$.
Since $\sum_i d_i=3s$, the number of parts deleted is at most
\[
 \frac{3s}{C^2}+\frac1C\sum_i(d_i+Y_i^2).
\]
Indeed, if $Y_i>C$ then $Y_i\le Y_i^2/C$, and if $Y_i\le C$ and $d_i>C^2$
then $Y_i\le d_i/C$. Each deleted part contributes
$\lambda(S_i)=(t-2)W(B_i)\le2$ to $\lambda(X)$.
By~\eqref{eq:local-moments} and our choice of $C$, the contribution of good
outcomes to $\E[\lambda(X)]$ is at most
\[
 \frac{2}{C}\bigl(6a+(1+2L)b\bigr)\rho\le\frac{\rho}{2M}.
\]

For all other outcomes delete all marked parts. Each remaining part induces
a clique in $G'_S$, so $\alpha(G'_S-X)\le t-2$.
To bound the expected weight of the deleted parts, first note that
\begin{align*}
 \E[Z\mathbf 1_{\{s+Z>\eta^2(t-2)/3\}}] \le\left(\E[Z^2]\frac{3\E[s+Z]}{\eta^2(t-2)}\right)^{1/2} \le\frac{b\rho}{\eta}\sqrt{3(a+b)\left(\frac1{t-2}+\delta\right)}
\end{align*}
by the Cauchy--Schwarz and Markov inequalities, \eqref{eq:local-moments}
and $\rho\le\delta(t-2)$.
Next condition on all choices except those of the ordinary witnesses, so that
$Z$ is fixed. For a pair with $p(c_x,c_y)\ge\gamma$, the expected number of
suitable ordinary witnesses is at least $\gamma(t-2)/2$, since
\[
 p(c_x,c_y)=\sum_{i=1}^{t-2}W(B_i)
 W_i\{c:(c_x,c_y,c)\in\mathcal A\}
 \quad\text{and}\quad W(B_i)\le\frac{2}{t-2}.
\]
By a Chernoff bound and a union bound over at most $M^2(t-2)^2$ pairs, the conditional
probability that the second condition fails is at most $M^2(t-2)^2\exp(-\gamma(t-2)/16)$.
Thus the contribution of the outcomes that are not good to $\E[\lambda(X)]$
is at most
\[
 2b\rho\left(\frac1\eta\sqrt{3(a+b)\left(\frac1{t-2}+\delta\right)}
             +M^2(t-2)^2\exp\left(-\frac{\gamma(t-2)}{16}\right)\right).
\]
Choose $\delta>0$ sufficiently small and then $t_8\ge t_7$ sufficiently large
in terms of $M$ so that this is at most $\rho/(2M)$ for $t\ge t_8$.
This gives the required bound on $\E[\lambda(X)]$.

\paragraph{Bounding the independence number.}
It remains to consider a good outcome. Let $H$ consist of all marked parts and
all parts $i$ with $d_i>\eta$. Then
\[
 h=|H|\le Z+3s/\eta\le\eta(t-2).
\]
Suppose for a contradiction that $G'_S-X$ has an independent set of size $t-1$.
Each part outside $H$ contains at most one of its vertices, so at least
$(t-1)-(t-2-h)=h+1$ of them lie in $H$.
In particular $h\ge1$. Choose $h+1$ of these vertices as the leaves of a graph $F$.
Join two leaves $x,y$ if they lie in the same part or
$\max\{\ell(c_x,c_y),\ell(c_y,c_x)\}>\tau$.

For a leaf $x\in S_i$, at most $M-1$ other leaves lie in $S_i$.
By~\eqref{eq:sample-degrees} and~\eqref{eq:sample-pair},
\[
 \sum_{y:\,c_y\notin B_i}\bigl(\ell(c_x,c_y)+\ell(c_y,c_x)\bigr)
 \le\sum_{y\ne x}\bar\ell(x,y)\le d_i\le C^2,
\]
where the sums are over leaves. Thus $F$ has maximum degree at most $\Delta$.
Choose a proper vertex-coloring $f\colon V(F)\to[\Delta+1]$ greedily and give
each leaf $x$ rank $(\ell_x-1)(\Delta+1)+f(x)$. This preserves the order
of different levels and gives different ranks to adjacent leaves.

For each edge $xy$ of $F$, write $x$ for the leaf of smaller rank.
If $xy$ was deleted in forming $G'_S$, then $\ell_x<\ell_y$. Take
$z_{xy}$ to be the witness found when we deleted $xy$. These edges
form a matching. For every other edge $xy$ of $F$ we have
$p(c_x,c_y)\ge\gamma$, since $x,y$ are nonadjacent in $G_S$ and
$\ell_x\le\ell_y$. This holds also if $\ell_x=\ell_y$, in which case
neither order lies in $U$.

Choose witnesses for the remaining edges one at a time. For each $xy$,
at least $\gamma(t-2)/4$ ordinary witnesses $z$ satisfy
$(c_x,c_y,c_z)\in\mathcal A$. Avoid all parts in $H$ and all parts
containing a witness already chosen for an edge of $F$. Since $F$ has
$h+1$ vertices and maximum degree at most $\Delta$, this excludes at most
\[
 h+\Delta(h+1)/2\le2\Delta\eta(t-2)
\]
choices.

Consider a triangle of $F$ containing $xy$ whose other two edges already
have witnesses. We require the colors of the three witnesses to form
an admissible triple in the order given by the ranks of the leaves.
Since the deleted edges form a matching, at least one of the other two
edges has an ordinary witness in a part $i$ with $d_i\le\eta$.
The three witnesses lie in distinct parts. Thus each choice excluded by
this triangle gives an inadmissible triple counted in $(t-2)d_i$, so the
triangle excludes at most $\eta(t-2)$ choices. Since $xy$ lies in at most
$\Delta$ triangles, in total we exclude at most $3\Delta\eta(t-2)<\gamma(t-2)/4$
choices. Take any remaining witness as $z_{xy}$.

The witnesses are distinct elements of $S^*\setminus S$, so together
with the leaves and their ranks they give a plan. Each part contains
at most $M$ leaves, at most $C$ witnesses of deleted edges used in the
plan and at most one ordinary witness. Every part containing a leaf or
a witness of the plan has degree at most $C^2$, and the edges whose
witnesses lie in parts from $H$ form a matching.
The definition of adjacency in $F$ gives
\ref{it:comp-nonadjacent} of \cref{lem:blow-completion}.
Finally, $s,h\le\eta(t-2)\le\delta_0(t-2)$ and $d_i\le\eta\le\delta_0$ outside $H$.
Hence \cref{lem:blow-completion} shows that $K_t^{(3)}$ admits $\mathcal P$,
a contradiction.
\end{proof}

\subsection{Proof of local stability}\label{subsec:recover}

Recall that in \cref{sub:partition} we found a partition of the colors by applying
\cref{lem:partition-graph} to a graph on copies of the colors. We will do the same
here. Two differences are important. First, the error we can afford now depends
on $\rho(\mathcal B_1)$, which may be arbitrarily small. We will use the edges deleted
in forming $G'_S$ to estimate the error in replacing $g_{12}$ by the indicator of
$U$. Second, the sampled vertices need not have equal weights. We take
these weights into account when choosing a random order on $S$.

\begin{proof}[Proof of \cref{thm:blowup}]
Let $\mu_2$ be the constant from \cref{lem:partition-graph}
and fix an integer $M\ge10^{11}\mu_2$.
Take $\delta$ and $t_8$ from \cref{lem:sample-independence} for this $M$.
Let $\mu_1$ and $t_6$ be the constants $\delta$ and $t_6$ given by
\cref{lem:reference-partition} with $\eps=\delta$, decreasing $\mu_1$ if necessary
so that $\mu_1<1$. Set $t_2=\max\{t_6,t_8\}$.

Fix $t\ge t_2$ and let $\mathcal P=(\mathcal C,\mathcal A,\vec w)$ be as in
\cref{thm:blowup}. Every standard palette has density $1-1/(t-2)$.
Suppose for a contradiction that $d(\mathcal P)\ge1-1/(t-2)$ and $\mathcal P$
is not standard. By~\eqref{eq:local-hypothesis} and \cref{lem:reference-partition},
after splitting colors if necessary, we can choose a partition
$\mathcal B_1=\{B_1,\ldots,B_{t-2}\}$ such that for every $i\in[t-2]$,
\[
 0<\rho_*\le \rho=\rho(\mathcal B_1)\le37\rho_*,\qquad \rho\le\delta(t-2)
 \qquad\text{and}\qquad \tfrac12\le(t-2)W(B_i)\le2.
\]
As before, we keep the same notation for the palette after splitting.
Take $U,G,S,G_S,G'_S$ as in \cref{subsec:sample} and let $X$ be given by
\cref{lem:sample-independence}. Write $\zeta=\lambda(X)$, so $\E[\zeta]\le \rho/M$.

\paragraph{The weight of the edges.}
Put $D=(t-2)^2 W^3(\mathcal A\triangle\mathcal A_U)$. Then
\[
 D=(t-2)^2\sum_{c,c'} w_c w_{c'}\bigl|g_{12}(c,c')-\mathbf 1_{\{(c,c')\in U\}}\bigr|.
\]
The contribution to $D$ of pairs in $U$ whose colors lie in the same part is
\[
 A=(t-2)^2\sum_{i=1}^{t-2}\sum_{(c,c')\in B_i^2\cap U} w_c w_{c'}p(c,c').
\]
For every other pair in $U$ we have $p(c,c')<\gamma\le2\gamma g_{12}(c,c')$.
Consequently, by~\eqref{eq:local-error},
\begin{equation}\label{eq:local-rounding}
\begin{aligned}
 (t-2)^2 W^2(U)+D
 &=(t-2)^2\left(1-d(\mathcal P)+2\sum_{(c,c')\in U}w_c w_{c'}p(c,c')\right)\\
 &\le t-2+2A+4\gamma \rho.
\end{aligned}
\end{equation}

We next compare $(t-2)^2 W^2(U)$ with the expected weight of the edges of $G_S$.
By the triangle inequality,
\begin{equation}\label{eq:local-U-B}
 (t-2)^2 W^2\bigl(U\triangle E(G_{\mathcal B_1})\bigr)
 =(t-2)^2 W^3(\mathcal A_U\triangle\mathcal A_{\mathcal B_1})\le D+\rho.
\end{equation}
Let $U^{\mathsf T}=\{(c',c):(c,c')\in U\}$. For two independent uniform levels,
each strict order has probability $(1-1/M)/2$ and equality has probability $1/M$.
If the levels agree, the pair of colors need only belong to $U\cup U^{\mathsf T}$.
It follows that
\begin{equation}\label{eq:local-levels}
\begin{aligned}
 (t-2)^2\widehat W^2(E(G))
 &=(t-2)^2\left(W^2(U)+\frac1{2M}W^2(U\triangle U^{\mathsf T})\right)\\
 &\le(t-2)^2 W^2(U)+\frac{D+\rho}{M},
\end{aligned}
\end{equation}
where we used the symmetry of $E(G_{\mathcal B_1})$ and~\eqref{eq:local-U-B}.

For $x\in S_i$ and $v\in V_i$, we have
\[
 \lambda_x\Pr[v_x=v]=\frac{(t-2)W(B_i)}{M}\cdot
 \frac{\widehat w_v}{W(B_i)}=\frac{t-2}{M}\widehat w_v.
\]
Hence, for every function $f$ on $V$,
\begin{equation}\label{eq:local-sample-colors}
 \E\left[\sum_{x\in S}\lambda_x f(v_x)\right]=(t-2)\sum_{v\in V}\widehat w_v f(v).
\end{equation}
For distinct $x,y\in S$, the vertices $v_x$ and $v_y$ are drawn
independently. If we choose $x,y$ independently and uniformly from $S_i$,
then $x=y$ with probability $1/M$. In this case $G_S$ has a loop at $x$
whether or not $G$ has a loop at $v_x$. Therefore
\begin{equation}\label{eq:local-sample-edges}
 \E[\lambda^2(E(G_S))]=(t-2)^2\widehat W^2(E(G))+b,\quad
 b=\frac{(t-2)^2}{M}\sum_i\widehat W^2\bigl(V_i^2\setminus E(G)\bigr)
 \le\frac{D+\rho}{M}.
\end{equation}
Indeed, averaging over the levels within each part as in~\eqref{eq:local-levels}
gives $Mb\le(t-2)^2 W^2(E(G_{\mathcal B_1})\setminus U)$, so the bound follows
from~\eqref{eq:local-U-B}.

We now show that the edges deleted in forming $G'_S$ have expected weight at
least $2A$. Fix $i\in[t-2]$ and let $x,y$ be the first two vertices of
$S_i$ in the order in which they were drawn. Condition on $c_x=c$ and
$c_y=c'$ with $(c,c')\in U$. Since $p=p(c,c')<\gamma$ and $L\gamma=1/2$,
the probability that at least one of the $L$ further draws from $W$
for $i$ completes the pair is
\[
 1-(1-p)^L\ge Lp-\binom L2p^2\ge\tfrac34 Lp=3M^2p.
\]
Independently, we have $\ell_x<\ell_y$ with probability $(1-1/M)/2$.
When both events occur, we delete an edge of weight $2\lambda_x\lambda_y$,
counting both orders. Since $\lambda_x W_i(\{c\})=(t-2)w_c/M$ for $c\in B_i$,
summing over the parts gives
\begin{equation}\label{eq:local-witness-gain}
\begin{aligned}
 \E\bigl[\lambda^2(E(G_S)\setminus E(G'_S))\bigr]
 &\ge 3(1-1/M)(t-2)^2
 \sum_i\sum_{(c,c')\in B_i^2\cap U}w_c w_{c'}p(c,c')\\
 &=3(1-1/M)A\ge2A.
\end{aligned}
\end{equation}
Combining~\eqref{eq:local-rounding}, \eqref{eq:local-levels},
\eqref{eq:local-sample-edges} and~\eqref{eq:local-witness-gain}, we obtain
\begin{equation}\label{eq:local-upper}
 \E[\lambda^2(E(G'_S))]+D\le t-2+4\gamma \rho+\frac{2(D+\rho)}{M}.
\end{equation}

On the other hand, let $F=G'_S-X$ and order its vertices at random as in the
proof of \cref{lem:partition-graph}, with probabilities proportional to their weights.
The vertices that come first in their own neighborhoods form an independent set.
Since every vertex has a loop and $\alpha(F)\le t-2$, the Cauchy--Schwarz inequality gives
\begin{align*}
 (t-2-\zeta)^2
 &=\left(\sum_{x\in V(F)}\lambda_x\right)^2 \le\left(\sum_{x\in V(F)}\frac{\lambda_x}{\lambda(N_F(x))}\right)
     \left(\sum_{x\in V(F)}\lambda_x\lambda(N_F(x))\right)
 \le(t-2)\lambda^2(E(F)).
\end{align*}
It follows that $\E[\lambda^2(E(G'_S))]\ge t-2-2\E[\zeta]\ge t-2-2\rho/M$.
Substituting this in~\eqref{eq:local-upper} yields
\[
 (1-2/M)D\le(4/M+4\gamma)\rho.
\]
Since $\gamma=1/(8M^2)$ and $M\ge8$, we conclude that
\begin{equation}\label{eq:local-edges}
 D\le6\rho/M,\quad b\le2\rho/M
 \quad\text{and}\quad
 t-2-4\rho/M\le(t-2)^2\widehat W^2(E(G))\le t-2+8\rho/M.
\end{equation}
Indeed, the lower bound follows from~\eqref{eq:local-sample-edges} and
$E(G'_S)\subseteq E(G_S)$. For the upper bound, use~\eqref{eq:local-levels}
and $(t-2)^2 W^2(U)\le(t-2)^2(1-d(\mathcal P))+D\le t-2+D$.

\paragraph{Ordering the sample.}
As in the proof of \cref{lem:asym-partition}, let $\tilde G$ be obtained from $G$
by deleting all edges incident to vertices $v$ with $\widehat W(N_G(v))>2/(t-2)$,
keeping the vertex set and all vertex weights unchanged.

\begin{claim}\label{claim:local-partition}
The weighted graph $(\tilde G,\widehat w)$ satisfies the three hypotheses of
\cref{lem:partition-graph} with parameter $\delta^*=\frac{10^6\rho}{M(t-2)}$.
\end{claim}

\begin{proof}[Proof of Claim]
\renewcommand{\qedsymbol}{\ensuremath{\blacksquare}}
We will use the two sets $I$ and $J$ from the proof of \cref{claim:ranked-graph}
with a slight modification. Here the vertices of $G_S$ need not have equal
weights, and we only have a bound on the expected weight of $X$.
Independently of the sample and of the choice of $X$, choose independent
random variables $T_x$, $x\in S$, with
\[
 \Pr[T_x>u]=\exp(-\lambda_x u)\qquad(u\ge0).
\]
Order the vertices of $G_S$ by increasing $T_x$. Since each vertex has
a loop, $x\in N_{G_S}(x)$ for every $x\in S$. Let $I$ consist of the
vertices $x$ that come first in $N_{G_S}(x)$. Let $J$ consist of those
$x$ with $T_x\le1$ for which exactly one neighbor precedes $x$ and this
neighbor lies outside $I$. We define both sets on all of $S$ before
deleting $X$.
The restriction $T_x\le1$ ensures that
$\Pr[x\in J\mid G_S,X]\le1-\exp(-\lambda_x)\le\lambda_x$.

As before, $I$ is independent, no edge joins $I$ to $J$, and $J$ induces a forest
when we ignore loops. Indeed the last vertex of a cycle would have at least two
earlier neighbors. Since $G_S$ contains $G'_S$, we have
\begin{equation}\label{eq:local-independent}
 |I\setminus X|+\tfrac12|J\setminus X|\le\alpha(G_S-X)\le t-2.
\end{equation}

\paragraph{Neighborhood weights.}
For $v\in V$ write $D_v=(t-2)\widehat W(N_G(v))$, and for $x\in S$ put
$D_x^S=\lambda(N_{G_S}(x))$. Given the sample and $X$, the probability that
$x\in I$ is
\[
 \int_0^\infty\lambda_x\exp(-D_x^S u)\,du=\frac{\lambda_x}{D_x^S}.
\]
To estimate how much we lose by deleting $X$, we use the convex function
\[
 f(u)=\frac4{1+u}-1=2-u+\frac{(u-1)^2}{1+u}\qquad(u\ge0).
\]
For $u>0$ we have $f(u)\le1/u$ since $1/u-f(u)=(u-1)^2/(u(1+u))$.
Also, $f(u)\le3$ and $|f'(u)|\le4$ for all $u\ge0$. Hence
\[
 \E[|I\setminus X|\mid G_S,X]\ge
 \sum_{x\in S}\lambda_x f(D_x^S)-3\zeta.
\]

Fix $x\in S_i$. Conditional on $v_x=v$, all other vertices are still
drawn independently from their respective parts. The loop at $x$
contributes $\lambda_x$ to $D_x^S$ in place of the expected contribution
of an independent draw from $V_i$. Thus
\[
 \E[D_x^S\mid v_x=v]=D_v+b_v,\qquad
 b_v=\frac{t-2}{M}\widehat W\bigl(V_i\setminus N_G(v)\bigr).
\]
By~\eqref{eq:local-sample-edges}, $(t-2)\sum_{v\in V}\widehat w_v b_v=b$.
Using Jensen's inequality conditional on $v_x$, we have
$\E[f(D_x^S)\mid v_x=v]\ge f(D_v+b_v)\ge f(D_v)-4b_v$.
Now~\eqref{eq:local-sample-colors} and~\eqref{eq:local-edges} give
\[
\begin{aligned}
 \E[|I\setminus X|]
 &\ge(t-2)\sum_{v\in V}\widehat w_v f(D_v)-4b-3\E[\zeta]\\
 &\ge 2(t-2)-(t-2)^2\widehat W^2(E(G))-4b-3\E[\zeta] +(t-2)\sum_{v\in V}\widehat w_v(\sqrt{D_v}-1)^2\\
 &\ge t-2-\frac{19\rho}{M}+(t-2)\sum_{v\in V}\widehat w_v(\sqrt{D_v}-1)^2,
\end{aligned}
\]
where we used $(u-1)^2/(1+u)\ge(\sqrt u-1)^2$.
It follows from~\eqref{eq:local-independent} and $\E[|J\cap X|]\le\E[\zeta]$ that
\begin{equation}\label{eq:local-degrees}
 (t-2)\sum_{v\in V}\widehat w_v(\sqrt{D_v}-1)^2\le\frac{19\rho}{M}
 \qquad\text{and}\qquad \E[|J|]\le\frac{39\rho}{M}.
\end{equation}

If $D_v>2$, then $D_v\le12(\sqrt{D_v}-1)^2$. Counting both orders of each
deleted edge and using~\eqref{eq:local-degrees}, we obtain
\[
 (t-2)^2\widehat W^2\bigl(E(G)\setminus E(\tilde G)\bigr)
 \le2(t-2)\sum_{v:\,D_v>2}\widehat w_v D_v\le\frac{456\rho}{M}.
\]
Thus $(t-2)^2\widehat W^2(E(\tilde G))\ge t-2-460\rho/M$ by~\eqref{eq:local-edges}.
Moreover, since $(\sqrt u-\sqrt v)^2\le|u-v|$ for $u,v\ge0$, the same calculation
as in the proof of \cref{claim:ranked-graph} gives
\[
 \sum_{v\in V}\widehat w_v
 \left(\sqrt{\widehat W(N_{\tilde G}(v))}-\frac1{\sqrt{t-2}}\right)^2
 \le 2(19+456)\frac{\rho}{M(t-2)^2}.
\]
This verifies~\ref{it:partition-edges} and~\ref{it:partition-neighborhoods}
of \cref{lem:partition-graph}.

\paragraph{Induced paths.}
Let $\mathcal T$ be the set of ordered triples in \cref{lem:partition-graph}
for $\tilde G$. As in \cref{claim:ranked-graph}, we bound the weight of
$\mathcal T$ by estimating $\E[|J|]$ from below.

Fix distinct $x_1,x_2,x_3\in S$ such that $x_1x_2,x_2x_3$ are edges of
$G_S$ and $x_1x_3$ is not. Let $Q=N_{G_S}(x_1)\cup N_{G_S}(x_2)$, which
contains all three vertices. Consider the event that $x_3,x_2,x_1$
are the first three vertices of $Q$ in this order and $T_{x_1}\le1$.
Then $x_2$ is the only neighbor preceding $x_1$ and $x_3$ is the only neighbor
preceding $x_2$. Hence $x_1\in J$, and for fixed $x_1$ the event can occur for
at most one ordered pair $(x_2,x_3)$.

Given the sample, put $u_i=T_{x_i}$ for $i\in[3]$.
On $0<u_3<u_2<u_1<1$ the joint density of these times multiplied by the
probability that the other vertices in $Q$ come after $x_1$ is
\[
 \left(\prod_{i=1}^3\lambda_{x_i}\exp(-\lambda_{x_i}u_i)\right)
 \exp\left(-u_1\sum_{x\in Q\setminus\{x_1,x_2,x_3\}}\lambda_x\right)
 \ge\lambda_{x_1}\lambda_{x_2}\lambda_{x_3}\exp(-\lambda(Q)).
\]
Integrating over this region gives a lower bound of
$\lambda_{x_1}\lambda_{x_2}\lambda_{x_3}\exp(-\lambda(Q))/6$
for the conditional probability of the event.

Now condition only on $v_{x_i}=v_i$ for $i\in[3]$, where
$(v_1,v_2,v_3)\in\mathcal T$. The vertices $v_1,v_2,v_3$ of $G$ need
not be distinct, even though $x_1,x_2,x_3$ are distinct elements of $S$.
Each $v_i$ is incident to an edge of $\tilde G$, so the three pairs have the same
adjacency status in $G$ as in $\tilde G$, and $D_{v_i}\le2$.
For $i=1,2$, the expected weight of the neighbors of $x_i$ outside
$\{x_1,x_2,x_3\}$ is at most $D_{v_i}$ by independence of the remaining
draws. Each of $x_1,x_2,x_3$ has weight at most $2/M$. Hence the
conditional expectation of $\lambda(Q)$ is at most $4+12/M\le6$.
By Jensen's inequality the conditional expectation of $\exp(-\lambda(Q))$
is at least $\exp(-6)$.

For any $a_1,a_2,a_3\in[t-2]$ there are at least $M(M-1)(M-2)$ ways to
choose distinct $x_1,x_2,x_3$ with $x_i\in S_{a_i}$ for $i\in[3]$,
even if some of the parts coincide. For $v_i\in V_{a_i}$ we have
$\lambda_{x_i}\Pr[v_{x_i}=v_i]=(t-2)\widehat w_{v_i}/M$.
Summing the preceding lower bound over all such choices and over $\mathcal T$, we obtain
\[
 \frac{39\rho}{M}\ge\E[|J|]\ge
 \frac{\exp(-6)}{6}\cdot\frac{M(M-1)(M-2)}{M^3}(t-2)^3\widehat W^3(\mathcal T)
 \ge\frac{\exp(-6)}{16}(t-2)^3\widehat W^3(\mathcal T).
\]
Thus $\widehat W^3(\mathcal T)\le\frac{10^6\rho}{M(t-2)^3}=\frac{\delta^*}{(t-2)^2}$.
This proves~\ref{it:partition-triples} and completes the proof of the claim.
\end{proof}

\paragraph{Improving the partition.}
Apply \cref{lem:partition-graph} to $(\tilde G,\widehat w)$ with parameter
$\delta^*=\frac{10^6\rho}{M(t-2)}$ as in \cref{claim:local-partition}.
After splitting vertices and adding empty parts if necessary, we obtain
a partition $\mathcal B'$ of $V$ into $t-2$ parts. Keeping the notation
$G,V,\widehat w,\widehat W$ after splitting, the bound on the weight of the
deleted edges gives
\[
 (t-2)^2\widehat W^2\bigl(E(G)\triangle E(G_{\mathcal B'})\bigr)
 \le \frac{456\rho}{M}+(t-2)\mu_2\delta^*
 =\frac{(456+10^6\mu_2)\rho}{M}.
\]
Let $U'$ consist of the ordered pairs of copies whose original colors form
a pair in $U$. The construction of $G$ is the same as in the proof of
\cref{lem:asym-partition}, with $M$ levels in place of $N$.
In particular, further splitting preserves the total weight of the copies of
each color at each level. Hence the argument with four levels
in~\eqref{eq:rank-symmetry} gives
\[
 \widehat W^2(U'\triangle E(G))
 \le W^2(U\triangle U^{\mathsf T})
 \le1024\,\widehat W^2\bigl(E(G)\triangle E(G_{\mathcal B'})\bigr).
\]

Finally, split the colors of $\mathcal P$ in the same way and denote the
resulting palette by $\mathcal P'=(V,\mathcal A',\widehat w)$.
By the definition of splitting we have
$(t-2)^2\widehat W^3(\mathcal A'\triangle\mathcal A_{U'})=D$.
Since membership in both $\mathcal A_{U'}$ and $\mathcal A_{\mathcal B'}$
depends only on the first two colors, it follows from~\eqref{eq:local-edges}
and the choice of $M$ that
\begin{align*}
 \rho_*&\le(t-2)^2\widehat W^3(\mathcal A'\triangle\mathcal A_{\mathcal B'})
 \le D+(t-2)^2\widehat W^2\bigl(U'\triangle E(G_{\mathcal B'})\bigr)\\
 &\le \bigl(6+1025(456+10^6\mu_2)\bigr)\frac{\rho}{M}
 \le\frac{\rho}{74}\le\frac{\rho_*}{2}.
\end{align*}
This contradicts $\rho_*>0$ and proves \cref{thm:blowup}.
\end{proof}

\section{Proof of the embedding lemma}\label{sec:reduction}\label{sec:shifts}

In this section we prove \cref{lem:global}. We use the notation
of~\cref{sub:global-statement}.
Given $\eps\in(0,1)$, let $\delta=\eps/256$. Fix $\kappa\ge1$ and $0<\eta<1$,
and let $t$ be sufficiently large in terms of $\eps,\kappa$ and $\eta$.
Let $\mathcal P=(\mathcal C,\mathcal A,\vec w)$ be a weighted palette
with $g(c)\le\kappa/(t-2)$ for every $c\in\mathcal C$, and write
$W=W_{\vec w}$. 
Recall that
$U_{ij}=\{(c,c')\in\mathcal C^2:g_{ij}(c,c')>1-\eta\}$
for $1\le i<j\le3$. We assume that
\begin{equation}\label{eq:embed-pair-hyp}
 \sum_{1\le i<j\le3}W^2(U_{ij})\le\frac{1+\delta}{t-2},
 \qquad
 \max\{W^2(U_{12}),W^2(U_{23})\}\le\frac{1-\eps}{t-2}.
\end{equation}

Consider the complete graph $K_t$ on $[t]$. The vertex sets of its
triangles are precisely the edges of $K_t^{(3)}$.
By~\eqref{eq:coloring}, to show that $K_t^{(3)}$ admits $\mathcal P$,
it suffices to find an edge-coloring 
$\chi\colon\binom{[t]}{2}\to\mathcal C$ of $K_t$ such that
\begin{equation}\label{eq:embedding-coloring}
 \bigl(\chi(xy),\chi(xz),\chi(yz)\bigr)\in\mathcal A
 \qquad\text{for all }1\le x<y<z\le t.
\end{equation}
We call a triangle \emph{admissible} if its colors satisfy this condition.

Suppose that we color the edges of $K_t$ independently according to $W$.
Each triangle is inadmissible with probability $1-d(\mathcal P)$.
This probability is small, but each edge lies in $t-2$ triangles,
so the expected number of inadmissible triangles through it need
not be small. To overcome this difficulty, we take the following approach. 
We first partition the vertices into clusters and decompose the complete bipartite graph
 between each pair of clusters into perfect matchings. 
Then we give most of these matchings a list of candidate colors
and show that we can choose one color from each list such that
every triangle is admissible.

\subsection{Outline of the embedding}\label{sub:embedding}

To make the argument easier to follow, we first outline the proof
of~\cref{lem:global}.
We construct an edge-coloring satisfying~\eqref{eq:embedding-coloring}
by the following seven steps.

\paragraph{Step 1. \enspace Partitioning the vertices.}
Let $R$ be a large integer and put $m=\lceil t/R\rceil$. To have
clusters of equal size, we work with $K_{Rm}$ on $[Rm]$ and at the
end restrict the coloring to $[t]$. Partition $[Rm]$ into consecutive
clusters $V_1,\ldots,V_R$ of size $m$, in this order, and write
\[
 V_i=\{v^i_0,v^i_1,\ldots,v^i_{m-1}\},
 \qquad v^i_0<v^i_1<\cdots<v^i_{m-1}.
\]
We call pairs within a cluster \emph{internal pairs}.

Note that each internal pair lies in only $m-2$ triangles within its
cluster. In \cref{sub:labels}, we use the Lov\'asz local lemma
to color the internal pairs such that every triangle within a
cluster is admissible. We color the internal pairs in the same way for every cluster,
that is, for any two clusters $V_i$ and $V_j$, we have
\[
 \chi(v_r^i v_s^i)=\chi(v_r^j v_s^j)
 \qquad (0\le r<s<m).
\]

Now consider an edge $xy$ between $V_i$ and $V_j$.
Of the $Rm-2$ triangles containing $xy$, only a proportion
$2(m-1)/(Rm-2)$ have their third vertex in $V_i\cup V_j$.
Each of these triangles already has one edge colored.
The remaining $(R-2)m$ triangles meet three distinct clusters.
For any three clusters, we shall use perfect matchings to partition
the $m^3$ triangles meeting all three into $m^2$ classes of $m$
vertex-disjoint triangles. 

\paragraph{Step 2. \enspace Decomposing the edges between clusters into perfect matchings.}
For $ij\in\binom{[R]}2$ with $i<j$, we say that the edges between
$V_i$ and $V_j$ have \emph{type} $ij$. We partition these edges into
the $m$ perfect matchings
\[
 \mathcal M^{ij}_s=\{v^i_r v^j_{r+s}:r\in\mathbb Z/m\mathbb Z\},
 \qquad s\in\mathbb Z/m\mathbb Z,
\]
where subscripts are taken modulo $m$. We give all edges of each
matching the same color.

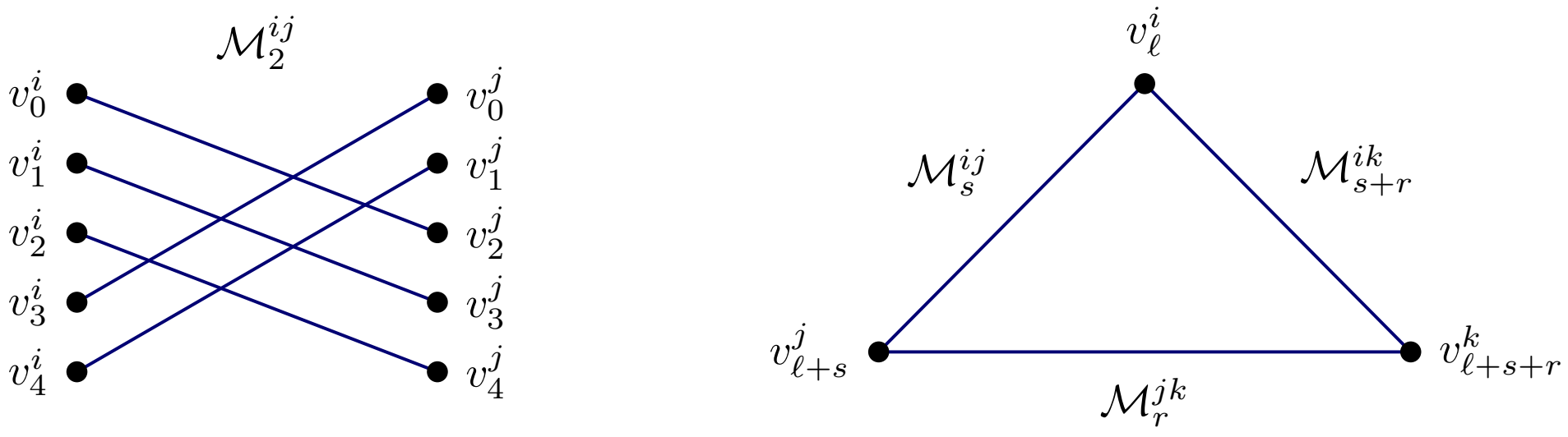
\begin{figure}[!ht]
\centering
\begin{tikzpicture}[x=1cm,y=1cm,every node/.style={font=\small},
  vertex/.style={circle,inner sep=1.7pt,fill=black},
  shiftline/.style={draw=blue!45!black,line width=.74pt}]
 \begin{scope}[shift={(0,.06)}]
 \foreach \u in {0,...,4}{
   \pgfmathtruncatemacro{\vnext}{mod(\u+2,5)}
   \draw[shiftline] (0,2.24-.56*\u) -- (2.9,2.24-.56*\vnext);
 }
 \foreach \u in {0,...,4}{
   \node[vertex,label=left:{$v^i_{\u}$}] at (0,2.24-.56*\u) {};
   \node[vertex,label=right:{$v^j_{\u}$}] at (2.9,2.24-.56*\u) {};
 }
 \node at (1.45,2.65) {$\mathcal M^{ij}_2$};
 \end{scope}
 \begin{scope}[shift={(6.45,.22)}]
  \coordinate (I) at (2.14,2.16);
  \coordinate (J) at (0,0);
  \coordinate (K) at (4.28,0);
  \draw[shiftline] (J) -- node[above left=1pt] {$\mathcal M^{ij}_s$} (I)
                  -- node[above right=1pt] {$\mathcal M^{ik}_{s+r}$} (K);
  \draw[shiftline] (J) -- node[below=2pt] {$\mathcal M^{jk}_r$} (K);
  \node[vertex,label=above:{$v^i_\ell$}] at (I) {};
  \node[vertex,label=left:{$v^j_{\ell+s}$}] at (J) {};
  \node[vertex,label=right:{$v^k_{\ell+s+r}$}] at (K) {};
 \end{scope}
\end{tikzpicture}
\caption{A perfect matching for $m=5$ and one of the $m$ triangles
represented by a shift triangle.}\label{fig:shift-triangle}
\end{figure}

To see how these matchings give the classes in Step~1,
fix $i<j<k$ and let $s,r\in\mathbb Z/m\mathbb Z$. The matchings $\mathcal M^{ij}_s$ and
$\mathcal M^{jk}_r$ form $m$ vertex-disjoint paths of length two
through $V_j$. The edges completing these paths to triangles form
precisely $\mathcal M^{ik}_{s+r}$ (see~\cref{fig:shift-triangle}).
These $m$ triangles form one class. Each triangle meeting $V_i,V_j,V_k$
determines $s$ and $r$ uniquely, so the $m^2$ choices of $(s,r)$
give the required partition. Since the clusters are consecutive
and each matching is monochromatic, all triangles in a class have
the same ordered triple of colors.

We identify each type $ij$ with the edge $ij$ of $K_R$ on $[R]$.
Each edge $ij$ has $m$ \emph{positions} $(ij,s)$, one for each cyclic
shift $s\in\mathbb Z/m\mathbb Z$. The color at $(ij,s)$ is the color
of the matching $\mathcal M^{ij}_s$.
For a triangle $ijk$ of $K_R$ with $i<j<k$, a \emph{shift triangle}
is an ordered triple of positions of the form
\begin{equation}\label{eq:embed-shifts}
       (ij,s),\qquad (ik,s+r),\qquad (jk,r).
\end{equation}
This shift triangle represents the class indexed by $(s,r)$.
We read the colors of the three matchings in the order shown.
Moreover, any two positions of adjacent types lie in a unique shift triangle.
Indeed, two adjacent edges of $K_R$ determine the third edge of a
triangle, and any two of $s,r,s+r$ determine the remaining shift.

\paragraph{Step 3. \enspace Choosing candidate colors for each type.}
Note that each position $(ij,s)$ belongs to $(R-2)m$ shift triangles.
By Step~2, any two of these shift triangles have only $(ij,s)$
in common.
If we color the matchings independently according to $W$, we face
much the same difficulty as before. We shall therefore give most of the $m$ matchings of each type
a list of candidate colors (see~\cref{sub:draw}) and postpone
the final choice.

For each type $ij$, we choose colors independently with replacement
according to $W$. We give each occurrence a distinct \emph{label}
and denote the set of these labels by $\mathcal L_{ij}$.
For each $x\in\mathcal L_{ij}$, let $c_x$ be its color.
Distinct labels may have the same color.
A label may occur in several lists of its type, but we shall choose it
at most once. We therefore aim to retain slightly more than $m$ labels
of each type.

Consider again $\mathcal M_s^{ij}$ and $\mathcal M_r^{jk}$ in
\cref{fig:shift-triangle}. Their colors occupy the first and third
coordinates of the color triple. For labels $x$ and $y$ of types
$ij$ and $jk$, respectively, the colors available for
$\mathcal M_{s+r}^{ik}$ have total weight
\[
 W(\{d\in\mathcal C:(c_x,d,c_y)\in\mathcal A\})=1-g_{13}(c_x,c_y).
\]
We want this weight to be at least $\eta$ for every pair of retained
labels of these types. We therefore construct an auxiliary graph $G_U$
on $\bigcup_{1\le i<j\le R}\mathcal L_{ij}$.
For each $i<j<k$, we join $x\in\mathcal L_{ij}$ to
$y\in\mathcal L_{jk}$ if $(c_x,c_y)\in U_{13}$.
We do the same for the other two pairs of types, using $U_{12}$
and $U_{23}$ in the corresponding coordinates.
In \cref{lem:independent-labels} we use both bounds
in~\eqref{eq:embed-pair-hyp} to find an independent set $I$ in $G_U$
containing at least $(1+\delta)m$ labels of each type.
We now retain only the labels in $I$.

\paragraph{Step 4. \enspace Coloring a small proportion of the perfect matchings.}
For two retained labels $x$ and $y$ of adjacent types, let
$A_{xy}$ be the set of colors that complete the pair to an
admissible triple in the order prescribed by~\eqref{eq:embed-shifts}.
By Step~3, $W(A_{xy})\ge\eta$.
However, the list for the third matching might contain none
of these colors.
We therefore construct a second auxiliary graph $G_\tau$ on the
labels retained from $I$, where $\tau>0$ is small.
Two vertices $x$ and $y$ are adjacent in $G_\tau$ if and only if
their types share exactly one cluster and
$W(A_{xy})<1-\tau$. Consider again the labels $x$ and $y$ of types $ij$ and $jk$,
respectively, in Step~3. 
\begin{itemize}
\item If $g_{13}(c_x,c_y)\le\tau$, then
$W(A_{xy})\ge1-\tau$, so $xy\notin E(G_\tau)$.
Such pairs may still give rise to conflicts, that is,
combinations of label choices that may lead to an
inadmissible triangle. In Step~6 we bound the number
of such conflicts, and in Step~7 we choose the labels
so as to avoid them.

\item If $g_{13}(c_x,c_y)>\tau$, then $xy\in E(G_\tau)$.
In this case, we want to ensure that whenever we choose $x$
for $\mathcal M_s^{ij}$ and $y$ for $\mathcal M_r^{jk}$,
the third matching $\mathcal M_{s+r}^{ik}$ has already been
assigned a color in $A_{xy}$.

To achieve this, we color a small proportion of the perfect
matchings before constructing the lists. Let $D$ be the set of positions colored at this stage.
We call the remaining positions \emph{free}.
Suppose, for example, that the list at $(jk,r)$ already
contains $y$.
We allow $x$ to be added to the list at $(ij,s)$ only if
$(ik,s+r)\in D$ and the color of $\mathcal M_{s+r}^{ik}$
lies in $A_{xy}$.
Thus, choosing both labels makes all $m$ triangles in the
corresponding class admissible.
\end{itemize}

\paragraph{Step 5. \enspace Constructing a list for each uncolored perfect matching.}
As we saw in Step~4, adding $y$ to a list restricts where we may
put $x$. Since each neighbor of $x$ in $G_\tau$ may occur in
several lists, a label of high degree may have to meet too many
such requirements at once. We therefore discard labels of high
degree from $I$. By \cref{lem:retained-labels}, we can still
retain slightly more than $m$ labels of each type.

We write $s$ for $(ij,s)$ when the type is clear. For each free
position $s$, we construct a list $X_s$ of labels of its type.
We process the remaining labels in stages, with the ends of
each edge of $G_\tau$ in different stages. We arrange that no
list contains two neighbors of any label $x$, so the requirements
on $x$ come from distinct positions. By \cref{lem:simultaneous-requirements},
many free positions of the type of $x$ satisfy all these requirements.

We call an edge \emph{free} if it belongs to a perfect matching
at a free position. All other edges are \emph{fixed}.
We exclude from $X_s$ any label whose color at $s$ would make
a triangle with two fixed sides inadmissible.
In \cref{lem:excluded-labels} we show that this excludes only $o(m)$
labels at each free position.

To allow for deletions in the last step, we want each list to be longer
than the number of lists containing any one label. We give greater
sampling weight to labels whose requirements are met at fewer
positions. In \cref{lem:directlists} we bound the probability that
prescribed labels occur in prescribed lists, with a stronger bound
when the labels form an independent set in $G_\tau$.

\paragraph{Step 6. \enspace Bounding the number of conflicts.}
Choosing $x\in X_s$ gives the matching at $s$ the color $c_x$.
If a triangle has exactly two free edges, certain pairs of
choices may make it inadmissible. Similarly, if all three
edges are free, certain triples of choices may make it
inadmissible. We call such pairs and triples of choices
\emph{conflicts}.

In Step~7 we use the matching lemma (\cref{lem:directmatch}) to
choose a distinct label from each list while avoiding all conflicts.
To apply this lemma, we need to bound how many conflicts contain
a given choice and how many forbidden triples contain a given
pair of choices.

We use the probability estimates from Step~5 to count conflicts
at each free position. In \cref{lem:triple-count,lem:marked-pairs}
we bound the number of forbidden triples and show that only a few
pairs of choices lie in too many such triples. We forbid these
pairs. In \cref{lem:large-pair-degrees,lem:remaining-pairs} we
show how to limit the number of pairs forbidden by a fixed edge
while retaining most of each list.
\paragraph{Step 7. \enspace Choosing distinct labels to complete the coloring.}
To apply \cref{lem:directmatch}, we translate the problem of
choosing distinct labels into a matching problem.
After deleting a small fraction of each list, we construct a
bipartite graph $G$ with the free positions on one side and
the labels on the other, joining $s$ to $x$ if $x\in X_s$.
In \cref{sec:global} we use the bounds from Steps~5 and~6 to verify
the hypotheses of \cref{lem:directmatch}. This lemma gives a matching
that covers every free position and avoids all conflicts.
If $s$ is matched to $x$, we color the perfect matching at $s$
with $c_x$. Finally, we restrict the coloring of $K_{Rm}$ to $[t]$.

We begin with the matching lemma used in Step~7, since its
hypotheses guide both the construction of the lists in Step~5
and the counting of conflicts in Step~6.
We then carry out the construction described above and
complete the proof of~\cref{lem:global} in \cref{sec:global}.

\subsection{A matching lemma for completing the coloring}\label{sec:choice}

Recall the bipartite graph $G$ in Step~7, with the free
positions on one side and the labels on the other.
Each edge $sx$ of $G$ represents the choice of the label
$x$ at position $s$. Our aim is to find a matching covering
all free positions and avoiding all conflicts.

We record the forbidden pairs in a graph $G_2$ and the forbidden
triples in a $3$-graph $H_3$, both on $E(G)$. For example, suppose
that $s,u,v$ form a shift triangle in this order. If $x\in X_s$,
$y\in X_u$ and $z\in X_v$ satisfy $(c_x,c_y,c_z)\notin\mathcal A$,
then we must avoid choosing the three edges $sx,uy,vz$ together.

For a $3$-graph $H$ we write $\Delta_2(H)$ for its maximum pair
degree, the largest number of edges containing a given pair of vertices.
In our application, $L$ denotes the scale of the list sizes.
The following consequence of a theorem of Delcourt and
Postle~\cite[Theorem~1.16]{DP} allows an edge of $G$ to lie in
$O(L^2)$ forbidden triples, but any two edges may lie together in at
most $L^{49/50}/2$ such triples. This explains why in \cref{sub:pair}
we forbid a pair of edges whenever it has too many extensions.

\begin{lemma}[Matching lemma]\label{lem:directmatch}
For all $0<\sigma<1/10$ and $C>0$, the following holds for every
sufficiently large $L$. Let $G$ be a bipartite graph with parts $S$ and
$X$ such that
\[
   \min_{s\in S}d_G(s)\ge(1-4\sigma)L,\qquad
   \max_{x\in X}d_G(x)\le(1-6\sigma)L.
\]
Let $G_2$ be a graph and $H_3$ a $3$-graph, both with vertex
set $E(G)$, such that
\[
 \max\{\Delta(G_2),\Delta_2(H_3)\}\le L^{49/50}/2,
 \qquad \Delta(H_3)\le C L^2.
\]
Then $G$ has a matching covering $S$ that contains no edge of
$G_2$ or $H_3$.
\end{lemma}

\begin{proof}
We may discard every edge of $G_2$ or $H_3$ that is not a
matching in $G$, and every edge of $H_3$ that contains an edge of
$G_2$. This does not affect the conclusion, and we keep the notation
$G_2,H_3$ for the remaining families. Together they form a
configuration hypergraph on $E(G)$. We apply the cited theorem with
$r=2$, $g=3$, $\beta=1/50$ and degree parameter
$N=\lfloor(1-5\sigma)L\rfloor$.

Let $\alpha>0$ be the constant given by that theorem. The degrees
in $S$ are at least $(1+N^{-\alpha})N$ and those in $X$ are at most $N$.
Indeed, the two degree bounds differ from $N$ by at least $\sigma L-1$,
while $N^{1-\alpha}=o(L)$. The codegrees of $G$ are at most one.

For two distinct edges of $G$, their common $2$-degree in the
configuration hypergraph is the number of their common neighbors in
$G_2$. For a vertex $v$ and an edge $e$ of $G$ not containing $v$,
the $2$-codegree of $G$ with the configuration hypergraph is the number
of neighbors of $e$ in $G_2$ that contain $v$. Both quantities
are at most $\Delta(G_2)$. Since $N\ge L/2$ for large $L$, it follows
that both of them, as well as $\Delta_2(H_3)$, are at most
$N^{49/50}$. Finally, for sufficiently large $L$ we have
$\Delta(G_2)\le\alpha N\log N$ and
$\Delta(H_3)\le\alpha N^2\log N$. Thus all the hypotheses of
the theorem hold, and it gives the required matching.
\end{proof}

To apply \cref{lem:directmatch}, we need two kinds of bounds.
The degree conditions on $G$ require sufficiently large lists
and an upper bound on the number of lists containing any
given label. The degree conditions on $G_2$ and $H_3$ require
bounds on the number of conflicts containing a given choice
or a given pair of choices.

We address the first requirement in \cref{sub:draw} and
the second in \cref{sub:count,sub:pair}. We first prepare
the labels and the partial coloring needed for the list
construction.

\subsection{Coloring the internal pairs and choosing the labels}\label{sub:labels}

We now turn to the construction. For the remainder of this section, let
\[
 b=(\log t)^{1/50},\qquad L=\lfloor b^{35}\rfloor,\qquad
 \xi=e^{-b^{10}},\qquad R=\lceil \xi^{-2}\rceil,\qquad
 m=\lceil t/R\rceil,
\]
where all logarithms are natural. Then $t\le Rm<t+R$,
$\log m\sim b^{50}$ and $R=m^{o(1)}$.
All estimates as $t\to\infty$ are uniform in the palette.

We color the internal pairs as in Step~1 and find the independent
set $I$ of Step~3. For the list construction we need slightly more
than $m$ labels of each type even after discarding labels that have
too many neighbors in $G_\tau$ or occur in too many inadmissible
triples.

Since the clusters are consecutive, the internal pair of a triangle
meeting exactly two clusters contributes the first or the third color
in~\eqref{eq:embedding-coloring}. To treat both cases together, we
require every permutation of the colors of a triangle containing an
internal pair to be admissible. Let
\[
 \mathcal N=\{(c_1,c_2,c_3)\in\mathcal C^3:
 (c_{\pi(1)},c_{\pi(2)},c_{\pi(3)})\notin\mathcal A
 \text{ for some permutation }\pi\in S_3\}.
\]
Writing $\mathbf 1_{\mathcal N}$ for the indicator of $\mathcal N$, let
\[
 g(c,c')=\sum_{c''\in\mathcal C}w_{c''}\mathbf 1_{\mathcal N}(c,c',c'').
\]
Thus $g(c,c')=g(c',c)$ and, by the definition of $g(c)$ in
\cref{sub:global-statement},
\[
 g_{ij}(c,c')\le g(c,c')\quad(1\le i<j\le3),
 \qquad
 \sum_{c'\in\mathcal C}w_{c'}g(c,c')=g(c)\le\frac{\kappa}{t-2}.
\]

Consider two distinct positions $(ij,s)$ and $(ij,s')$ of the same
type. If an edge of $\mathcal M_s^{ij}$ meets an edge of
$\mathcal M_{s'}^{ij}$, the subscripts of their other endpoints
differ by $\pm(s-s')$. We therefore group the internal pairs by
their differences up to sign.
Since we use the same coloring in every cluster, as in Step~1, it
suffices to consider $V_1$.

For each nonzero $d\in\mathbb Z/m\mathbb Z$, taken up to sign, the
pairs $\{v_u^1,v_{u+d}^1\}$ with $u\in\mathbb Z/m\mathbb Z$ form a
matching if $2d=0$ and a union of disjoint cycles otherwise. In either
case we can partition these pairs into at most three matchings.
Let $\mathcal J$ index the resulting internal matchings, so $|\mathcal J|\le3m$.

\begin{lemma}\label{lem:internal-coloring}
For all sufficiently large $t$, we can assign a color $c_i$ to each
internal matching $i\in \mathcal J$ such that the colors of every
triangle in $V_1$ form a triple outside $\mathcal N$.
\end{lemma}

\begin{proof}
We choose the colors $c_i$ independently according to $W$.
The three edges of an internal triangle lie in distinct matchings.
For each triple of matchings occurring in a triangle, the probability
that their colors form a triple in $\mathcal N$ is
\[
 W^3(\mathcal N)=\sum_{c\in\mathcal C}w_c g(c)\le\frac{\kappa}{t-2}.
\]
We join two such bad events if they share a matching. This
gives a dependency graph of maximum degree at most $54m$. Indeed, for a
given matching there are at most $3m$ choices of a second one, then at
most two possible third differences up to sign, and at most three
matchings for each difference. Since
$e(54m+1)\kappa/(t-2)=O(\kappa/R)<1$ for large $t$, we may apply
\cref{lem:lopsided-lll} with $x_i=1/(54m+1)$ for every event.
Thus with positive probability no bad event occurs.
\end{proof}

We fix a coloring given by \cref{lem:internal-coloring} and transfer
both the partition and the coloring to each $V_j$ via $v_u^1\mapsto v_u^j$.
Thus, if $\{v_r^1,v_s^1\}$ belongs to matching $i\in \mathcal J$, then
$\chi(v_r^j v_s^j)=c_i$ for every $j\in[R]$.

For two distinct shifts $s,s'$ of the same type, the difference
$s-s'$ determines at most three possible indices in $\mathcal J$ for the
internal pair, whichever cluster contains it. Conversely, each
$i\in \mathcal J$ allows at most two values of $s-s'$.

To bound the restrictions that the internal colors impose on the edges
between clusters, let $a=\xi^{1/4}$ and put
\[
 \psi(c)=\sum_{i\in \mathcal J}g(c,c_i),\qquad
 T=\{c\in\mathcal C:\psi(c)\le a\}.
\]
Since $\sum_{c\in\mathcal C}w_c\psi(c)=\sum_{i\in \mathcal J}g(c_i)
\le 3m\kappa/(t-2)\le6\kappa/R$, Markov's inequality gives
$W(T^c)=O(1/(aR))$.

Recall from Step~3 that $\mathcal L_{ij}$ is the set of all labels
of type $ij$. These sets are pairwise disjoint, and all the colors
$c_x$ are chosen independently according to $W$. Two adjacent types
determine a unique triangle of $K_R$ and hence their coordinates
in~\eqref{eq:embed-shifts}. For labels $x$ and $y$ of these types
in coordinates $p<q$, respectively, we have
\[
 xy\in E(G_U)
 \quad\Longleftrightarrow\quad (c_x,c_y)\in U_{pq}
 \quad\Longleftrightarrow\quad 1-g_{pq}(c_x,c_y)<\eta.
\]
There are no other edges. Thus, for any two labels of adjacent types
in an independent set in $G_U$, the colors that complete the pair
in the prescribed order have total weight at least $\eta$.
We use both bounds in~\eqref{eq:embed-pair-hyp} to find such a set
with enough labels of \emph{each} type to allow for later deletions.

\begin{lemma}[An independent set of labels]\label{lem:independent-labels}
Let $N=\lceil m/\delta\rceil$ and suppose that
$|\mathcal L_{ij}|=N+16m$ for every $i<j$. Under the weighted degree
bound $g(c)\le\kappa/(t-2)$ for every $c\in\mathcal C$
and~\eqref{eq:embed-pair-hyp}, with probability $1-o(1)$ the graph
$G_U$ has an independent set $I$ such that
\[
 |I\cap\mathcal L_{ij}|\ge(1+\delta)m
 \qquad\text{for every }1\le i<j\le R.
\]
\end{lemma}

\begin{proof}
In a random ordering of the vertices of a graph, the vertices
preceding all their neighbors form an independent set. A vertex
of degree $d$ belongs to this set with probability $1/(d+1)$.
We apply this observation to an induced subgraph of $G_U$ whose
vertices we choose before exposing the colors. Since the expected
degree of a label depends on its type, we include the extra $16m$
labels only for certain types.

Suppose first that we use exactly $N$ labels of each type. The expected
degree of a label of type $ij$, where $i<j$, is
\[
 N\big((R-i-1)W^2(U_{12})+(j-2)W^2(U_{23})+(R-j+i-1)W^2(U_{13})\big).
\]
Indeed, $ij$ and any of the $R-i-1$ other types with first index $i$
occupy coordinates $1$ and $2$ in some order. Similarly, the $j-2$
other types with last index $j$ give coordinates $2$ and $3$.
The $i-1$ types ending at $i$ and the $R-j$ types starting at $j$
give coordinates $1$ and $3$. In each case the two colors, read in
coordinate order, have distribution $W^2$.
Writing $d=j-i$, we see that the first two coefficients sum to $R+d-3$
and the third equals $R-d-1$. We now distinguish two cases according to
the value of $d$.

Suppose that $R/8\le d\le7R/8$. The third coefficient is at most
$7R/8$ and the first two sum to at most $15R/8$. Thus at most one
coefficient exceeds $15R/16$, its excess is at most $R/16$, and it is one
of the first two. We bound the contribution of this excess by the second
inequality in~\eqref{eq:embed-pair-hyp} and the rest by the first.
Since $\eps=256\delta$, the expected degree is at most
\[
 \frac{NR}{t-2}\left(\frac{15}{16}(1+\delta)
                +\frac{1-\eps}{16}\right)
 \le \frac{NR}{t-2}(1-15\delta).
\]
For the other types, those with $d<R/8$ or $d>7R/8$, we have only the
bound $NR(1+\delta)/(t-2)$. To compensate for this, we include the extra
$16m$ labels precisely for these types. Each cluster belongs to at most
$R/4$ such types, so each type is adjacent to at most $R/2$ of them.
Thus the expected degree of any label increases by at most
\[
 8mR(1+\delta)/(t-2)\le 9\delta NR/(t-2).
\]
Let $N_{ij}$ be the number of labels used for type $ij$.
Since $Rm/(t-2)=1+o(1)$ and $N/m=1/\delta+o(1)$, the expected degree is
now at most $N/m-6+o(1)$ in the first case and $N/m+10+o(1)$ in the second.
In both cases this bound equals $N_{ij}/m-6+o(1)$.

We next bound the average degree of the labels of each type in
the induced subgraph on the labels we have kept.
Given the color of one label, another specified
label is its neighbor with probability at most $\kappa/((1-\eta)(t-2))$.
This follows from $g_{pq}(c,c')\le g(c,c')$ and Markov's inequality.
Disjoint pairs of labels are adjacent independently. For two distinct
pairs sharing a label, conditioning on that label shows that both are
adjacent with probability at most $m^{-2+o(1)}$. There are
$m^{2+o(1)}$ pairs of labels that may be adjacent, and $m^{3+o(1)}$
ways to choose two distinct such pairs sharing a label. Let $d(x)$
denote the degree of $x$ in this induced subgraph.
It follows that the variance of $\sum_x d(x)$ over the labels of
any one type, and the expectation of $\sum_x d(x)^2$ over all labels,
are at most $m^{1+o(1)}$.
Thus with high probability every type has average degree at most
$N_{ij}/m-5$, and $\sum_x d(x)^2\le m^{3/2}$.

Given such a graph, we assign independent uniform priorities in $[0,1]$
to the labels and keep each label that precedes all its neighbors.
The labels we keep form an independent set. By convexity, the expected
number of them of type $ij$ is at least
\[
 \sum_{x\text{ of type }ij}\frac1{1+d(x)}
 \ge \frac{N_{ij}}{N_{ij}/m-4}\ge(1+2\delta)m,
\]
where the last inequality holds because $N_{ij}/m\le2/\delta$ for large $m$.
For two labels of the same type, the events that they are kept are
independent unless the labels have a common neighbor. The variance is
therefore at most $N_{ij}+\sum_x d(x)^2=O(m^{3/2})$. Chebyshev's
inequality and a union bound over the $m^{o(1)}$ types give the desired
independent set.
\end{proof}

We keep the sample sizes in \cref{lem:independent-labels}.
Since the choice of $I$ depends on the colors, the colors of
its labels need no longer be independent. We therefore count
inadmissible triples in the original sample, where the colors
are independent. The resulting upper bounds hold for every
choice of $I$.

Some of these triples involve a matching colored in Step~4.
Independently of the original sample, we give each position a
\emph{preliminary color} with probability $\xi$, drawing its
color from $W$. We make these choices independently over all
positions and let $D_0$ be the set of positions that receive
a preliminary color. In \cref{sub:early} we erase some of
these colors to obtain the set $D$ of Step~4.

Fix a type $ij$ and let $x$ range over all $N+16m$ labels in
$\mathcal L_{ij}$. In a sum over $x,y,z$, we consider each triangle
of $K_R$ containing $ij$ and let $y$ and $z$ range over the label
sets of its other two types in both orders.
We use the same convention for $x,y,d$, where $d$ is a
preliminary color counted once for each position where it occurs. In a
sum involving an internal matching $i\in \mathcal J$, the labels $x$ and $y$ are
distinct and have the same type.

We shall use the following bounds to discard labels that occur in
too many inadmissible triples. For the next lemma let $\tau=c_0/b$,
where $c_0>0$ is any fixed constant.

\begin{lemma}\label{lem:original-sample}
There are constants $C=C(\eps,\kappa,\eta)$ and $C_0=C_0(\delta)$
such that the following bounds hold simultaneously with high probability.
For each type of $x$ we have
\begin{align}
 \sum_{x,y,z} \mathbf 1_{\mathcal N}(c_x,c_y,c_z)&\le C m^2,&
 \sum_{x,y,d} \mathbf 1_{\mathcal N}(c_x,c_y,d)&\le C\xi m^2,\label{eq:base}\\
 \sum_{\substack{x\ne y\\c_x,c_y\in T}}\sum_{i\in \mathcal J} \mathbf 1_{\mathcal N}(c_x,c_y,c_i)&\le C m^2/R. \label{eq:basein}
\end{align}
For each such type, there are at most $Cm/\tau$ pairs $(x,y)$ with
$g(c_x,c_y)>\tau$ and at most $C\xi m/a$ pairs $(x,d)$ with $g(c_x,d)>a$,
where $y$ and $d$ range over all adjacent types.

Let $h\in\{\tau,a\}$ and let $c,c'$ be any two colors from the original
sample, the preliminary coloring or the internal matchings.
If $g_{pq}(c,c')\le h$, then at most $C_0hm$ original labels of any one
type complete $c,c'$ in coordinates $p<q$ to an inadmissible triple.
If $g(c,c')\le h$, the same bound holds for completions to a triple
in $\mathcal N$.
\end{lemma}

\begin{proof}
By Chernoff's inequality, with high probability $D_0$ contains at most
$2\xi m$ positions of each type. We condition on any such $D_0$.
The original labels and the positions in $D_0$ still receive their
colors independently according to $W$.

For~\eqref{eq:base} there are at most
$2R$ choices of the other types, and $W^3(\mathcal N)\le\kappa/(t-2)$.
For~\eqref{eq:basein}, the expectation of the inner sum for two sampled
labels is at most $\sum_i g(c_i)=O(1/R)$. For the two counts of pairs,
we condition on $c_x$ and apply Markov's inequality, using
$\sum_{c\in\mathcal C}w_c g(c_x,c)=g(c_x)\le\kappa/(t-2)$.
Thus all the expectations have the claimed orders of magnitude.

The variances in~\eqref{eq:base} are at
most $m^{3+o(1)}$. Indeed, two triples sharing exactly one variable have
joint expectation $O(t^{-2})$, by conditioning on this variable. Triples
sharing more variables have joint expectation $O(1/t)$, and disjoint
triples are independent.
In~\eqref{eq:basein}, the inner sum, including the indicators of $c_x\in T$
and $c_y\in T$, is at most $3m$, and its conditional expectation given
either label is at most $a$. There are $O(m^3)$ pairs of terms sharing
exactly one label, and conditioning on that label bounds the joint
expectation of each by $a^2$. For the $O(m^2)$ pairs of terms with the same
two labels, the second moment is at most $3m$ times the expectation. The
variance is again at most $m^{3+o(1)}$. Finally, two of the pairs
$(x,y)$ or $(x,d)$ sharing one variable have joint probability at most
$m^{-2+o(1)}$, so the variances of the numbers of pairs are at most
$m^{1+o(1)}$.
Since $R$, $1/\xi$, $1/a$ and $1/\tau$ are all $m^{o(1)}$,
Chebyshev's inequality and a union bound over the types give
these estimates for a suitable $C$.

For the last two bounds, fix two indices, each of which may be an
original label, a position in $D_0$ or an internal matching. Expose
their colors $c,c'$. Under the corresponding hypothesis, each unexposed
label of a given type independently completes the pair to a triple
of the specified kind with probability at most $h$. At most two
labels have been exposed.
Since $N+16m=O_\delta(m)$, Chernoff's inequality gives the bound
$C_0hm$ with failure probability $\exp(-\Omega(hm))$ for a sufficiently
large $C_0$ depending only on $\delta$. A union bound over all such
choices, the type, the coordinates and $h$ completes the proof.
\end{proof}

We now form the graph $G_\tau$ of Step~4 on the independent
set $I$ from \cref{lem:independent-labels}. For two labels $x,y\in I$
of adjacent types in coordinates $p<q$, respectively, independence in $G_U$ gives
$W(A_{xy})=1-g_{pq}(c_x,c_y)\ge\eta$. Thus $xy\in E(G_\tau)$
if and only if $g_{pq}(c_x,c_y)>\tau$. The types determine the
coordinates of the colors, so $A_{xy}=A_{yx}$ regardless of which
label we place first.

If all three positions of a shift triangle are free, the rule in
Step~4 prevents any two labels chosen at these positions from being
adjacent in $G_\tau$. To count the possible conflicts on such triangles,
let $H$ be the $3$-graph on $I$ whose edges are the triples $\{x,y,z\}$
of types $ij,ik,jk$, respectively, with $i<j<k$, for which
\[
 (c_x,c_y,c_z)\notin\mathcal A
 \qquad\text{and}\qquad
 \{x,y,z\}\text{ is independent in }G_\tau.
\]
Whenever we discard labels, we keep the notation $G_\tau$ and $H$
for the subgraphs induced by the remaining labels.
We now fix $c_0$ sufficiently small in terms of $\delta$, as specified
in \cref{sub:pair}. With $C$ as in \cref{lem:original-sample}, choose
a constant $C_1\ge 8C/(\delta c_0)$ and put $\Delta=\lceil C_1 b\rceil$.
We can now bound the degrees in $G_\tau$ by $\Delta$ while keeping
enough labels of each type.

\begin{lemma}\label{lem:retained-labels}
With high probability we can retain an independent set in $G_U$ with
exactly $N_*=\lceil(1+\delta/2)m\rceil$ labels of each type such that
every retained label $x$ satisfies $c_x\in T$ and
\begin{equation}\label{eq:linkrow}
 \sum_{y,z}\mathbf 1_{\mathcal N}(c_x,c_y,c_z)\le Km,\qquad
 \sum_{y,d}\mathbf 1_{\mathcal N}(c_x,c_y,d)+2\sum_{\substack{y\ne x,\ c_y\in T\\i\in \mathcal J}}\mathbf 1_{\mathcal N}(c_x,c_y,c_i)\le \xi^{1/2} m .
\end{equation}
Here $K\ge1$ is a constant depending only on $\eps,\kappa,\eta$,
and the sums are over the original sample as in \cref{lem:original-sample}.
On the retained labels we have
\[
 \Delta(G_\tau)\le\Delta,\qquad W(A_{xy})\ge\eta\quad(xy\in E(G_\tau)),
 \qquad \Delta(H)\le Km,\qquad \Delta_2(H)\le C_0\tau m.
\]
For each retained label $x$ and each preliminary color $d$ of an
adjacent type or internal color $d=c_i$, at most $C_0am$ original labels $y$
of any one type satisfy $(c_x,c_y,d)\in\mathcal N$.
\end{lemma}

\begin{proof}
The conclusions of \cref{lem:independent-labels,lem:original-sample}
hold simultaneously with high probability.
Moreover, since $W(T^c)=O(1/(aR))=o(1)$, Chernoff's inequality shows
that with high probability only $o(m)$ original labels of each type
have colors outside $T$.

We start with the independent set $I$ from \cref{lem:independent-labels}
and discard each $x$ with $c_x\notin T$ or with $g(c_x,d)>a$ for some
preliminary color $d$ of an adjacent type. This costs $o(m)$ labels of
each type, since $C\xi m/a=o(m)$. By~\eqref{eq:base} and~\eqref{eq:basein},
the two bounds in~\eqref{eq:linkrow} fail for at most $Cm/K$ and
$O((\xi+R^{-1})\xi^{-1/2}m)$ labels of each type, respectively.
Thus for sufficiently large $K$ we can enforce both bounds by deleting
at most $\delta m/4$ further labels of each type.

We next discard all labels of degree greater than $\Delta$ in
the remaining graph $G_\tau$. Since
$g_{pq}(c_x,c_y)\le g(c_x,c_y)$, the number discarded from each type is
at most $Cm/(\tau\Delta)\le\delta m/8$ by our choice of $C_1$.
At least $(1+\delta-\delta/4-\delta/8)m-o(m)$ labels of each type
remain. For large $m$ this is more than $(1+\delta/2)m$, so we can
retain exactly $N_*$ labels of each type.
As the retained labels all belong to $I$, we still have
$W(A_{xy})\ge\eta$ for every edge $xy$ of $G_\tau$.

The first bound in~\eqref{eq:linkrow} gives $\Delta(H)\le Km$.
If $x,y$ occupy coordinates $p<q$ in an edge of $H$, their types
determine the third type. Since $xy\notin E(G_\tau)$, we have
$g_{pq}(c_x,c_y)\le\tau$.
Thus \cref{lem:original-sample} with $h=\tau$ gives
$\Delta_2(H)\le C_0\tau m$.
Finally, for each retained label $x$ we have $g(c_x,d)\le a$ by
construction for every preliminary color $d$ of an adjacent type, and
$g(c_x,c_i)\le\psi(c_x)\le a$ for every $i\in \mathcal J$. The last assertion
follows from \cref{lem:original-sample} with $h=a$.
\end{proof}

\subsection{A sparse partial coloring}\label{sub:early}

The partial coloring in Step~4 must serve two purposes.
At each free position, triangles with two fixed sides should
exclude few labels. We also need enough fixed colors to meet
the requirements imposed by neighbors in $G_\tau$. For example,
if $xy\in E(G_\tau)$ and $y$ is in the list at $(jk,r)$ as in
Step~4, we need many shifts $s$ for which $(ij,s)$ is free
and $(ik,s+r)$ has a fixed color in $A_{xy}$.

We first erase every preliminary color outside $T$. In the resulting
partial coloring, we consider all configurations of the following three
kinds and then erase simultaneously all preliminary colors contained in
them.
\begin{itemize}[itemsep=1pt]
\item Two positions of adjacent types whose colors $d,d'$ satisfy
$g(d,d')>a$.
\item A shift triangle whose colors form a triple in $\mathcal N$.
\item Two distinct positions of the same type and an internal matching
corresponding to the difference of their shifts, with the three
colors forming a triple in $\mathcal N$.
\end{itemize}
Let $D\subseteq D_0$ be the set of positions whose colors survive.
As in the proof of \cref{lem:original-sample}, with high probability
$D_0$ contains at most $2\xi m=o(m)$ positions of each type, so
the same holds for $D$. The edges of the matchings at positions
in $D$ are now fixed, as are the internal pairs. Every position
outside $D$ is free, including those whose colors were erased.

Every triangle with three fixed sides is admissible. Within a cluster
this follows from \cref{lem:internal-coloring}. A triangle meeting
two clusters uses two shifts of the same type and an internal matching,
while a triangle meeting three clusters belongs to a class represented
by a shift triangle. The last two erasure rules exclude inadmissible
triples in both cases.

A triangle with just one free side restricts the list at the
corresponding position $s$. Let $B_s$ consist of all original
labels $x$ of the type of $s$ for which some such triangle has
fixed sides of colors $d,d'$ with $(c_x,d,d')\in\mathcal N$.
In Step~5 we exclude all labels in $B_s$ from $X_s$.

\begin{lemma}\label{lem:excluded-labels}
With high probability, every free position $s$ satisfies
\begin{equation}\label{eq:unary}
                         |B_s|\le a^{1/4}m=o(m).
\end{equation}
\end{lemma}

\begin{proof}
Fix a position $s$. We use the preliminary coloring to bound the
total $W$-weight of colors excluded at $s$ if it is free. This
lets us work without conditioning on $s$ being free.

For triangles meeting three clusters, the other two positions
form one of $(R-2)m$ disjoint pairs by Step~3. We sum $\min\{a,g(d,d')\}$
over those pairs with both positions in $D_0$, where $d,d'$ are their
colors. The contributions of different pairs are independent.
No two colors of adjacent types in $D$ satisfy $g(d,d')>a$, so this
sum bounds the weight excluded by pairs in $D$. Its expectation is
$O(Rm\xi^2\kappa/(t-2))=O(\xi^2)$.

For triangles meeting two clusters, the two fixed sides are
an internal pair and an edge of a matching of the same type as $s$.
For each other position of this type with a preliminary color
$d\in T$, we sum $g(d,c_i)$ over the internal matchings $i$ corresponding
to the difference of the shifts. Each such sum is at most $\psi(d)\le a$.
These sums are independent across positions. For fixed $s$, each
internal matching allows at most two other shifts, so the total
expectation is at most $2\xi\sum_i g(c_i)=O(\xi/R)$.

The two sums depend on disjoint sets of positions. Their total
has expectation $O(\xi^2+\xi/R)$ and variance at most $a$ times
its expectation, since each summand lies in $[0,a]$. By Bernstein's
inequality, this total exceeds $a^{1/2}$ with probability at most
$\exp(-\Omega(a^{-1/2}))$. Taking a union bound over all positions,
we see that with high probability the excluded colors have total
weight at most $a^{1/2}$ at every free position.

Fix a preliminary coloring with this property. Since the original
sample is independent of the preliminary coloring and the internal
coloring was fixed throughout, the colors of the original labels
are still independent with distribution $W$. Thus for each free
position $s$ the expected size of $B_s$ is at most
$(N+16m)a^{1/2}=o(a^{1/4}m)$. Chernoff's inequality and a union
bound over the free positions give~\eqref{eq:unary}.
\end{proof}

To place a label $x$ in a list, we may have to meet several
requirements imposed by its neighbors in $G_\tau$ at once.
We show that many free positions satisfy all of them.

Fix a type. A \emph{requirement} $(z,A)$ for this type consists
of a position $z$ of an adjacent type and a set $A$ of colors
with $W(A)\ge\eta$. We take $A$ to be the set of all admissible
completions obtained by fixing the colors of two original labels
in two coordinates. A position $s$ of the given type \emph{satisfies}
$(z,A)$ if the position that completes $s$ and $z$ to a shift
triangle lies in $D$ and has a color in $A$. In the example in
Step~4, the requirement for type $ij$ is $((jk,r),A_{xy})$.

\begin{lemma}[Simultaneous requirements]\label{lem:simultaneous-requirements}
With high probability, the following holds for every type.
Let $(z_1,A_1),\ldots,(z_k,A_k)$ be any $k$ requirements for this
type, where $0\le k\le 2\Delta L$ and the positions $z_\nu$ are
distinct. The number of free positions of this type satisfying
all $k$ requirements is
\begin{equation}\label{eq:uniform}
 (1\pm a^{1/4}) m\prod_{\nu=1}^k \bigl(\xi W(A_\nu)\bigr).
\end{equation}
The positions $z_\nu$ may have different types and need not be free.
\end{lemma}

\begin{proof}
We condition on the original sample. This fixes the family of
possible sets $A$, of size $m^{O(1)}$, and leaves the distribution
of the preliminary coloring unchanged. Fix a type and a family of
$k$ requirements as in the statement.

We first estimate the probability that a given position $s$ of
this type is free and satisfies all $k$ requirements.
For each $\nu$, consider the position that completes $s$ and $z_\nu$
to a shift triangle. These $k$ positions differ from $s$ and are
distinct, since each of them together with $s$ uniquely determines
$z_\nu$ by Step~2. Before any erasures, the probability that they have
the required colors is
$\pi=\prod_{\nu=1}^k\bigl(\xi W(A_\nu)\bigr)$.
We condition on the event that each of these $k$ positions receives
a preliminary color in the corresponding $A_\nu$. The colors
themselves remain random and independent, and each has distribution
bounded by $W/\eta$.

It remains to show that these colors are unlikely to be erased.
Each of them lies outside $T$ with probability at most $W(T^c)/\eta$.
For any one of these $k$ positions, given its color in $T$, the
expected numbers of configurations of the three kinds above that
contain this position and otherwise use only positions whose colors
are not prescribed are, in this order,
\[
 O(\xi/a),\qquad O(\xi^2),\qquad O(\xi a).
\]
The first bound follows from Markov's inequality and the bound on the
weighted degrees, the second uses that the pairs completing a position are
disjoint, and the third uses $\psi(c)\le a$ for $c\in T$.

Now consider configurations containing at least two of the $k$
positions. If $s$ has type $ij$, the types of these $k$ positions
are edges of $K_R$ with exactly one endpoint in $\{i,j\}$. They
form a bipartite graph, so no three of the $k$ positions form a
shift triangle.

For any two of the $k$ positions, the joint distribution of their
colors is bounded by $W^2/\eta^2$. If their types are adjacent,
Markov's inequality gives a bound of $O(1/(at))$ for the probability
of a configuration of the first kind. By Step~2 there is a unique
shift triangle containing the two positions. The remaining position
lies outside the $k$ positions, so conditioning on its preliminary
color $d$ leaves the joint distribution unchanged. The probability
of a triple in $\mathcal N$ is therefore at most $g(d)/\eta^2=O(1/t)$.
If the two positions have the same type, this last bound applies to
each of the at most three possible internal matchings. If their types
are disjoint, no configuration contains both positions.

Finally, $s$ itself receives a preliminary color with probability $\xi$.
Thus, given that all $k$ requirements hold before the erasures,
the probability that $s$ is not free or fails to satisfy some requirement
after the erasures is at most
\[
 \xi+O\left(k\left(\frac1{aR}+\frac{\xi}{a}+\xi^2+\xi a\right)
            +\frac{k^2}{at}\right)=o(a^{1/4}),
\]
uniformly for $k\le2\Delta L$. Thus the probability that $s$ is
free and satisfies all $k$ requirements lies between
$(1-o(a^{1/4}))\pi$ and $\pi$. Summing over $s$, we see that the
expected number of such positions is $(1-o(a^{1/4}))m\pi$.

We next prove concentration. The erasures at different positions are
dependent, so we first bound the effect of changing one preliminary color.
We call a preliminary coloring \emph{good} if each position with a color in
$T$ belongs to at most $\log^2 m$ of the configurations above. The
preliminary coloring is good with probability $1-m^{-\Omega(\log m)}$. To
see this, we condition on the color of one position and use the
preceding three bounds on the expected numbers of configurations without
prescribed colors. For each kind of configuration the contributions are
independent once we group the at most three internal matchings
corresponding to one position, so a Chernoff bound suffices.

If two good colorings differ in $j$ positions, then the partial
colorings obtained after the erasures differ in at most $O(j\log^2 m)$
positions. Indeed, every configuration that occurs in only one of the two
colorings contains a position where they differ, and we count it in the
coloring in which it occurs.

Consider a position where the two partial colorings differ. By Step~2,
for each $\nu$ there is at most one candidate $s$ for which this
position completes $s$ and $z_\nu$ to a shift triangle. The position
itself may also be free in only one of the two colorings. Thus each
difference affects at most $k+1$ candidates. On good colorings, the
number $f$ of free positions satisfying the requirements is therefore
Lipschitz with constant
$M=O((k+1)\log^2 m)$ in the Hamming distance. We extend $f$ to all
preliminary colorings $x$ by taking the minimum of
$f(y)+M\,\mathrm{dist}(x,y)$ over good colorings $y$ and truncating at $m$.
The extension agrees with $f$ on good colorings, and its expectation
differs from that of $f$ by $o(1)$.

Since $\Delta=O(b)$, $L\le b^{35}$ and $\xi=e^{-b^{10}}$, we have
\[
 2\Delta L\log(1/(\xi\eta))=O(b^{46})=o(\log m).
\]
Thus $\pi\ge(\xi\eta)^{2\Delta L}=m^{-o(1)}$ for all $k\le 2\Delta L$.
By the bounded differences
inequality for $m^{1+o(1)}$ independent coordinates, each extended function
deviates from its expectation by more than $a^{1/4}m\pi/2$ with probability
at most $\exp(-m^{1-o(1)})$.
Over all types there are at most $m^{O(\Delta L)}$ families of
requirements. We take a union bound over the extended functions
and exclude the colorings that are not good only once.
This proves~\eqref{eq:uniform}.
\end{proof}

For the vertex covers in \cref{sub:count}, we need to bound the
number of ways to choose six pairs of labels that are all
forbidden by the same fixed side. We count these choices in the
original sample, where the colors of distinct labels are independent.

Let $s$ and $u$ be distinct positions. If their types are adjacent,
we take $d$ to be the preliminary color, if any, at the position
completing $s$ and $u$ to a shift triangle. If their types coincide,
we take $d$ to be the color of any of the at most three internal
matchings corresponding to the difference of their shifts.

\begin{lemma}\label{lem:fixed-third-color}
For each $s,u,d$ as above, count the ordered sextuples
$(x_1,y_1),\ldots,(x_6,y_6)$ of pairs of original labels for which
all twelve labels are distinct and $(c_{x_i},c_{y_i},d)\in\mathcal N$
for every $i$. Here the $x_i$ have the type of $s$ and the $y_i$
have the type of $u$. With high probability, the total count over
all choices of $s,u,d$ is at most $m^9$.
\end{lemma}

\begin{proof}
Fix the preliminary coloring, keeping the internal coloring fixed
as before. There are $m^{1+o(1)}$ positions and at most three
choices of $d$ for each pair of positions. For each choice of
$s,u,d$ there are $O(m^{12})$ ways to choose the labels. Since
the twelve labels are distinct, their colors are independent
even when $s$ and $u$ have the same type. For each $i$ the
probability that $(c_{x_i},c_{y_i},d)\in\mathcal N$ is
$g(d)\le\kappa/(t-2)$. Hence the expected total is at most
\[
          m^{2+o(1)}O(m^{12})\big(\kappa/(t-2)\big)^6
                        \le m^{8+o(1)},
\]
and the result follows from Markov's inequality.
\end{proof}

The choice of retained labels may depend on both the original
sample and the preliminary coloring. We therefore intersect the
high-probability events in
\cref{lem:retained-labels,lem:excluded-labels,lem:simultaneous-requirements,lem:fixed-third-color}
before choosing these labels. We fix an outcome in this intersection
with at most $2\xi m$ positions of each type in $D_0$, and fix
the retained labels and the resulting partial coloring.

\subsection{Constructing a list for each free position}\label{sub:draw}

For each free position $s$ of type $ij$, we construct a list $X_s$
from the retained labels in $\mathcal L_{ij}$. For each such label $x$,
we call $(s,x)$ an \emph{entry} and say it is \emph{present} if $x\in X_s$.

To apply \cref{lem:directmatch}, we need a lower bound on the list
sizes and an upper bound on the number of lists containing any one
label. Set $\sigma=\delta/20$. Then each type has
$N_*=\lceil(1+10\sigma)m\rceil$ retained labels.
We also need to count the conflicts among the entries present.
For this we bound the probability that several given entries are
present simultaneously.

\begin{lemma}[List construction]\label{lem:directlists}
For all sufficiently large $t$, there is a random family of lists
$(X_s)$, one for each free position $s$, with the following properties.
Each $X_s$ consists of retained labels of the type of $s$ and satisfies
\[
 X_s\cap B_s=\varnothing,\qquad (1-\sigma)L\le |X_s|\le L.
\]
Each label belongs to at most $(1-6\sigma)L$ lists.
If $xy\in E(G_\tau)$, $x\in X_s$ and $y\in X_v$, then the position
that completes $s$ and $v$ to a shift triangle belongs to $D$ and
has a color in $A_{xy}$.

For any $k\le L^3$ distinct entries, the probability that all of
them are present is at most
\begin{equation}\label{eq:spreadnew}
 \begin{cases}
 (2L/m)^k &\text{if their labels form an independent set in }G_\tau,\\
 m^{(-1+o(1))k}&\text{in general}.
 \end{cases}
\end{equation}
The same label may occur in several of these entries, and the $o(1)$
term tends to zero as $t\to\infty$, uniformly in the choice of the entries.
\end{lemma}

To prove \cref{lem:directlists}, we process the labels in stages.
Suppose that $xy\in E(G_\tau)$ and that we have already decided
which lists contain $y$.
Each position $v$ with $y\in X_v$ imposes the requirement
$(v,A_{xy})$ on the positions at which we may use $x$.
We arrange that the requirements come from distinct positions.
By~\eqref{eq:uniform}, among the positions satisfying all the
other requirements, a proportion of about $\xi W(A_{xy})$
also satisfy $(v,A_{xy})$. We compensate by multiplying the
sampling weight of $x$ by $1/(\xi W(A_{xy}))$ for each such $v$.
When we prove~\eqref{eq:spreadnew} for an independent set of
labels in $G_\tau$, we shall see how these factors cancel.

We want adjacent labels to lie in different stages and each
label to have at most one neighbor in any stage. We therefore
color the square $G_\tau^2$ of $G_\tau$, in which two distinct
labels are adjacent if their distance in $G_\tau$ is at most two.

\begin{lemma}\label{lem:stages}
There is a proper coloring of $G_\tau^2$ with $J=\Delta^2+2$
colors, called \emph{stages}, such that every stage contains
$\Omega(m/J)$ labels of each type.
\end{lemma}

\begin{proof}
Assign each label independently and uniformly to one of the $J$
stages. Keep a label in its assigned stage if none of its neighbors
in $G_\tau^2$ is assigned to that stage. The probability that a given
label is kept in a specified stage is at least
$(1-1/J)^{\Delta^2}/J=\Omega(1/J)$. Changing the stage of one label
affects at most $1+\Delta^2$ labels. By the bounded differences inequality,
a deviation of order $m/J$ for a given type and stage has probability at
most $\exp(-m^{1-o(1)})$, so the lower bounds hold simultaneously with
positive probability. Since $G_\tau^2$ has maximum degree at most
$\Delta^2<J$, we can extend the coloring greedily to the other labels.
\end{proof}

Fix a coloring given by \cref{lem:stages}. Distinct labels in
the same stage have disjoint neighborhoods in $G_\tau$.
For each type separately, let $N_j$ be the number
of its labels in stage $j$. At each free position of that type, we
perform $\ell_j$ trials in stage $j$, where
\[
           \ell_j=L N_j/N_*+O(1),\qquad \sum_j \ell_j=L .
\]
Such integers exist, since we can round down and distribute the remaining
trials among distinct stages. In particular, $\ell_j=\Omega(L/J)$ and
$\ell_j/N_j=L/N_*+O(J/m)$. We will first estimate probabilities for
specified trials and then sum over the choices of trials.

We process the stages in order, calling a label \emph{processed}
once its stage has ended.
For each processed label $y$ we record a set $P_y$ of at most
$k_0=\lfloor(1-6\sigma)L\rfloor$ free positions of its type.
It contains every position $v$ with $y\in X_v$ and may contain
additional positions.
We maintain that $P_y\cap P_z=\varnothing$ whenever $y,z$ are distinct
processed labels at distance at most two in $G_\tau$.

Let $x$ be an unprocessed label. A free position $s$ of its type is
\emph{eligible} for $x$ if $s\notin P_y$ for every processed label $y$ at
distance at most two from $x$, and if $s$ satisfies the requirement
$(v,A_{xy})$ for every processed neighbor $y$ of $x$ and every $v\in P_y$.
Thus the position that completes $s$ and $v$ to a shift triangle
must lie in $D$ and have a color in $A_{xy}$. We write
\[
 a_x=\prod_{y\text{ processed},\,xy\in E(G_\tau)}
               \bigl(\xi W(A_{xy})\bigr)^{|P_y|},
 \qquad Q_x(s)=\frac{\mathbf 1_{\{s\text{ eligible for }x\}}}{a_x}.
\]
Any two neighbors of $x$ have distance at most two in $G_\tau$,
so their sets of recorded positions are disjoint. Thus the
requirements come from at most $\Delta k_0\le\Delta L$ distinct
positions, and $W(A_{xy})\ge\eta$ for each neighbor $y$ by Step~3.
By~\eqref{eq:uniform}, $(1\pm a^{1/4})ma_x$ free positions satisfy
all the requirements. Excluding the sets $P_y$ for processed
labels $y$ at distance at most two from $x$ removes only
$O(JL)$ further positions. Since $a_x\ge(\xi\eta)^{\Delta L}=m^{-o(1)}$,
we have $JL=o(a^{1/4}ma_x)$. Hence
\begin{equation}\label{eq:rowsum}
 \sum_s Q_x(s)=(1\pm 2a^{1/4})m,\qquad
 \max_s Q_x(s)\le(\xi\eta)^{-\Delta L}=m^{o(1)} .
\end{equation}

A label $x\in B_s$ cannot enter $X_s$. However, if we excluded it from the
sampling altogether, we would change the distribution of the positions that
impose requirements on a later neighbor of $x$. We could not control this
change, since \eqref{eq:unary} bounds the number of excluded labels at each
position $s$, but gives no bound on the number of positions at which a
fixed label $x$ is excluded. We therefore also sample the excluded labels,
in separate draws that do not contribute to the lists.

At stage $j$, let $Z_s=\sum_{x\notin B_s}Q_x(s)$, where the sum is over the
labels of the type of $s$ in this stage. Conditional on the previous stages,
we perform $\ell_j$ independent trials at each free position,
independently over all free positions. Each trial consists of
two independent draws.
\begin{itemize}[itemsep=1pt]
\item The \emph{real draw} gives a label $x\notin B_s$ with probability
$Q_x(s)/Z_s$.
\item The \emph{auxiliary draw} gives a label $x\in B_s$ with probability
$Q_x(s)/Z_s$ and gives no label with the remaining probability.
\end{itemize}
We will verify that the probabilities in the auxiliary draw sum to less
than one. Thus each eligible label is sampled with probability $Q_x(s)/Z_s$
in exactly one of the two draws, and both kinds of draws impose
requirements on later neighbors in the same way.

We give each draw an independent uniform priority in $[0,1]$, which is also
independent of the labels drawn.
For each label we retain its first $k_0$ copies in the order of
priority, or all copies if there are fewer. Let $P_x$ be the set of
positions of the retained copies of $x$. We add $x$ to $X_s$ if some
retained copy of $x$ comes from a real draw at $s$.
Thus the auxiliary draws affect the eligibility of later neighbors
through $P_x$, but they do not put a label of $B_s$ into $X_s$.

Two labels at distance at most two in $G_\tau$ are processed in
different stages. By eligibility, the later one is drawn only
outside the set of positions recorded for the earlier one.
Thus their sets of recorded positions remain disjoint.

Now suppose that $xy\in E(G_\tau)$, $x\in X_s$ and $y\in X_v$.
By symmetry, we may assume that $y$ was processed first.
Since $v\in P_y$,
the eligibility of $s$ for $x$ implies that $s$ satisfies
$(v,A_{xy})$. Thus the position completing $s$ and $v$ lies
in $D$ and has a color in $A_{xy}$, as required in Step~4.

To control the sampling probabilities at each position, we need
the sum of the weights of the labels in each later stage to stay
close to its initial value. Write $Q_x^{(i)}$ for $Q_x$ just after
stage $i$, with $Q_x^{(0)}(s)=1$ for every free position $s$ of
the type of $x$. Let $e_i=a^{1/8}(\log m)^{30i}$. Since $J=O(b^2)$,
we have $e_i=\exp(-\Omega(b^{10}))$ uniformly for $i\le J$.
After stage $i$, let $U$ be the set of labels of any one type in
any one later stage. For every such $U$ and every free position
$s$ of this type we require that
\begin{equation}\label{eq:maintain}
 \left|\sum_{x\in U'}Q_x(s)-|U'|\right|\le e_i |U|
       \qquad (U'=U\ \text{or}\ U\cap B_s).
\end{equation}
This holds before the first stage, since then $Q_x(s)=1$ for all these
$x$ and $s$. At the end of each stage we compute the sets $P_y$ and all new
values of $Q$, and we stop the procedure if~\eqref{eq:maintain} fails.

Since $|U|=\Omega(m/J)$ and $J a^{1/4}=o(e_0)$, the bound
$|B_s|\le a^{1/4}m$ from~\eqref{eq:unary} is $o(e_0|U|)$. Thus,
if~\eqref{eq:maintain} holds through stage $j-1$, then
$Z_s=(1\pm O(e_{j-1}))N_j$ and the probabilities in each auxiliary draw sum
to $O(e_{j-1})$. In particular, both draws are well defined.

We need to estimate how one stage changes the weights of later
labels. For a single label this will allow us to control the sums
in~\eqref{eq:maintain}. For several labels we will use the same
estimate in reverse order of the stages to prove~\eqref{eq:spreadnew}.

Fix a history through stage $j-1$ satisfying~\eqref{eq:maintain}.
Let $Y$ be a set of at most $\Delta L^3+1$ labels in stage $j$.
For each $y\in Y$, fix $0\le h_y\le\Delta L$ requirements
$(s_{y,r},A_{y,r})$, $1\le r\le h_y$, where $s_{y,1},\ldots,s_{y,h_y}$ are
distinct positions of later neighbors of $y$. If $s_{y,r}$ is a position
of the later neighbor $x$, then $A_{y,r}=A_{xy}$, so~\eqref{eq:uniform}
applies to these requirements. We assume that none of the
positions $s_{y,r}$ occurs in the requirements that already define
eligibility for $y$. Let
\[
 f_y(v)=
 \frac{\mathbf 1_{\{v\text{ satisfies }(s_{y,r},A_{y,r})\text{ for all }r\le h_y\}}}
      {\prod_{r=1}^{h_y} \bigl(\xi W(A_{y,r})\bigr)},
 \qquad
 T_y=\prod_{v\in P_y} f_y(v).
\]
Thus $T_y$ is the product of the factors contributed by the
positions recorded for $y$. The set $Y$ and the requirements
are fixed before the draws of stage $j$.

\begin{lemma}\label{lem:stage-weights}
Fix a history, a set $Y$ and requirements as above. Prescribe
a label outside $Y$ for each of at most $L^3$ distinct real draws
in stage $j$. Let $E$ be the event that these draws give the
prescribed labels and suppose that it has positive conditional
probability. With $\E_*$ denoting expectation given the history
and $E$, we have, uniformly in these choices,
\begin{equation}\label{eq:cancel}
        \E_*\prod_{y\in Y}T_y
          =1\pm O\big((\log m)^{15}e_{j-1}\big).
\end{equation}
\end{lemma}

\begin{proof}
Write $\Pr_*$ for the corresponding probability. The event $E$
specifies only labels, so the priorities are still independent
and uniform.

\smallskip\noindent
\emph{The mean at an eligible position.}
Let $V_y$ be the set of eligible positions for $y$ before the draws of
stage $j$, including the positions $v$ with $y\in B_v$.
By~\eqref{eq:uniform},
\[
 |V_y|=(1\pm 2a^{1/4})m a_y,\qquad
 \frac{1}{|V_y|}\sum_{v\in V_y} f_y(v)=1\pm O(a^{1/4}).
\]
To see this, we apply~\eqref{eq:uniform} with and without the $h_y$ new
requirements. Both applications involve at most $2\Delta L$ requirements,
and both counts are $m^{1-o(1)}$ before we exclude the $O(JL)$ positions
in the sets $P_z$ for processed labels $z$ at distance at most two from $y$.
Moreover, $\max f_y\le(\xi\eta)^{-\Delta L}=m^{o(1)}$. It remains to transfer
this estimate for the mean to the positions selected by the priority rule.

\smallskip\noindent
\emph{The distribution of the copies.}
Let $u$ range over the draws not specified by $E$, where we index the
real and auxiliary draws in each trial separately. Let $p_{u,y}$ be
the probability that the draw $u$ gives $y$, and let
$r_u=\sum_{y\in Y}p_{u,y}$. These draws remain independent under
our conditioning. By~\eqref{eq:rowsum} and the estimate for $Z_s$,
\[
   \max_u r_u\le m^{-1+o(1)},\qquad
   \sum_u r_u\le
   (1+O(e_{j-1}))\sum_{y\in Y}\frac{\ell_j m}{N_j}
                    =O(\Delta L^4).
\]
Here $\ell_j$ and $N_j$ refer to the type of the label $y$ in each summand.
Let $m_y$ be the number of all copies of $y$, before we discard any of
them, and write $M_Y=\sum_{y\in Y}m_y$ and $B=\lceil(\log m)^6\rceil$.
By Chernoff's inequality $\Pr_*(M_Y>B)\le e^{-B}$ for large $m$.
The event $M_Y>B$ contributes $o(e_{j-1})$ to~\eqref{eq:cancel}, since
\[
 \prod_{y\in Y}T_y\le(\xi\eta)^{-O(\Delta^2 L^5)}
      =\exp(O(b^{187})),\qquad B\sim b^{300}.
\]

We now fix possible values of the numbers $m_y$ with $M_Y\le B$ and number
the copies of each label in increasing order of priority. Assigning these
copies to the draws that produced them gives an injection $\phi$.
Conditional on the numbers $m_y$, the probability of $\phi$ is proportional
to
\[
       \prod_{y\in Y}\prod_{i=1}^{m_y}
                \frac{p_{\phi(y,i),y}}{1-r_{\phi(y,i)}} .
\]
Indeed, the draws outside the image of $\phi$ give no label in $Y$. After
taking out the factor $\prod_u(1-r_u)$ we are left with the displayed
ratios, and the random orders of the copies contribute the same factor
$\prod_y 1/m_y!$ for every such assignment.

We can describe this distribution as follows. For each numbered copy of
$y$ we choose an index $u$ independently with probability proportional to
$p_{u,y}/(1-r_u)$, and we condition on the event $\mathcal I$ that all
chosen indices are distinct. Let $\Pr_0$ and $\E_0$ refer to these
independent choices before conditioning on $\mathcal I$.
In each of the $\ell_j$ trials at $v\in V_y$, exactly one of the two
draws can give $y$. Unless this draw is specified by $E$, its ratio is
\[
              \frac{1\pm O(e_{j-1})}{a_yN_j}.
\]
At most $L^3$ draws are specified by $E$. Since $|V_y|=m^{1-o(1)}$,
a copy of $y$ is placed at any given position with probability at most
$m^{-1+o(1)}$. The expectation of $f_y$ at the position of the copy is
$1\pm O(e_{j-1})$. Indeed, the draws specified by $E$ change it by at most
$L^3\max f_y/(\ell_j |V_y|)=m^{-1+o(1)}$, and, since $f_y$ is nonnegative,
the relative errors in the ratios change this expectation by a
relative error of order $e_{j-1}$.

\smallskip\noindent
\emph{The effect of collisions.}
We reveal the indices one at a time, respecting the priority order
within each label. Let $\mathcal I_i$ be the event that the index
chosen at step $i$ has not been used earlier. Thus
$\mathcal I=\bigcap_{i=1}^{M_Y}\mathcal I_i$. If the copy chosen at step $i$
is one of the first $k_0$ copies of $y$ and is the first copy of $y$ at its
position $v$, let $\omega_i=f_y(v)$. In all other cases let
$\omega_i=1$. In this way each position in $P_y$ is counted only once,
even when distinct draws there give the same label.
We claim that, conditional on any preceding placements,
\[
       \E_0[\mathbf 1_{\mathcal I_i}\omega_i\mid\text{preceding placements}]
                           =1\pm O(e_{j-1}).
\]
Using a draw twice and visiting a position twice with the same
label are different events, but both require the current copy to be placed
at one of at most $B$ previous positions. They therefore change the
conditional expectation by at most
$B m^{-1+o(1)}(1+\max f_y)=m^{-1+o(1)}=o(e_{j-1})$, which proves the claim.
Since all factors are nonnegative, successive conditioning gives
\[
 \E_*\left[\prod_y T_y\ \middle|\ (m_y)_{y\in Y}\right]
 =\frac{\E_0\big[\prod_{i=1}^{M_Y} \mathbf 1_{\mathcal I_i}\omega_i\big]}{\Pr_0(\mathcal I)}
 =\frac{1\pm O(B e_{j-1})}{1-O(B^2 m^{-1+o(1)})},
\]
where the estimate for the denominator follows from a union bound over
pairs of copies. This holds even though the maximum of the product may be
large. Averaging over the values $(m_y)_{y\in Y}$ and adding the
contribution of the event $M_Y>B$ proves~\eqref{eq:cancel}.
\end{proof}

Over the $J$ stages we make $L$ real draws at each free position.
A draw may repeat a label, or its copy may be discarded by the priority rule.
We show that these losses are small at every position and
that the procedure runs through all $J$ stages.

\begin{lemma}\label{lem:successful-sampling}
Let $h=\lceil\sigma L/(2J)\rceil$. With high probability,
\eqref{eq:maintain} holds after every stage and, in each stage
$j$, each free position gains at least $\ell_j-2(h-1)$ distinct
labels. In particular, $(1-\sigma)L\le |X_s|\le L$ for every
free position $s$.
\end{lemma}

\begin{proof}
Fix a history through stage $j-1$ satisfying~\eqref{eq:maintain}.
We first bound the change in each sum in~\eqref{eq:maintain}.
By \cref{lem:stages}, a later label $x$ has at most one neighbor
$y$ in stage $j$. First ignore the new exclusions arising from
the sets $P_z$ for labels $z$ at distance at most two from $x$.
If $y$ exists, stage $j$ multiplies $Q_x^{(j-1)}(s)$ by the
factor $T_y$ for the single requirement $(s,A_{xy})$. If there
is no such neighbor, the factor is one.
When $Q_x^{(j-1)}(s)>0$, the position $s$ does not occur in the previous
requirements for $y$, since otherwise $s$ would already belong to $P_z$ for
a label $z$ at distance two from $x$. If $Q_x^{(j-1)}(s)=0$, then
$Q_x^{(j)}(s)=0$.

For each nonzero summand with such a neighbor $y$, we apply
\cref{lem:stage-weights} with $Y=\{y\}$ and no prescribed draws.
By~\eqref{eq:maintain} after stage $j-1$, the sum being updated is at most
$2m$. Since at most $2L$ copies are drawn at $s$, the new
exclusions affect at most $O(JL)$ labels at $s$. Even before these
exclusions, every summand is at most $(\xi\eta)^{-\Delta L}=m^{o(1)}$.
Consequently, the conditional expectation of each sum differs from its
previous value by at most $O(m(\log m)^{15} e_{j-1})+m^{o(1)}$.

Changing one draw and its priority changes the retained positions of at
most two labels. This can affect only labels at distance
at most two from one of these labels, so at most $O(J)$ summands change.
By the bounded differences inequality for the
$m^{1+o(1)}$ independent draws, each sum deviates from its conditional
expectation by at most $m^{3/4}$ except with probability
$\exp(-m^{1/2-o(1)})$. Since $|U|=\Omega(m/J)$ and
$e_j/e_{j-1}=(\log m)^{30}$, we have
\[
 e_{j-1}|U|+O(m(\log m)^{15}e_{j-1})+m^{o(1)}+m^{3/4}
                               \le e_j|U|.
\]
These bounds are uniform over all histories
satisfying~\eqref{eq:maintain}. By a union bound over the sums and stages,
\eqref{eq:maintain} holds after every stage with high probability.

To bound the losses, fix a free position $s$ and a stage $j$.
Again we condition only on the history through stage $j-1$
satisfying~\eqref{eq:maintain}.
The list may lose entries for two reasons. A real draw may repeat a label
already drawn at this position, and a label may have more than $k_0$ copies.

Each real draw repeats one of the preceding labels at this position with
probability at most $L m^{-1+o(1)}$. Thus the probability of at
least $h$ such repetitions is at most $2^L(m^{-1+o(1)})^h$.

Now we reveal all the real draws at this position and consider any $h$
distinct labels among them. These labels cannot occur in the auxiliary
draws at this position, since they do not belong to $B_s$ for the given
position $s$. The total number of their copies elsewhere is a sum of
independent indicators, one for each draw at another position. Its
conditional expectation is at most
\[
  (1+O(e_{j-1}))h \ell_j m/N_j\le (1-8\sigma)hL
\]
by~\eqref{eq:rowsum}, since $\ell_j m/N_j\le L/(1+10\sigma)+O(J)$,
$J=o(L)$ and $\sigma\le1/5120$. If each of the $h$ labels has more than
$k_0$ copies, then there are at least $h k_0-L\ge(1-7\sigma)hL$ copies
elsewhere for large $m$. By Chernoff's inequality and a union bound over
at most $2^L$ subsets, this happens for some $h$ labels with probability at
most $\exp(-\Omega(L^2/J))$.

Since $h=\Theta(b^{33})$ and $L^2/J=\Theta(b^{68})$, both failure
probabilities permit a union bound over all positions and stages.
If neither event occurs, then the list loses at most $2(h-1)$ entries in
this stage, namely at most $h-1$ because of repetitions and at most one for
each of at most $h-1$ distinct labels with more than $k_0$ copies.
As the sets of labels in different stages are disjoint, the
total loss at each position is at most $2J(h-1)\le\sigma L$.
This proves the bounds on $|X_s|$.
\end{proof}

\begin{proof}[Proof of \cref{lem:directlists}]
Let $\mathcal F_j$ be the history through stage $j$, and let
$S_j$ be the event that, for each $i\le j$, \eqref{eq:maintain}
holds after stage $i$ and every free position gains at least
$\ell_i-2(h-1)$ labels in that stage, with $h$ as in
\cref{lem:successful-sampling}. Let $S_0$ be the whole sample space.
If the procedure stops, we assign arbitrary values to the remaining
variables and declare that the subsequent events $S_j$ do not occur.
By \cref{lem:successful-sampling}, $\Pr(S_J)=1-o(1)$.

We take the distribution of the lists conditional on $S_J$.
The list sizes then satisfy the required bounds. Each label $x$
occurs in at most $|P_x|\le k_0$ lists, and $X_s\cap B_s=\varnothing$
since only real draws contribute to $X_s$. The eligibility rule
ensures the required condition for every edge of $G_\tau$.

It remains to prove~\eqref{eq:spreadnew}. We estimate the probability
that the specified entries are present and $S_J$ occurs, dividing
by $\Pr(S_J)$ only at the end.

We fix $1\le k\le L^3$ distinct entries.
For each entry $(s,x)$ we specify one trial at $s$ in the stage of $x$
whose real draw is to give a retained copy of $x$. Two different
entries cannot use the same real draw. For the general bound in
\eqref{eq:spreadnew}, note that, on each history
satisfying~\eqref{eq:maintain}, a real draw gives a specified label with
probability at most $m^{-1+o(1)}$. The draws of each stage are conditionally
independent. We omit the condition that the copies are retained,
multiply these uniform upper bounds over the stages and sum over the at most
$L^k$ choices of trials. Dividing by $\Pr(S_J)=1-o(1)$ gives
the second bound in~\eqref{eq:spreadnew}.

For the first bound we assume that the labels of the given entries form an
independent set in $G_\tau$. In this case none of the prescribed labels
imposes a requirement on another. This will allow us to use
\eqref{eq:cancel} while conditioning on the prescribed draws.
We may also assume that each label belongs to at
most $k_0$ of these entries, and that no two distinct labels at distance two
occur in them with the same position. Otherwise the probability in question
is zero. Let $\mathcal R_j$ be the set of given entries whose labels belong
to stage $j$, and let $\mathcal R_{>j}$ and $\mathcal R_{\ge j}$ be the
corresponding unions over later stages. Let $\mathcal E_j$ be the event that
the specified draws in stage $j$ give the prescribed labels and are
retained. We write $N_j(x)$ for the number $N_j$ corresponding to the type
of $x$.

The following estimate allows us to consider the stages in reverse
order. We claim that on $S_{j-1}$
\begin{align*}
 &\E\left[\mathbf 1_{\mathcal E_j\cap S_j}
      \prod_{(s,x)\in\mathcal R_{>j}} Q_x^{(j)}(s)
                       \ \middle|\ \mathcal F_{j-1}\right]\\
 &\quad\le
 (1+O((\log m)^{15}e_{j-1}))
 \prod_{(s,x)\in\mathcal R_j}\frac{1}{N_j(x)}
 \prod_{(s,x)\in\mathcal R_{\ge j}} Q_x^{(j-1)}(s).
\end{align*}
To see this, let $Y$ be the set of labels $y$ in stage $j$ that are adjacent
in $G_\tau$ to the label of some entry in $\mathcal R_{>j}$. We have
$|Y|\le\Delta L^3$. For each $y\in Y$ we take the requirements $(s,A_{xy})$
for all entries $(s,x)\in\mathcal R_{>j}$ with $xy\in E(G_\tau)$. There are at
most $\Delta k_0$ of them. Their positions are distinct, since the entries
are distinct and no two labels at distance two occur with the same position.
If the position of one of these requirements already occurs in an earlier
requirement for $y$, then the corresponding
$Q_x^{(j-1)}(s)$ and $Q_x^{(j)}(s)$ both vanish, and the claim is trivial.
Otherwise, collecting the factors for each $y$ gives
\[
 \prod_{(s,x)\in\mathcal R_{>j}} Q_x^{(j)}(s)
 \le \left(\prod_{(s,x)\in\mathcal R_{>j}} Q_x^{(j-1)}(s)\right)
                         \prod_{y\in Y}T_y ,
\]
since the new exclusions of positions can only reduce the left side.

For an upper bound we omit the event $S_j$ and the condition that the
specified copies are retained, and require only that the specified real
draws give the prescribed labels. The conditional probability of this event
is at most
\[
  \prod_{(s,x)\in\mathcal R_j}
       \frac{(1+O(e_{j-1}))Q_x^{(j-1)}(s)}{N_j(x)} .
\]
If this probability is positive, we condition on these draws.
Since the given labels form an independent set in $G_\tau$, no label in $Y$
occurs in an entry of $\mathcal R_j$. Thus \cref{lem:stage-weights}
applies under this conditioning, and the claim follows, since
$|\mathcal R_j|\le L^3\le(\log m)^{15}$.

We now apply the claim for $j=J,J-1,\ldots,1$, where for $j=J$ the product
over $\mathcal R_{>J}$ is empty. At each step the factor
$\mathbf 1_{S_{j-1}}\prod_{i<j}\mathbf 1_{\mathcal E_i}$ is determined by
$\mathcal F_{j-1}$, so we may take it out of the conditional expectation,
using $S_j\subseteq S_{j-1}$. At the end only the factors
$Q_x^{(0)}(s)=1$ remain. The total multiplicative
error is $1+o(1)$, since $J(\log m)^{15}e_J=o(1)$. Dividing by
$\Pr(S_J)$ and summing over the choices of trials, we obtain the upper bound
\[
  (1+o(1))\prod_{j=1}^J\prod_{(s,x)\in\mathcal R_j}
                 \frac{\ell_j(x)}{N_j(x)}\le (2L/m)^k ,
\]
where $\ell_j(x)$ refers to the same type as $N_j(x)$.
This proves~\eqref{eq:spreadnew}.
\end{proof}

\subsection{Bounding the number of forbidden triples}\label{sub:count}

Use the random lists from \cref{lem:directlists}. We count all
conflicts in these lists before making any deletions.
By \cref{sub:early}, every triangle with three fixed sides is
admissible. If just one side is free, say at $s$, then
$X_s\cap B_s=\varnothing$
by \cref{lem:directlists}, so any choice from $X_s$ makes the
triangle admissible.

We identify a present entry $(s,x)$ with the edge $sx$ of the
bipartite graph in \cref{sec:choice}. Since we seek a matching,
we consider only entries with distinct positions and distinct
labels. As in Step~3, distinct labels may have the same color.
We count each conflict once, regardless of how many triangles
give rise to it.

Suppose that exactly two sides are free, at positions $s$ and $u$.
For entries $(s,x)$ and $(u,y)$ there are two cases.
If the fixed side is internal, then $s$ and $u$ have the same
type. We forbid the pair if $(c_x,c_y,d)\in\mathcal N$ for some
internal color $d$ corresponding to the difference of their shifts.
If the fixed side belongs to a matching at a position in $D$,
then $s$ and $u$ have adjacent types. We forbid the pair precisely
when the fixed color lies outside $A_{xy}$. In either case,
if both entries are present and the pair is forbidden, then
$xy\notin E(G_\tau)$. This follows from the definition of
$G_\tau$ in the first case and from \cref{lem:directlists}
in the second.

If all three sides are free, their positions form a shift triangle
by Step~2. No two labels in different lists at these positions can
be adjacent in $G_\tau$, since the third position would then lie
in $D$ by \cref{lem:directlists}. Thus three present entries form
a forbidden triple precisely when their positions form a shift
triangle and their labels form an edge of $H$. A single edge of
$H$ may give rise to several forbidden triples of entries.

We need two bounds for the counting arguments here and in
\cref{sub:pair}. The first limits the possible partners of an
entry in a pair forbidden by a fixed side. It holds even before
we draw the lists.

\begin{lemma}\label{lem:fixed-partners}
For any entry $(s,x)$ there are at most
\begin{equation}\label{eq:sparsepartners}
                \xi^{1/2}m
\end{equation}
entries $(u,y)$ with $u\ne s$ and $y\ne x$ that form a forbidden
pair with $(s,x)$ because of a fixed side. For each fixed $u$
there are at most $3C_0am$ such labels $y$. Neither entry is
required to be present.
\end{lemma}

\begin{proof}
If the fixed side belongs to a matching at a position in $D$,
that position and $s$ determine $u$ by Step~2. Recall that
$D\subseteq D_0$. Each internal matching $i\in\mathcal J$
allows at most two shifts for $u$, one for each sign of the
difference. Thus the two sums in the second bound
of~\eqref{eq:linkrow}, with the factor $2$ for internal matchings,
give~\eqref{eq:sparsepartners}.

For a given $u$ of a type adjacent to that of $s$, there is at
most one possible fixed color. If $s$ and $u$ have the same type,
there are at most three possible internal colors, since we use
the same coloring in both clusters. Each color accounts for at
most $C_0am$ labels by \cref{lem:retained-labels}.
\end{proof}

Our second bound concerns bipartite graphs on two lists.
For distinct free positions $u,v$, the vertex classes consist
of the entries present at $u$ and at $v$, respectively. A label
in both lists therefore gives two distinct vertices. Put $M=108$.

\begin{lemma}\label{lem:small-covers}
With high probability, for every pair of distinct free positions
$u,v$, the graph of pairs forbidden by a fixed side between their
lists has a vertex cover of size at most $M$. The same holds for
the link in $H$ of any retained label restricted to these lists.
\end{lemma}

\begin{proof}
Consider first the graphs arising from links in $H$.
Since the endpoints of a maximal matching cover all edges, it
suffices to rule out a matching of size six. By~\eqref{eq:linkrow}
there are at most $(Km)^6$ choices for six
disjoint edges. All twelve entries must be present,
so by the general bound in~\eqref{eq:spreadnew} the probability that a
given graph contains such a matching is at most $m^{-6+o(1)}$.
There are at most $m^{3+o(1)}$ graphs of this kind.

Now consider pairs forbidden by a fixed side. We first restrict
to a single fixed third color. A matching of these pairs may
use the same label on both sides. However, a matching of size
$18$ contains six edges on twelve distinct labels, since each edge we
select excludes at most three edges, including itself.
By \cref{lem:fixed-third-color} and~\eqref{eq:spreadnew},
the probability that such a matching exists for some pair of positions and
some fixed color is at most $m^9 m^{-12+o(1)}$.
Thus for a single fixed color at most $2\cdot17$ endpoints suffice.
The union of the covers for the at most three internal matchings
has size at most $102\le M$.
\end{proof}

When the covers in \cref{lem:small-covers} exist, each graph has
at most $ML$ edges. To use~\eqref{eq:spreadnew} without conditioning
on the covers, we bound the probability that the covers exist
\emph{and} the desired estimate fails.

The labels of one conflict form an independent set in $G_\tau$,
but those of several conflicts need not. To use the stronger
bound in~\eqref{eq:spreadnew}, we restrict to a random independent
set $A$. Select each label with probability $q=1/(2\Delta+2)$,
independently of the other labels and of the lists. Let $A$
consist of the selected labels with no selected neighbor.
An independent set of $i\in\{2,3\}$ labels is contained in $A$ with
probability between $cq^i$ and $q^i$, where $c=1/64$, since
$(1-q)^{i\Delta}\ge c$. We keep track of $q=\Theta(1/b)$ in all exponents.

We use the set $A$ in the following way. Let $\mathcal B$ be an event that
depends on the lists and $\mathcal E$ an event that depends on the lists and
$A$. If $\Pr_A(\mathcal E)\ge\rho$ for every family of lists in
$\mathcal B$, then
\[
 \rho\Pr(\mathcal B)
 \le \Pr(\mathcal E)
 =\E_A\Pr_{\rm lists}(\mathcal E\mid A)
 \le\sup_{A_0}\Pr_{\rm lists}(\mathcal E\mid A=A_0),
\]
where $A_0$ ranges over the possible values of $A$. Whenever we use the
vertex covers, both events include the condition that they exist.
For each fixed $A_0$ the distribution of the lists is unchanged.

For a fixed free position $s$ and independent set $A$, we
enumerate the possibilities for $X=X_s\cap A$ in the original
lists. Each has size at most $L$. For a given $X$ we require
only $X\subseteq X_s$ when bounding probabilities from
above. Suppose that $j$ further distinct entries with labels in $A$ and
positions other than $s$ are required to be present. If $|X|+j\le L^3$,
then by \eqref{eq:spreadnew} the joint probability is at most $w^{|X|+j}$,
where $w=2L/m$. Summing the factor $w^{|X|}$ over the possible sets $X$
gives at most
\begin{equation}\label{eq:choices}
                         (1+w)^{N_*}=\exp(O(L)).
\end{equation}
In particular, we do not condition on the event $X\subseteq X_s$.

We use this estimate to bound the number of forbidden triples
through each position by a constant times $L^3$. The constant
will be independent of $q$.

\begin{lemma}\label{lem:triple-count}
Let $W_s$ count the forbidden triples containing an entry at
$s$. With high probability, every free position $s$ satisfies
\begin{equation}\label{eq:triples}
                  W_s\le C_2 L^3,\qquad C_2=10^5 K .
\end{equation}
\end{lemma}

\begin{proof}
Fix a free position $s$. For fixed lists, let $W_A$ count the
triples contributing to $W_s$ whose three labels lie in $A$.
Let $H[A]$ be the subgraph of $H$ induced by $A$ and put
\[
 B_A=\frac{L^2}{m}\sum_{x\in X_s\cap A}d_{H[A]}(x).
\]
The labels of each forbidden triple are distinct and form an independent
set in $G_\tau$. Moreover, each pair counted in the sum defining $B_A$
requires three labels in $A$. By~\eqref{eq:linkrow} we obtain
\[
 \E_A W_A\ge cq^3 W_s,\qquad
 \E_A B_A\le q^3\frac{L^2}{m}\sum_{x\in X_s}d_H(x)
              \le q^3 K L^3 .
\]
Both estimates contain the factor $q^3$. For this reason we compare $W_A$
with the random quantity $B_A$, which gives a bound in~\eqref{eq:triples}
that does not depend on $q$.

Suppose that~\eqref{eq:triples} fails at $s$. Then $32K L^3\le cW_s/2$ and
hence $\E_A(W_A-32 B_A)\ge cq^3 W_s/2$.
Since $W_A-32B_A\le W_s$, with probability at least
$cq^3/4$ over $A$ we have
\[
        W_A>32 B_A+\nu L^3,\qquad \nu=cq^3/8 .
\]
It therefore suffices to bound the probability that this event occurs and
the vertex covers exist, uniformly over all fixed independent sets $A$.

Fix $A$ and enumerate the possible sets $X=X_s\cap A$ as
in~\eqref{eq:choices}. For each such $X$, we evaluate $B_A$
with $X$ in place of $X_s\cap A$.
For each pair $\{u,v\}$ of free positions completing $s$ to a shift
triangle, we form a bipartite graph on the entries $(u,y)$ and
$(v,z)$ with $y,z\in A$. We give the edge between $(u,y)$ and $(v,z)$ the
weight
\[
               \bigl|\{x\in X:\{x,y,z\}\in E(H[A])\}\bigr|.
\]
The sum of the weights of all edges is at most $m\sum_{x\in X}d_{H[A]}(x)$.
Indeed, fix $x\in X$ and a pair $\{y,z\}$ in its link in $H[A]$.
There are at most $m$ choices for the position $u$ of $y$. Since $s$
is fixed, each choice determines the position $v$ of $z$ by Step~2.
We now keep only the vertices whose entries are present.
If $X_s\cap A=X$, then the total weight of the remaining edges is
$W_A$. Each remaining vertex has weighted degree at most $ML$. Indeed, its
position belongs to a unique pair $\{u,v\}$, and the link of its label
between the other two lists has a vertex cover of size at most $M$.

Let $T_0=32 B_A+\nu L^3$ and $j=\lfloor\nu L^2/(4M)\rfloor$.
If $W_A>T_0$, we choose edges one after another and, after each choice,
discard all edges that meet the chosen one. Each step removes weight at most
$2ML$, so throughout the first $j$ steps the available edges have total
weight at least $T_0/2$. Let $Z_X$ be the sum of the products
of the edge weights over all ordered matchings of size $j$ in the union
of these bipartite graphs on the entries that are present.
If $X_s\cap A=X$, $W_A>T_0$ and the vertex covers exist, then
$Z_X\ge(T_0/2)^j$.

For the upper bound we require only $X\subseteq X_s$ and the presence of
the $2j$ entries of the matching. These entries are distinct, even if
some labels occur at different positions, and $|X|+2j\le L^3$.
We apply~\eqref{eq:spreadnew} to each matching and then drop the
condition that the edges are disjoint. This gives
\[
 \E\big[\mathbf 1_{\{X\subseteq X_s\}}Z_X\big]\le
 w^{|X|}\left(w^2 m\sum_{x\in X} d_{H[A]}(x)\right)^j
                   =w^{|X|}(4 B_A)^j.
\]
Since $8B_A/T_0\le1/4$, Markov's inequality and~\eqref{eq:choices}
bound the probability by $\exp(O(L))4^{-j}=\exp(-\Omega(b^{67}))$,
where we used $j=\Theta(q^3L^2)$. Even after division by $cq^3/4$
this is $o(m^{-3})$. A union bound over the $m^{1+o(1)}$ free
positions, together with \cref{lem:small-covers}, proves~\eqref{eq:triples}.
\end{proof}

\subsection{Bounding the number of forbidden pairs}\label{sub:pair}

\Cref{lem:triple-count} bounds the number of forbidden triples
through a position. To apply \cref{lem:directmatch}, we must also
bound the number containing any two given entries. We do this by
forbidding pairs with too many extensions. We then count the
pairs forbidden by a fixed side. Let
\[
 \theta=b^{-1},\qquad \lambda=b^{-10}.
\]
Recall that $\tau=c_0/b$. We choose $c_0$ in \cref{sub:labels}
such that $8\mathrm e C_0 c_0/c<1/2$. This is possible since
$c=1/64$ and $C_0$ in \cref{lem:original-sample} depends only on
$\delta$. As in \cref{sub:count}, we use the random independent set
$A$ and~\eqref{eq:choices} to bound the probability that the
vertex covers exist and a bound fails.

By Step~2, two entries in a forbidden triple determine the
remaining position. We mark every pair of entries with more
than $\theta L$ extensions to a forbidden triple at that position.
We then forbid all marked pairs and delete the triples containing
any of them. The labels of each new forbidden pair are nonadjacent
in $G_\tau$, since they belong to an edge of $H$.

\begin{lemma}\label{lem:marked-pairs}
With high probability, for every free position $s$, at most
$\theta L^2$ marked pairs contain an entry at $s$. After we delete the
triples containing marked pairs, any two entries lie together in
at most $\theta L$ remaining forbidden triples.
\end{lemma}

\begin{proof}
The second assertion follows from the marking rule. For the first,
fix a free position $s$ and suppose that the vertex covers exist.
Fix a pair $\{u,v\}$ of free positions completing $s$ to a shift
triangle. The marked pairs between $s$ and $u$ have all their
extensions at $v$. They form a bipartite graph of maximum degree
at most $M/\theta$, since the link of a label has at most $ML$
edges between the other two lists. Suppose that this graph has
a nonempty matching of size $j$. It gives
more than $j\theta L$ pairs consisting of an edge of the matching and a
label at $v$ that extends it. On the other hand, each label at $v$ extends
at most $M$ edges of the matching, since its link has a vertex cover of size
at most $M$. Consequently, $j\theta L< ML$. The endpoints of a maximal
matching cover all edges, so the degree bound shows that the graph has at
most $2(M/\theta)^2$ edges. Interchanging $u$ and $v$ gives the same bound.

Thus, if more than $\theta L^2$ marked pairs contain an entry
at $s$, there are $\ell>\theta^3 L^2/(4M^2)$ distinct pairs
$\{u,v\}$ that give at least one marked pair at $s$.
For each such $\{u,v\}$, we choose one marked pair and let $v$
denote the position of its extensions.

We make these choices before sampling the random independent set $A$.
Consider a chosen marked pair with $d$ extensions. The expected number of
extensions for which all three labels lie in $A$ is at least $cq^3d$, and
both labels of the pair lie in $A$ with probability at most $q^2$.
Let $P$ be the probability that $A$ contains both labels and at
least $cq d/2$ extensions. Then
\[
    cq^3d\le dP+q^2(cq d/2),\qquad\text{and hence}\qquad P\ge cq^3/2 .
\]
This argument does not require any independence between the extensions.

With probability $1-o(q^3)$ over $A$, every pair of labels has at most
$2qC_0\tau m$ third labels in $A$ extending it in $H$.
Indeed, we may apply Chernoff's inequality to the independent selections
before discarding any selected labels, and the probability of an exception
is at most $m^{2+o(1)}\exp(-\Omega(q\tau m))=o(q^3)$.
The expected number of chosen pairs for which both labels and at least
$cq d/2$ of their $d$ extensions lie in $A$ is at least $cq^3\ell/2$, and
this number is at most $\ell$. Therefore, with probability $\Omega(q^3)$,
the preceding bound on the extensions holds and at least $cq^3\ell/4$ of the
chosen pairs have this property. For large $t$ we have $cq^3\ell/4>L$, since
$q^3\theta^3 L^2=\Theta(b^{64})$.

We now fix an arbitrary independent set $A$ satisfying the bound on the
extensions and enumerate $X$ as in~\eqref{eq:choices}. Let
$h=\lceil cq\theta L/2\rceil$. We consider the choices of a label $x\in X$
at $s$, an entry $(u,y)$ with $y\in A$, and $h$ extensions of this pair at
$v$. The sum over all these choices of the upper bounds from
\eqref{eq:spreadnew} for the entries away from $s$ is at most
\begin{equation}\label{eq:star}
 m w\sum_{x\in X,y\in A}\binom{d_{H[A]}(x,y)}h w^h
 \le O(L^3)\left(\frac{8\mathrm e C_0\tau}{c\theta}\right)^{h-1}.
\end{equation}
Here $d_{H[A]}(x,y)$ counts the edges of $H[A]$ containing both $x$
and $y$ for $x\ne y$, and we put $d_{H[A]}(x,x)=0$. The factor $m$
bounds the number of choices for the position $u$ of $y$. Once again,
$s$ and $u$ determine $v$ by Step~2.
The inequality in~\eqref{eq:star} follows from
$\binom dh\le d(\mathrm e d/h)^{h-1}$ for $h\ge3$ and
\[
 m w^2\sum_{x\in X,y\in A} d_{H[A]}(x,y)\le8K L^3,\qquad
 \frac{\mathrm e w\,d_{H[A]}(x,y)}{h}\le
 \frac{8\mathrm e C_0\tau}{c\theta}<\frac12 ,
\]
where the first of these estimates uses
$\sum_{y\in A}d_{H[A]}(x,y)=2d_{H[A]}(x)\le2Km$.

If the event above occurs, then there are $L$ distinct pairs $\{u,v\}$
completing $s$ that each give such a configuration. Since these pairs of
positions are disjoint, the entries required away from $s$ are
distinct. We apply~\eqref{eq:spreadnew} to their union, where the factor
$w^{|X|}$ occurs only once, and bound the resulting sum of products by the
$L$th power of~\eqref{eq:star}. This does not require any independence of the
lists. The number of required entries is at most $L+L(h+1)\le L^3$.
Together with~\eqref{eq:choices}, this gives an upper bound
of $\exp(-\Omega(Lh))=\exp(-\Omega(b^{68}))$ for each fixed
$A$ satisfying the bound on the extensions. Dividing by the
lower bound $\Omega(q^3)$ on the probability over $A$ still
gives $o(m^{-3})$. We take a union bound over $s$ and apply
\cref{lem:small-covers} to conclude.
\end{proof}

For the rest of this subsection, two entries are called partners
if they form a pair forbidden by a fixed side. We first bound the
number of entries that have many partners in a single other list.

\begin{lemma}\label{lem:large-pair-degrees}
With high probability, every list $X_s$ contains at most $\sigma L$
entries that have at least $\lambda L$ partners in some list $X_u$
with $u\ne s$.
\end{lemma}

\begin{proof}
Fix $s$ and suppose that the vertex covers exist. For each
$u\ne s$, the graph of these pairs between $s$ and $u$ has at most $ML$
edges, so at most $M/\lambda$ entries of $X_s$ have at least $\lambda L$
partners in $X_u$. Hence, if more than $\sigma L$ entries of
$X_s$ have this many partners in some other list, there are more
than $\sigma\lambda L/M$ distinct positions $u$ for which such an
entry exists.

For each such $u$ we choose one such entry $(s,x)$ before sampling $A$.
If it has $d$ partners at $u$, then the expected number of partners
whose labels lie in $A$ together with $x$ is at least $cq^2d$,
whereas $\Pr(x\in A)\le q$. As above, with probability at least
$cq^2/2$ we have $x\in A$ and at least
$h'=\lceil cq\lambda L/2\rceil$ partners with labels in $A$.
It follows that, with probability $\Omega(q^2)$ over $A$,
this happens for at least
$r=\lfloor c\sigma q^2\lambda L/(4M)\rfloor=\Theta(b^{23})$
distinct positions $u$.

For fixed $A$ and $X$, let $d_u(x)$ count the labels $y\in A$
for which a fixed side forbids the pair $(s,x),(u,y)$, whether
or not $y\in X_u$. By \cref{lem:fixed-partners},
$\sum_u d_u(x)\le\xi^{1/2}m$ and $\max_u d_u(x)\le3C_0am$.
Thus the sum of the upper bounds for one such position $u$, without the
factor $w^{|X|}$, is at most
\[
 \sum_{x\in X,u}\binom{d_u(x)}{h'}w^{h'}
 \le O(L^2)\left(\frac{6\mathrm e C_0 a L}{h'}\right)^{h'-1}
 \le \exp(-\Omega(b^{10}h')),
\]
since $a=\exp(-b^{10}/4)$ and $h'=\Theta(b^{24})$. For $r$ distinct
positions $u$ we require at most $L+rh'=O(b^{47})\le L^3$ entries.
As before, we may raise the last bound to the power $r$, with the
factor $w^{|X|}$ occurring only once. Together with~\eqref{eq:choices} this
gives the bound
$\exp(-\Omega(b^{10}q^3\lambda^2 L^2))=\exp(-\Omega(b^{57}))$
uniformly in $A$. After division by the lower bound $\Omega(q^2)$
on the probability over $A$, this is $o(m^{-3})$. The result
follows by a union bound over $s$ and \cref{lem:small-covers}.
\end{proof}

We now delete simultaneously from every list the entries described
in \cref{lem:large-pair-degrees}. This limits how much a single
other list can contribute to the number of forbidden pairs at $s$.

\begin{lemma}\label{lem:remaining-pairs}
With high probability, for every free position $s$, at most
$\theta L^2$ pairs forbidden by a fixed side contain an entry
at $s$ after these deletions.
\end{lemma}

\begin{proof}
Suppose that the vertex covers exist. Between any two lists the
graph of remaining pairs forbidden by a fixed side has maximum
degree less than $\lambda L$ and a vertex cover of size at most
$M$, so it has at most $M\lambda L$ edges.

Fix $s$ and suppose that $\ell>\theta L^2$ such pairs contain an
entry at $s$. The deletions
are made from the full lists before sampling $A$. The expected number of
these pairs with both labels in $A$ is at least $cq^2 \ell$, and this number
is at most $\ell$. Hence, with probability at least $cq^2/2$ over $A$, at
least $\nu' L^2$ of them have both labels in $A$, where
$\nu'=cq^2\theta/2$.

Fix $A$ and enumerate $X=X_s\cap A$ using the list at $s$ before
the deletions. If at least $\nu' L^2$ of the remaining pairs have
both labels in $A$, we can successively choose
$j=\lfloor\nu' L/(2M\lambda)\rfloor$ of these pairs such that
their partners have distinct positions. Every position that has been used
excludes at most $M\lambda L$ pairs, so there are at least $\nu' L^2/2$
choices at each step. The $j$ partner entries are distinct, and
$|X|+j\le L^3$. For an upper bound we count all possible pairs as they
were before the deletions. By~\eqref{eq:sparsepartners} the expected number
of these ordered choices, restricted to the event $X\subseteq X_s$, is at
most $w^{|X|}(wL\xi^{1/2}m)^j$. Dividing by $(\nu' L^2/2)^j$ and summing over
$X$, we obtain the upper bound
\[
          \exp(O(L))(4\xi^{1/2}/\nu')^j
             =\exp(-\Omega(b^{52})),
\]
since $\nu'=\Theta(b^{-3})$, $j=\Theta(b^{42})$ and
$\xi^{1/2}=\exp(-b^{10}/2)$.

This bound is uniform in $A$. After division by $cq^2/2$ it is
$o(m^{-3})$, since $\log m\sim b^{50}$. Taking a union bound
over the $m^{1+o(1)}$ free positions and applying
\cref{lem:small-covers} completes the proof.
\end{proof}

\subsection{Choosing distinct labels to complete the coloring}\label{sec:global}

To complete Step~7, we pass from the bounds on conflicts through
each position in \cref{sub:count,sub:pair} to the bounds through
each entry required by \cref{lem:directmatch}.

\begin{lemma}\label{lem:distinct-labels}
Suppose that a realization of the lists in \cref{lem:directlists}
satisfies the bounds in
\cref{lem:triple-count,lem:marked-pairs,lem:large-pair-degrees,lem:remaining-pairs}.
Then we can choose a distinct label $x_s\in X_s$ for each free
position $s$ such that the entries $(s,x_s)$ contain no forbidden
pair or triple from \cref{sub:count}.
\end{lemma}

\begin{proof}
Mark pairs and delete the triples containing them as in
\cref{lem:marked-pairs}. Delete the entries described in
\cref{lem:large-pair-degrees}, together with all conflicts
containing them. Each list still has at least $(1-2\sigma)L$
entries. By \cref{lem:marked-pairs,lem:remaining-pairs}, at each
position at most $\theta L^2$ marked pairs and at most
$\theta L^2$ pairs forbidden by a fixed side remain.
By \cref{lem:triple-count}, at most $C_2L^3$ forbidden triples
remain through that position.

We delete every entry that lies in more than $2\theta L/\sigma$
forbidden pairs or in more than $C_2L^2/\sigma$ forbidden triples.
Each conflict uses at most one entry at any given position, so
each of these two conditions removes at most $\sigma L$ entries
from each list.

Let $G$ be the bipartite graph with parts $S$ and $X$, where $S$
is the set of free positions and $X$ is the set of retained labels.
We join $s$ to $x$ for each remaining entry $(s,x)$. On $E(G)$,
let $G_2$ be the graph of remaining forbidden pairs and $H_3$ the
$3$-graph of remaining forbidden triples. Every free position
has degree at least $(1-4\sigma)L$ in $G$, and every label has degree at most
$(1-6\sigma)L$ by \cref{lem:directlists}. Moreover,
\[
 \Delta(G_2)\le 2\theta L/\sigma,\qquad
 \Delta_2(H_3)\le\theta L,\qquad
 \Delta(H_3)\le C_2 L^2/\sigma.
\]
The bound on $\Delta_2(H_3)$ follows from \cref{lem:marked-pairs}.
Since $\theta L=O(L^{34/35})=o(L^{49/50})$ and $\sigma$ is fixed,
\cref{lem:directmatch} applies with $C=C_2/\sigma$. It gives a
matching covering $S$ that contains no edge of $G_2$ or $H_3$.

Every pair of selected entries forbidden by a fixed side would
still be an edge of $G_2$. If three selected entries formed an
original forbidden triple, then either the triple would still
be an edge of $H_3$ or it would contain a marked pair. Such a
pair would be an edge of $G_2$, since both entries survived.
Thus the matching avoids all the original conflicts.
\end{proof}

\begin{proof}[Proof of \cref{lem:global}]
Let $\eps\in (0,1)$ and $\delta=\eps/256$. Fix $\kappa\ge1$ and $0<\eta<1$, and let
$t$ be sufficiently large in terms of $\eps,\kappa,\eta$. Suppose
that $\mathcal P$ satisfies~\eqref{eq:embed-pair-hyp} and that
$g(c)\le\kappa/(t-2)$ for every color $c$.

With the parameters of \cref{sub:labels}, partition $[Rm]$
into $R$ consecutive clusters of size $m$ as in Step~1.
By \cref{lem:internal-coloring}, we can choose a coloring of the
internal pairs such that every triangle within a cluster is admissible.
We use the same coloring in every cluster. Between each pair of clusters, decompose
the edges into the perfect matchings of Step~2. It remains to
assign one color to each matching.

Sample the colors of $N+16m$ labels of each type as in
\cref{lem:independent-labels} and, independently, the preliminary
coloring of \cref{sub:labels}.
With high probability, $G_U$ has an independent set $I$ with at
least $(1+\delta)m$ labels of each type. By
\cref{lem:original-sample,lem:retained-labels}, we can retain
$N_*$ labels of each type from $I$ with the required degree bounds.
Apply the erasure rules of \cref{sub:early} to obtain the set $D$
of positions colored in Step~4. Choose an outcome for which the
preceding conclusions and those of
\cref{lem:excluded-labels,lem:simultaneous-requirements,lem:fixed-third-color}
hold simultaneously, and fix the retained labels and partial coloring.

For the free positions, take the random lists given by
\cref{lem:directlists}. The bounds in
\cref{lem:triple-count,lem:marked-pairs,lem:large-pair-degrees,lem:remaining-pairs}
hold simultaneously with high probability. Fix lists satisfying
all these bounds. By \cref{lem:distinct-labels}, we can choose a
distinct label from each list while avoiding all the conflicts
defined in \cref{sub:count}.

For a free position $(ij,s)$, let $c_s^{ij}$ be the color of
its chosen label. For $(ij,s)\in D$, let $c_s^{ij}$ be its
fixed color. We extend the coloring of the internal pairs to
$K_{Rm}$ by setting
\[
 \chi(v_u^i v_{u+s}^j)=c_s^{ij}
 \qquad (1\le i<j\le R,\quad u,s\in\mathbb Z/m\mathbb Z).
\]

Every triangle with three fixed sides is admissible by the
construction in \cref{sub:early}. If just one side is free,
say at $s$, the chosen label lies outside $B_s$ by
\cref{lem:directlists}, so the triangle is admissible.

If two or three sides are free, they lie in distinct matchings
since any two share a vertex. With two free sides, an inadmissible
triangle would give a forbidden pair of chosen entries. With
three free sides, the positions form a shift triangle by Step~2,
and an inadmissible triangle would give a forbidden triple.
Both cases contradict our choice of labels.

Restricting the coloring to $[t]$ gives~\eqref{eq:embedding-coloring}.
Thus $K_t^{(3)}$ admits $\mathcal P$ by~\eqref{eq:coloring}.
\end{proof}

\section{Concluding remarks}

\cref{cor:clique} answers \cref{ques:rrs} for all sufficiently large $t$.
Since the case $t=4$ is also known~\cite{KKLLSW,Bucic}, only finitely many
cases remain open.
The first two ask whether $\pivvv(K_5^{(3)})=2/3$ and
$\pivvv(K_6^{(3)})=3/4$.
The case $t=6$ is of particular interest, because the two-color palette
described in \cref{sec:results} excludes $K_6^{(3)}$ and also has density $3/4$.
Thus, if $\pivvv(K_6^{(3)})=3/4$, then both this palette and the standard
palettes are extremal for $K_6^{(3)}$.

It is also natural to consider cliques of higher uniformity.
For $r\ge 3$, let $\pi_{r-2}(F)$ denote the $(r-2)$-uniform
Tur\'an density of an $r$-graph $F$.
Roughly speaking, this is the supremum of all $d\in[0,1]$
for which there exist arbitrarily large $F$-free $r$-graphs
that are uniformly $d$-dense with respect to the $r$-cliques
of every $(r-2)$-graph on the same vertex set.
When $r=3$, a $1$-graph on $V(H)$ is simply a subset of $V(H)$, and we recover
the notion studied in this paper.

Reiher, R\"odl and Schacht~\cite[Question~8.5]{RRS} asked whether
\[
 \pi_{r-2}(K_t^{(r)})=1-\frac{1}{t-r+1}
\]
for all integers $t>r\ge 4$.
They proved the lower bound~\cite[Fact~8.4]{RRS} by the following
construction.
Color the $(r-1)$-subsets of $[n]$ independently and uniformly at
random with $t-r+1$ colors.
For each $r$-set $X\subseteq[n]$, let $c_1,\ldots,c_r$ be the
colors of its $(r-1)$-subsets taken in lexicographic order.
We take $X$ to be an edge if and only if $c_1\ne c_2$.
More generally, we may prescribe which ordered $r$-tuples of
colors give rise to an edge.
An \emph{$r$-palette} $(\mathcal C,\mathcal A)$ consists of a
nonempty finite set $\mathcal C$ of colors and a set
$\mathcal A\subseteq\mathcal C^r$ of admissible $r$-tuples.
Given a coloring of $\binom{[n]}{r-1}$ with colors from $\mathcal C$,
we take $X$ to be an edge if and only if
$(c_1,\ldots,c_r)\in\mathcal A$.
The density of the palette is $|\mathcal A|/|\mathcal C|^r$.
We say that it \emph{excludes} an $r$-graph $F$ if every such
coloring yields an $F$-free $r$-graph.

Lin, Sun, Wang and Zhou~\cite[Theorem~1.4]{LSWZ} extended
\cref{thm:Lamaison} to all $r\ge 3$.
They showed that for every $r$-graph $F$, $\pi_{r-2}(F)$ is the
supremum of the densities of $r$-palettes excluding $F$.
This leads to the following analogue of \cref{cor:clique}.

\begin{question}\label{ques:higher-uniformity}
For each fixed $r\ge 4$ and all sufficiently large $t$, does every
$r$-palette excluding $K_t^{(r)}$ have density at most
$1-\frac{1}{t-r+1}$?
\end{question}

\section*{Declaration on the use of AI}
Under the authors' guidance, GPT 6.3 Astra produced a first draft of the proofs. The authors found the exposition in this draft very hard to follow. After working through the arguments and identifying the main ideas, the authors reorganized and rewrote the proofs throughout
the paper and independently verified the details. The authors take
full responsibility for the content of this paper.

\bibliographystyle{abbrv}
\bibliography{ref}

@incollection {Bro-1983,
    AUTHOR = {Brown, W. G.},
     TITLE = {On an open problem of {P}aul {T}ur\'an concerning {$3$}-graphs},
 BOOKTITLE = {Studies in pure mathematics},
     PAGES = {91--93},
 PUBLISHER = {Birkh\"auser, Basel},
      YEAR = {1983}
}

@article {deC-1983-comb,
    AUTHOR = {de Caen, D.},
     TITLE = {Extension of a theorem of {M}oon and {M}oser on complete
              subgraphs},
   JOURNAL = {Ars Combin.},
  FJOURNAL = {Ars Combinatoria},
    VOLUME = {16},
      YEAR = {1983},
     PAGES = {5--10}
}

@article {Erd-1964-Israel,
	AUTHOR = {Erd\H{o}s, Paul},
	TITLE = {On extremal problems of graphs and generalized graphs},
	JOURNAL = {Israel J. Math.},
	FJOURNAL = {Israel Journal of Mathematics},
	VOLUME = {2},
	YEAR = {1964},
	PAGES = {183--190},
	ISSN = {0021-2172}
}

@article {ES-1946-BAMS,
	AUTHOR = {Erd\H{o}s, Paul and Stone, A. H.},
	TITLE = {On the structure of linear graphs},
	JOURNAL = {Bull. Amer. Math. Soc.},
	FJOURNAL = {Bulletin of the American Mathematical Society},
	VOLUME = {52},
	YEAR = {1946},
	PAGES = {1087--1091},
	ISSN = {0002-9904}
}

@article {ES-1966,
	AUTHOR = {Erd\H{o}s, Paul and Simonovits, M.},
	TITLE = {A limit theorem in graph theory},
	JOURNAL = {Studia Sci. Math. Hungar.},
	FJOURNAL = {Studia Scientiarum Mathematicarum Hungarica. Combinatorics, Geometry and Topology (CoGeTo)},
	VOLUME = {1},
	YEAR = {1966},
	PAGES = {51--57},
	ISSN = {0081-6906,1588-2896}
}

@article {Fdf-1988,
    AUTHOR = {Fon-Der-Flaass, D. G.},
     TITLE = {A method for constructing {$(3,4)$}-graphs},
   JOURNAL = {Mat. Zametki},
  FJOURNAL = {Akademiya Nauk SSSR. Matematicheskie Zametki},
    VOLUME = {44},
      YEAR = {1988},
    NUMBER = {4},
     PAGES = {546--550, 559}
}

@incollection {Kee-2011,
	AUTHOR = {Keevash, Peter},
	TITLE = {Hypergraph {T}ur\'an problems},
	BOOKTITLE = {Surveys in combinatorics 2011},
	SERIES = {London Math. Soc. Lecture Note Ser.},
	VOLUME = {392},
	PAGES = {83--139},
	PUBLISHER = {Cambridge Univ. Press, Cambridge},
	YEAR = {2011},
	ISBN = {978-1-107-60109-3}
}

@article {Kos-1982-comb,
    AUTHOR = {Kostochka, A. V.},
     TITLE = {A class of constructions for {T}ur\'{a}n's
              {$(3,\,4)$}-problem},
   JOURNAL = {Combinatorica},
  FJOURNAL = {Combinatorica. An International Journal of the J\'{a}nos
              Bolyai Mathematical Society},
    VOLUME = {2},
      YEAR = {1982},
    NUMBER = {2},
     PAGES = {187--192}
}

@article{Man-1907,
	author  = {Mantel, W.},
	title   = {Vraagstuk {XXVIII}},
	journal = {Wiskundige Opgaven met de Oplossingen},
	volume  = {10},
	year    = {1907},
	pages   = {60--61}
}

@article {KSV,
    AUTHOR = {Kam\v{c}ev, Nina and Sudakov, Benny and Volec, Jan},
     TITLE = {Bounded colorings of multipartite graphs and hypergraphs},
   JOURNAL = {European J. Combin.},
  FJOURNAL = {European Journal of Combinatorics},
    VOLUME = {66},
      YEAR = {2017},
     PAGES = {235--249},
       DOI = {10.1016/j.ejc.2017.06.023},
       URL = {https://doi.org/10.1016/j.ejc.2017.06.023},
}

@article {Raz-2010-Siam,
    AUTHOR = {Razborov, Alexander A.},
     TITLE = {On 3-hypergraphs with forbidden 4-vertex configurations},
   JOURNAL = {SIAM J. Discrete Math.},
  FJOURNAL = {SIAM Journal on Discrete Mathematics},
    VOLUME = {24},
      YEAR = {2010},
    NUMBER = {3},
     PAGES = {946--963}
}

@article {Tur-1941,
	AUTHOR = {Tur\'an, Paul},
	TITLE = {Eine {E}xtremalaufgabe aus der {G}raphentheorie},
	JOURNAL = {Mat. Fiz. Lapok},
	FJOURNAL = {Matematikai \'es Fizikai Lapok},
	VOLUME = {48},
	YEAR = {1941},
	PAGES = {436--452},
	ISSN = {0302-7317}
}

@article {Tur-1954,
	AUTHOR = {Tur\'an, Paul},
	TITLE = {On the theory of graphs},
	JOURNAL = {Colloq. Math.},
	FJOURNAL = {Colloquium Mathematicum},
	VOLUME = {3},
	YEAR = {1954},
	PAGES = {19--30},
	ISSN = {0010-1354,1730-6302}
}

@article{MZ-2026,
  author    = {J. Ma and Z. Zhao},
  title     = {{T}ur{\'a}n's conjecture for complete {$3$}-uniform hypergraphs is false},
  journal   = {arXiv:2612.29241},
  year      = {2026}
}

@article{JPS+26,
  title={A {N}ew {U}pper Bound for the {T}ur\'an {D}ensity of the {T}etrahedron},
  author={Jeong, Gyeongwon and Park, Seonghun and Im, Seonghyuk and Lee, Joonkyung and Yang, Hongseok},
  journal={arXiv preprint arXiv:2609.27495},
  year={2026}
}

@article {DP,
    AUTHOR = {Delcourt, Michelle and Postle, Luke},
     TITLE = {Finding an almost perfect matching in a hypergraph avoiding
              forbidden submatchings},
   JOURNAL = {J. Lond. Math. Soc. (2)},
  FJOURNAL = {Journal of the London Mathematical Society. Second Series},
    VOLUME = {114},
      YEAR = {2026},
    NUMBER = {2},
     PAGES = {Paper No. e70660, 71},
      ISSN = {0024-6107,1469-7750},
   MRCLASS = {05C70 (05B05 05C65)},
  MRNUMBER = {5111365},
MRREVIEWER = {Vahan\ V.\ Mkrtchyan},
       DOI = {10.1112/jlms.70660},
       URL = {https://doi.org/10.1112/jlms.70660}
}

@incollection {Erdos,
    AUTHOR = {Erd\H{o}s, Paul},
     TITLE = {Problems and results on graphs and hypergraphs: similarities
              and differences},
 BOOKTITLE = {Mathematics of {R}amsey theory},
    SERIES = {Algorithms Combin.},
    VOLUME = {5},
     PAGES = {12--28},
 PUBLISHER = {Springer, Berlin},
      YEAR = {1990},
      ISBN = {3-540-18191-1},
   MRCLASS = {05C55 (05C65)},
  MRNUMBER = {1083590},
       DOI = {10.1007/978-3-642-72905-8_2},
       URL = {https://doi.org/10.1007/978-3-642-72905-8_2}
}

@article {ES,
    AUTHOR = {Erd\H{o}s, P. and S\'{o}s, Vera T.},
     TITLE = {On {R}amsey-{T}ur\'{a}n type theorems for hypergraphs},
   JOURNAL = {Combinatorica},
  FJOURNAL = {Combinatorica. An International Journal of the J\'{a}nos
              Bolyai Mathematical Society},
    VOLUME = {2},
      YEAR = {1982},
    NUMBER = {3},
     PAGES = {289--295},
      ISSN = {0209-9683},
   MRCLASS = {05C65 (05C35 05C55)},
  MRNUMBER = {698654},
       DOI = {10.1007/BF02579235},
       URL = {https://doi.org/10.1007/BF02579235}
}

@article {HS,
    AUTHOR = {Harris, David G. and Srinivasan, Aravind},
     TITLE = {The {M}oser-{T}ardos framework with partial resampling},
   JOURNAL = {J. ACM},
  FJOURNAL = {Journal of the ACM},
    VOLUME = {66},
      YEAR = {2019},
    NUMBER = {5},
     PAGES = {Art. 36, 45},
      ISSN = {0004-5411,1557-735X},
   MRCLASS = {05D15 (05C35 68R05)},
  MRNUMBER = {4007146},
       DOI = {10.1145/3342222},
       URL = {https://doi.org/10.1145/3342222}
}

@article {MR1095369,
    AUTHOR = {Erd\H{o}s, Paul and Spencer, Joel},
     TITLE = {Lopsided {L}ov\'asz local lemma and {L}atin transversals},
      NOTE = {ARIDAM III (New Brunswick, NJ, 1988)},
   JOURNAL = {Discrete Appl. Math.},
  FJOURNAL = {Discrete Applied Mathematics. The Journal of Combinatorial
              Algorithms, Informatics and Computational Sciences},
    VOLUME = {30},
      YEAR = {1991},
    NUMBER = {2-3},
     PAGES = {151--154},
      ISSN = {0166-218X,1872-6771},
   MRCLASS = {05D15 (05B30)},
  MRNUMBER = {1095369},
MRREVIEWER = {Katherine\ Heinrich},
       DOI = {10.1016/0166-218X(91)90040-4},
       URL = {https://doi.org/10.1016/0166-218X(91)90040-4},
}

@article {LS,
    AUTHOR = {Lu, Linyuan and Sz\'{e}kely, L\'{a}szl\'{o}},
     TITLE = {Using {L}ov\'{a}sz local lemma in the space of random
              injections},
   JOURNAL = {Electron. J. Combin.},
  FJOURNAL = {Electronic Journal of Combinatorics},
    VOLUME = {14},
      YEAR = {2007},
    NUMBER = {1},
     PAGES = {Research Paper 63, 13},
      ISSN = {1077-8926},
   MRCLASS = {60C05 (05A16 05C35 05C70 05C80 05D40)},
  MRNUMBER = {2350453},
MRREVIEWER = {Lyuben\ R.\ Mutafchiev},
       DOI = {10.37236/981},
       URL = {https://doi.org/10.37236/981}
}

@article {SV-2017-JCTB,
    AUTHOR = {Sudakov, Benny and Volec, Jan},
     TITLE = {Properly colored and rainbow copies of graphs with few cherries},
   JOURNAL = {J. Combin. Theory Ser. B},
    VOLUME = {122},
      YEAR = {2017},
     PAGES = {391--416},
       DOI = {10.1016/j.jctb.2016.07.001},
       URL = {https://doi.org/10.1016/j.jctb.2016.07.001}
}

@article {Reiher,
    AUTHOR = {Reiher, Christian},
     TITLE = {Extremal problems in uniformly dense hypergraphs},
   JOURNAL = {European J. Combin.},
  FJOURNAL = {European Journal of Combinatorics},
    VOLUME = {88},
      YEAR = {2020},
     PAGES = {103117, 22},
      ISSN = {0195-6698,1095-9971},
   MRCLASS = {05C35 (05C65 05D40)},
  MRNUMBER = {4111729},
       DOI = {10.1016/j.ejc.2020.103117},
       URL = {https://doi.org/10.1016/j.ejc.2020.103117}
}

@article {RRS,
    AUTHOR = {Reiher, Christian and R\"{o}dl, Vojt\u{e}ch and Schacht,
              Mathias},
     TITLE = {On a generalisation of {M}antel's theorem to uniformly dense
              hypergraphs},
   JOURNAL = {Int. Math. Res. Not. IMRN},
  FJOURNAL = {International Mathematics Research Notices. IMRN},
    VOLUME = {2018},
      YEAR = {2018},
    NUMBER = {16},
     PAGES = {4899--4941},
      ISSN = {1073-7928,1687-0247},
   MRCLASS = {05C65},
  MRNUMBER = {3848224},
       DOI = {10.1093/imrn/rnx017},
       URL = {https://doi.org/10.1093/imrn/rnx017}
}

@article {RRSweak,
    AUTHOR = {Reiher, Christian and R\"{o}dl, Vojt\v{e}ch and Schacht,
              Mathias},
     TITLE = {On a {T}ur\'{a}n problem in weakly quasirandom 3-uniform
              hypergraphs},
   JOURNAL = {J. Eur. Math. Soc. (JEMS)},
  FJOURNAL = {Journal of the European Mathematical Society (JEMS)},
    VOLUME = {20},
      YEAR = {2018},
    NUMBER = {5},
     PAGES = {1139--1159},
      ISSN = {1435-9855,1435-9863},
   MRCLASS = {05C35 (05C65 05C80)},
  MRNUMBER = {3790065},
MRREVIEWER = {Jacques\ Verstra\"{e}te},
       DOI = {10.4171/JEMS/784},
       URL = {https://doi.org/10.4171/JEMS/784}
}

@article {Rodl,
    AUTHOR = {R\"{o}dl, Vojt\v{e}ch},
     TITLE = {On universality of graphs with uniformly distributed edges},
   JOURNAL = {Discrete Math.},
  FJOURNAL = {Discrete Mathematics},
    VOLUME = {59},
      YEAR = {1986},
    NUMBER = {1-2},
     PAGES = {125--134},
      ISSN = {0012-365X,1872-681X},
   MRCLASS = {05C55 (60C05)},
  MRNUMBER = {837962},
MRREVIEWER = {Walter\ A.\ Deuber},
       DOI = {10.1016/0012-365X(86)90076-2},
       URL = {https://doi.org/10.1016/0012-365X(86)90076-2}
}

@article {Sidorenko,
    AUTHOR = {Sidorenko, Alexander},
     TITLE = {What we know and what we do not know about {T}ur\'{a}n
              numbers},
   JOURNAL = {Graphs Combin.},
  FJOURNAL = {Graphs and Combinatorics},
    VOLUME = {11},
      YEAR = {1995},
    NUMBER = {2},
     PAGES = {179--199},
      ISSN = {0911-0119,1435-5914},
   MRCLASS = {05B40 (52C10)},
  MRNUMBER = {1341481},
MRREVIEWER = {Dobromir\ Todorov},
       DOI = {10.1007/BF01929486},
       URL = {https://doi.org/10.1007/BF01929486}
}

@article {Bucic,
    AUTHOR = {Buci{\'c}, Matija},
     TITLE = {The uniform {T}ur{\'a}n density of the tetrahedron},
   JOURNAL = {arXiv:2609.11802},
      YEAR = {2026},
    EPRINT = {2609.11802},
ARCHIVEPREFIX = {arXiv},
       URL = {https://arxiv.org/abs/2609.11802}
}

@article {KKLLSW,
    AUTHOR = {Kielak, Bart{\l}omiej and Kr{\'a}l', Daniel and Lamaison, Ander
              and Liu, Hong and Shu, Xichao and Wu, Zhuo},
     TITLE = {Solution of uniform {T}ur{\'a}n's {T}etrahedron {P}roblem},
   JOURNAL = {arXiv:2609.08336},
      YEAR = {2026},
    EPRINT = {2609.08336},
ARCHIVEPREFIX = {arXiv},
       URL = {https://arxiv.org/abs/2609.08336}
}

@article {Lamaison,
    AUTHOR = {Lamaison, Ander},
     TITLE = {Palettes determine uniform {T}ur{\'a}n density},
   JOURNAL = {arXiv:2408.09643},
      YEAR = {2024},
    EPRINT = {2408.09643},
ARCHIVEPREFIX = {arXiv},
       URL = {https://arxiv.org/abs/2408.09643}
}

@article {LSWZ,
    AUTHOR = {Lin, Hao and Sun, Guowei and Wang, Guanghui and Zhou, Wenling},
     TITLE = {Uniform {T}ur{\'a}n densities of {$k$}-uniform hypergraphs},
   JOURNAL = {arXiv:2605.15105},
      YEAR = {2026},
    EPRINT = {2605.15105},
ARCHIVEPREFIX = {arXiv},
       URL = {https://arxiv.org/abs/2605.15105}
}

\end{document}